\pdfoutput=1
\documentclass[aos,preprint]{imsart}
\RequirePackage{amsthm,amsmath,amsfonts,amssymb}
\RequirePackage[numbers,sort&compress]{natbib}
\RequirePackage{graphicx}
\RequirePackage[hidelinks]{hyperref}
\startlocaldefs
\theoremstyle{plain}
\newtheorem{theorem}{Theorem}
\newtheorem{proposition}{Proposition}

\newtheorem{lemma}{Lemma}
\theoremstyle{definition}

\newcommand{\EE}{\mathbb{E}}
\newcommand{\RR}{\mathbb{R}}
\newcommand{\HH}{\mathcal{H}}
\newcommand{\ran}{\operatorname{ran}}
\newcommand{\op}{\mathrm{op}}

\newcommand{\cN}{\mathcal{N}}
\newcommand{\ind}{\mathbf{1}}
\newcommand{\dd}{\mathrm{d}}
\newcommand{\spn}{\operatorname{span}}
\newcommand{\diam}{\operatorname{diam}}
\newcommand{\Var}{\operatorname{Var}}
\endlocaldefs
\begin{document}
\begin{frontmatter}
\title{Replication and adaptive sampling in tests for representation loss}
\runtitle{Replication and representation loss}
\begin{aug}
\author[A]{\fnms{Zhiru}~\snm{Zheng}\ead[label=e1]{allen1ever@sjtu.edu.cn}}
\author[B]{\fnms{Yangdi}~\snm{Wang}}
\address[A]{School of Physics and Astronomy, Shanghai Jiao Tong University\printead[presep={,\ }]{e1}}
\address[B]{School of Business and Management, Shanghai International Studies University}
\end{aug}
\runauthor{Z. Zheng and Y. Wang}
\begin{abstract}
How many measurements are needed to detect whether compression
widens the interval of population means compatible with an observed
law? Two measurements per input identify this loss, yet deeper
replication can reduce the testing budget by a polynomial factor.
For preassigned counts we derive the minimax budget uniformly over
replication limits and two stability bounds. The cost falls inversely
with the limit until variation across inputs, search over probes or
projection fitting becomes decisive. With adaptive visits the possible
saving is at most the square root of a logarithm. A shared nuisance
can eliminate the search saving. For projection fitting the full
saving is attainable. For search it is further limited by the
distance to a transition at the combined exponent $3/4$.
We determine the adaptive budget uniformly, including arbitrarily
slow growth in replication and simultaneous variation of both
stability bounds. The tests require only second moments of the probes.

\end{abstract}

\begin{keyword}[class=MSC]
\kwdgroup[type=primary]{\kwd{62G10}}
\kwdgroup[type=secondary]{\kwd{62C20}\kwd{62G20}\kwd{62F03}}
\end{keyword}
\begin{keyword}
\kwd{Adaptive sampling}
\kwd{inverse problems}
\kwd{partial identification}
\kwd{repeated measurements}
\kwd{stochastic approximation}
\kwd{representation learning}
\end{keyword}
\end{frontmatter}

\section{Introduction}

When validating a compressed measurement under population shift, an experiment can draw an independent replicate at an input it has already observed. Should we measure many inputs twice, repeat fewer inputs many times, or let the first readings guide later calls? We study this allocation problem when the goal is to test whether compression loses information about a population mean.

Suppose an archive replaces a raw response $Y$ by $Z=\phi(Y)$. A later analysis will infer a population mean from the distribution of the stored data. The population may change while the conditional response mechanism stays fixed. Two populations that agree on the distribution of $Z$ may disagree on the target mean even when the distribution of $Y$ would distinguish them. We measure the loss by the increase in the width of the interval of compatible means, in units of twice the radius of the population change.

\textbf{A dispensable predictor that matters for measurement.}
Let the target $H$ and a private variable $S$ be independent fair signs in the reference population. The conditional probability of observing $(Z,A)=(z,a)$ is $\tfrac14\{1+\eta z(H+S)+\eta aS\},\qquad 0<\eta<1/3.$ Averaging over $S$ gives $\EE[H\mid Z,A]=\eta Z=\EE[H\mid Z]$. Thus deleting $A$ preserves the entire target posterior. Reweight the input population by $1+t(H-S)$ for small $t$. The new means of $H,S$ are $t,-t$, so $Z$ remains a fair sign. The full measurement determines the new target mean through $(\EE Z-\EE A)/\eta$. In this example compression loses $1/\sqrt2$ on our scale, despite preserving the reference posterior.

\textbf{What replication changes.}
An archive can store an input identifier and rerun the simulator
with a fresh random seed. A pair identifies the interval width
by giving unbiased products of conditional means. Testing whether
the width increases can demand deeper groups. Splitting a group
in half reduces the variance from a product of two noises
quadratically in depth while the number of groups falls linearly.

Theorem~\ref{thm:pre} determines when this inverse dependence
ends. One obstruction is fitting a projection in many directions.
Here the budget can fall from order $d^2$ to $d^{3/2}$, where
$d$ combines stability and signal size. Even if the record on
each input has the same marginal law under two priors, dependence
between records can change. To attain the rate we bound spread
and concentrated fitting errors separately by operator norm
and trace.

What if earlier observations determine whom to revisit?
Theorem~\ref{thm:adaptiveK} gives the exact
saving, at most the square root of a logarithm. At $J=1$ in the
full class with polynomially growing limits and $\ell/w=M^b$,
screening saves order $\sqrt{\log M}$ for fixed $b<3/4$.
A shared nuisance eliminates the saving at $3/4$. We also
resolve the transition for varying $b$ and arbitrarily slowly
growing replication limits.

\subsection{Relation to previous work}
\textbf{Partial identification.}
Supervised dimension reduction often seeks to preserve a conditional law \citep{Fukumizu}. In the example above, a change within each label makes the distribution of an auxiliary reading informative about a population mean. Related questions concern representations of instruments for partial identification \citep{Sch} and testing identification in nonparametric models \citep{EL,CSS,Frey}. Our comparison fixes the response mechanism and compares the widths obtained from two observations of the same input.

\textbf{Nested simulation and residual covariance.}
Choosing how often to repeat a scenario also arises in nested simulation. \citet{Sun2011} optimize the inner sample size for estimating the variance of a conditional expectation. In our setting the projection itself is unknown. Related settings include residual covariance testing \citep{Shah} and second-order estimation of expected conditional covariance \citep{Zeng}.

\textbf{Grouped and adaptive sampling.}
Grouped observations arise in identification of mixtures \citep{VS} and in estimating populations of parameters \citep{Vinayak}. Adaptive sampling of coins can improve estimation of a mixing fraction \citep{LV}. Our hypotheses concern a difference of projection residuals. They can agree on the law of a single response.

\textbf{Relation to the companion manuscripts.}
\citet{relatedShift} study confidence intervals for a target mean
compatible with the output law, including an allocation problem at
calibration with a given predictor. \citet{relatedColt} study
which bits to discard across tasks when the observable contrast
is specified. That work shares the normalized width functional,
the paired identity and the relabeling argument, reproduced in
Section~\ref{sec:hide} of the supplement. The present paper fixes
the encoder and tests zero loss when the informative direction and
both projections are unknown. The resulting budgets depend jointly
on the replication cap, two stability bounds and the cost of
searching or fitting in high dimension.

\textbf{Inverse problems and stochastic approximation.}
The cost of searching for a direction is related to dense testing in inverse problems \citep{Ing}. When the operator is measured with noise, testing and estimating quadratic functionals can have a second source of error \citep{Kroll,SJ}. In our problem, a null width difference can leave a substantial unknown projection. We estimate it with averaged stochastic gradients, related to the least-squares analysis of \citet{DB}. Our update uses distinct responses on the two sides of a product, so its random linear part need not be self-adjoint. A cross-product of two independent estimates, as in cross U-statistics \citep{KR}, yields a test. We distinguish adaptation of the sampling policy from adaptation to unknown smoothness \citep{Spok,BC}. Here the sampling rule may depend on past outcomes.

\section{Loss and observable correlations}\label{sec:model}
\textbf{Experiment.}
An input $X=(H,U_0)$ has known law $P$, where $U_0$ is uniform on $[0,1)$ and independent of the public label $H$. A fresh call draws an independent input and returns its identifier, $H$ and a response $Y$ from the kernel $\mathsf K(\cdot\mid X)$. The identifier allows the statistician to revisit the input. Each revisit gives another response with independent noise conditional on that input. A randomized policy can use the whole history to allocate $n$ calls, with at most $K$ responses per input. Each draw, including the first, costs one call.

We call this the hidden experiment. In the visible experiment the first call at an input also reveals $U_0$. For any integer $k\ge1$, write $M_k$ for the law of $(H,Y_1,\ldots,Y_k)$ at a common input, with $U_0$ integrated out. All spaces are standard Borel. Each input remains available for subsequent calls. We fix the encoder $Z=\phi(Y)$, its features and the probes before collecting validation data.

\textbf{Loss under a population shift.}
For $V=Y,Z$, let $Q_V$ be its nominal law and set $T_Vg=\EE[g(V)\mid X]$ on $L^2(Q_V)$. Let $P_V$ be the orthogonal projection in $L^2(P)$ onto $\HH_V=\overline{\ran T_V}$. Fix a task $|h(H)|\le1$ and a shift radius $0<B\le1/2$. An input density ratio $f$ preserves the observed law of $V$ precisely when $\EE[f\mid V]=1$. Thus the compatible means form the interval $\mathcal I_V=\{\EE[fh]:f=f(X)\ge0,\ \EE[f\mid V]=1,\ \|f-1\|_2\le B\}.$ The conditional expectation constraint is equivalent to $f-1\perp\HH_V$. Thus the mean changes by $\EE[(f-1)e_V]$, where $e_V=h-P_Vh$. The Cauchy--Schwarz inequality bounds the absolute change by $B\|e_V\|_2$. Throughout the paper we assume the endpoint condition $B\|e_V\|_\infty\le\|e_V\|_2,\qquad V=Y,Z.$ If $e_V\ne0$, this ensures that $1\pm Be_V/\|e_V\|_2$ are nonnegative, so both attain the bound. When the residual vanishes, every compatible input distribution has the same target mean. With $z=\|e_Z\|_2$ and $y=\|e_Y\|_2$, the inclusion $\HH_Z\subseteq\HH_Y$ now gives
\begin{equation}\label{eq:width}
\begin{aligned}
 d_{\rm loss}&=(P_Y-P_Z)h,\quad d_0=\|d_{\rm loss}\|,\\
 \Delta&=\frac{\diam\mathcal I_Z-\diam\mathcal I_Y}{2B}=z-y,\qquad
 d_0^2=\Delta(2z-\Delta).
\end{aligned}
\end{equation}

\textbf{What a pair identifies.}
With two independent responses at the same input,
\begin{equation}\label{eq:pairedid}
 \|P_Vh\|^2=\sup_{g\ \mathrm{bounded\ measurable}}
 \{2\EE[hg(V_1)]-\EE[g(V_1)g(V_2)]\}.
\end{equation}
Indeed conditional independence makes the cross-product expectation equal to $\|T_Vg\|^2$. The expression in braces is therefore $\|h\|^2-\|h-T_Vg\|^2$. Truncation approximates each square-integrable function by bounded functions, and conditional expectation is a contraction. Consequently the infimum of the squared residual is $\|e_V\|^2$. Although $M_2$ determines $\Delta$, estimating this supremum from data can be arbitrarily slow. The single-response law $M_1$ can be identical at zero and positive loss (Section~\ref{sec:prooflower}).

\subsection{What a fitted feature map can recover}
The validation procedure fits a function of the retained reading and checks its residual against functions of the full reading, called probes. Let $F(Z)$ be a given feature in a real separable Hilbert space $\mathcal F$ with $\|F(Z)\|\le C$. For a coefficient vector $v$, define $Qv=T_Z\langle v,F\rangle$, $\mathcal U=\overline{\ran Q}$, and let $P_{\mathcal U}$ be its projector. Write $C_{\rm env}\ge1$ and $0<c_{\rm sp}\le1$ for the fixed class constants. In the model assumptions use $C=C_{\rm env}$ for the upper bounds, including the feature bound, and $c=c_{\rm sp}$ for the spectral lower bound. At each dyadic resolution $m=2^j$, $j\ge0$, let $\Psi_m(Y)$ have at most $Cm$ entries and $\EE\Psi_m\Psi_m^\top\preceq CI$. Write $D_m v=T_Y(v^\top\Psi_m)$. Assume \emph{target coverage}, $P_Zh\in\mathcal U$. Use public stability bounds $L,J\in[1,\infty]$ on the two reconstruction problems
\begin{equation}\label{eq:bridges}
 P_Zh=Q\theta,\quad \|\theta\|\le CL,\qquad
 P_{\mathcal U}D_m=QA_m,\quad \|A_m\|_{\op}\le CJ\quad\text{for all }m .
\end{equation}
The validator uses the known maps and bounds to estimate the projections without knowing their coefficients or ranks. An infinite bound removes its equation. Target coverage remains in force. The second bound holds for all unit combinations of probes.

A small $L$ allows us to reconstruct the retained projection of the target using short coefficient vectors. To explain the part of an unknown probe direction that the fitted features can represent, we also need a bound on $J$. Both equations concern the fitted space $\mathcal U$, which can be strictly smaller than $\HH_Z$. Even with finite $L$ and $J$, the operator $Q$ can have arbitrarily small positive singular values.

\textbf{Lost directions.}
Put $R_m=(I-P_Z)D_m$, $\mathcal W_m=\ran R_m$ and $\nu_m=R_m^*d_{\rm loss}$. Only nonzero singular directions carry signal. Whenever $\Delta>0$ assume, for $p>1$ and $s>0$,
\begin{equation}\label{eq:dic}
 \|(I-P_{\mathcal W_m})d_{\rm loss}\|\le C m^{-s},\qquad
 \lambda_{\min}^+(R_m^*R_m)\ge c m^{-p}.
\end{equation}
For a zero map the spectral condition is vacuous. The singular value bound gives $\|\nu_m\|^2\ge c m^{-p}(d_0^2-C^2m^{-2s})_+.$ In particular, $\Delta=0$ if and only if $\nu_m=0$ at every resolution. The identity
\begin{equation}\label{eq:score}
 \nu_m=D_m^*(h-P_Zh)=D_m^*(h-P_{\mathcal U}h)
\end{equation}
follows because $h-P_Yh$ is orthogonal to the raw range and coverage gives $P_{\mathcal U}h=P_Zh$. If $Q\theta=P_Zh$, average the paired scores $(h-\langle\theta,F(Z_1)\rangle)\Psi_m(Y_2)$. The missing projection of a probe onto unused functions of $Z$ drops out of the expectation.

\section{Optimal budgets for testing zero loss}\label{sec:rates}

\textbf{Design and error probabilities.}
Fix $\alpha,\beta>0$ with $\alpha+\beta<1$. A design $\mathsf D$
specifies the task, input law, encoder, features and probes.
For a known design let $\mathcal K_0(\mathsf D)$ and
$\mathcal K_1(\mathsf D)$ be its allowed kernels with $\Delta=0$
and $\Delta\ge\delta$, respectively. For $a\in\{\mathrm{pre},\mathrm{ad}\}$
write $\mathcal P_a(n,K)$ for policy and test pairs $(\pi,\varphi)$
using at most $n$ calls on every path and at most $K$ calls per input.
Write $\varphi=1$ for rejection. Define
\begin{equation}\label{eq:testbudget}
\begin{split}
 n_{a,K}(\delta)=\sup_{\mathsf D}\inf\bigg\{n:\ 
 &\exists\,(\pi,\varphi)\in\mathcal P_a(n,K),\quad
 \sup_{\mathsf K\in\mathcal K_0(\mathsf D)}
  \Pr^\pi_{\mathsf K}(\varphi=1)\le\alpha,\\
 &\sup_{\mathsf K\in\mathcal K_1(\mathsf D)}
  \Pr^\pi_{\mathsf K}(\varphi=0)\le\beta\bigg\}.
\end{split}
\end{equation}
The infimum of the empty set is infinite. Counts under preassignment
are chosen before observing data, possibly using an independent seed.
The statistic can still use a pilot. Under adaptive sampling the
policy can choose the next input using the whole observed history.
The procedure can depend on the design. Different designs may give
different lower bounds.

Throughout Sections~\ref{sec:rates}--\ref{sec:screening}, $p>1$, $s>0$ and $0<B\le1/2$ are fixed and known. We impose target coverage and \eqref{eq:bridges} on both sides of the test, and \eqref{eq:dic} only on alternatives. At least one of $L,J$ is finite. Take $C_{\rm env}$ sufficiently large and $c_{\rm sp}$ sufficiently small, both fixed independently of $\delta,K,L,J$. Rate constants may depend on these envelopes, $p,s,B,\alpha,\beta$. They are uniform in $K,L,J$ and sufficiently small $\delta$. We allow $2\le K\le\infty$, with $1/\infty=0$. No bound on the rank or the smallest positive eigenvalue of the retained Gram matrix is imposed.

In the full class use $b_*=\delta$ and $\iota=1$. In the interior class impose $z\ge1/5$ under both hypotheses and use $b_*=1$, $\iota=2$. Put
\begin{equation}\label{eq:params}
 x=\delta^{1/\iota}=\sqrt{b_*\delta},\qquad
 M=x^{-1/s},\quad \tau=M^{-p/2},\quad w=x\tau .
\end{equation}
On alternatives, \eqref{eq:width} gives $d_0\ge x$ in the full class and $d_0\ge x/\sqrt5$ in the interior. Choose a dyadic $m$ of order $M$ with a sufficiently large constant. Then $\|\nu_m\|\gtrsim w$ by \eqref{eq:dic}. Thus $M$ measures the size of the search and $w$ the guaranteed signal. The two stability bounds enter through
\begin{equation}\label{eq:newpar}
 \ell=L\wedge (J/w),\qquad \kappa=J\wedge (L/w),\qquad d=\ell\kappa/w .
\end{equation}
Here $\wedge$ and $\vee$ denote minimum and maximum. Logarithms are natural unless indicated. The scalar $d$ satisfies $d\ge\ell^2\vee\kappa^2$. Define four costs
\begin{equation}\label{eq:four}
 \mathsf G_K=\frac{d^2}{K},\qquad
 \mathsf R=\frac{b_*^2\kappa^2}{w^2},\qquad
 \mathsf S=\frac{\ell^2\sqrt M}{w^2},\qquad
 \mathsf H=d^{3/2}.
\end{equation}

A single Gram entry accounts for $\mathsf G_K$ and $\mathsf R$.
More readings of the same input help relate two weak measurements,
but variation across inputs persists. A search among $M$ probe
directions costs $\mathsf S$. Fitting the projection onto many retained
features can cost $\mathsf H$ even with just one probe.

\begin{theorem}[Preassigned replication counts]\label{thm:pre}
In both classes, uniformly in $K,L,J$,
\begin{equation}\label{eq:pre}
 \boxed{\displaystyle n_{\rm pre,K}(\delta)\asymp
  \mathsf G_K\vee\mathsf R\vee\mathsf S\vee\mathsf H.}
\end{equation}
Groups of several preassigned sizes suffice even when the
private input coordinate is hidden. The lower bound allows visible inputs.
\end{theorem}

\subsection{Choosing an input to revisit}\label{sec:policies}
Allow the next call to depend on earlier responses. Set
\begin{equation}\label{eq:room12}
 \begin{aligned}
 R_*&=1\vee(M^{3/4}w/\ell),\qquad \Lambda_H=\log\{e(K\wedge d)\},\\
 j_S&=\log\{e(K\wedge(\ell^2/b_*^2)\wedge R_*)\}.
 \end{aligned}
\end{equation}

\begin{theorem}[History-dependent replication]\label{thm:adaptiveK}
In both classes, uniformly in $K,L,J$,
\begin{equation}\label{eq:adK}
 \boxed{\displaystyle n_{\rm ad,K}(\delta)\asymp
 \mathsf G_K\vee\mathsf R\vee
 \frac{\mathsf S}{\sqrt{j_S}}\vee\frac{\mathsf H}{\sqrt{\Lambda_H}}.}
\end{equation}
\end{theorem}

Again the upper bound holds with hidden inputs and the lower
bound with visible inputs.
Section~\ref{sec:procedure} proves the preassigned upper bound,
Section~\ref{sec:prooflower} gives both lower bounds and
Section~\ref{sec:screening} proves the adaptive upper bound.

\textbf{How the search gain disappears.}
In the full class let $a=s+p/2<3/4$, $J=1$ and $1\le L\le M^a$.
Write $\ell/w=M^b$. Then $\kappa=1$, so search determines the
budget. Substitution in \eqref{eq:adK} gives, even for varying $b$,
\begin{equation}\label{eq:transition10}
 n_{\rm ad,K}\asymp
 \frac{M^{2b+1/2}}{\sqrt{1+\min\{\log K,\,2(b-a+s)\log M,\,
                          (3/4-b)_+\log M\}}}.
\end{equation}
The three limits in the denominator come from available visits,
residual size and distance to the transition, respectively.
With $K=\infty$ the ratio $n_{\rm pre,K}/n_{\rm ad,K}$ is of order $\sqrt{\log M}$ for
fixed $b<3/4$. At $\ell/w=M^{3/4}/(\log M)^\rho$ with fixed
$\rho>0$ it falls to $\sqrt{\log\log M}$, and at
$\ell/w\asymp M^{3/4}$ it is bounded. For fixed $b<3/4$
even an arbitrarily slowly diverging $K$ below the two other
limits in \eqref{eq:room12} gives a saving of order $\sqrt{1+\log K}$.

\textbf{When to stop replicating.}
For preassigned counts, increasing $K$ reduces the budget in
inverse proportion to $K$ until $\mathsf G_K$ reaches the
largest of the other three costs. This occurs at
\begin{equation}\label{eq:saturation}
 K_{\rm sat}\asymp
  2\vee\min\{\ell^2/b_*^2,\ \kappa^2/\sqrt M,\ \sqrt d\}.
\end{equation}
Thus if $\kappa^2\le\sqrt M$, pairs attain the preassigned rate
for every $K$. The depth $\ell^2/b_*^2$ suggested by the
residual alone can substantially overstate the useful depth.
At the same $K$, an adaptive policy can improve the order
only when $\mathsf S\vee\mathsf H$ dominates $\mathsf G_K\vee\mathsf R$.

If $s+p/2\ge3/4$ then $R_*=1$ for all $L,J$ since $\ell\ge1$.
Only projection can then benefit from adaptive allocation.
At $p=s=2$ in the interior, $L=J=M$ gives $d=M^5$,
$\mathsf S=M^{17/2}$ and $\mathsf H=M^{15/2}$. Both budgets
are of order $M^{10}/K\vee M^{17/2}$, even for $K=\infty$.

The cutoff on $\delta$ is uniform even for $K=\infty$ or one
infinite stability bound (Section~\ref{sec:highfree}). Since
$b_*^{-1}\le d$ and $\ell^2\le d$, the budget ratio
$n_{\rm pre,K}/n_{\rm ad,K}$ is at most $C\sqrt{\log(ed)}$. In the interior bounded $L$ gives
bounded $j_S$, $\mathsf H/\mathsf R=\ell^2/\sqrt d=O(1)$ and
$\mathsf G_2/\mathsf R=\ell^2/2$. Pairs are then optimal even
with unlimited revisits.

\begin{figure}[!b]
\centering
\includegraphics[width=0.94\linewidth]{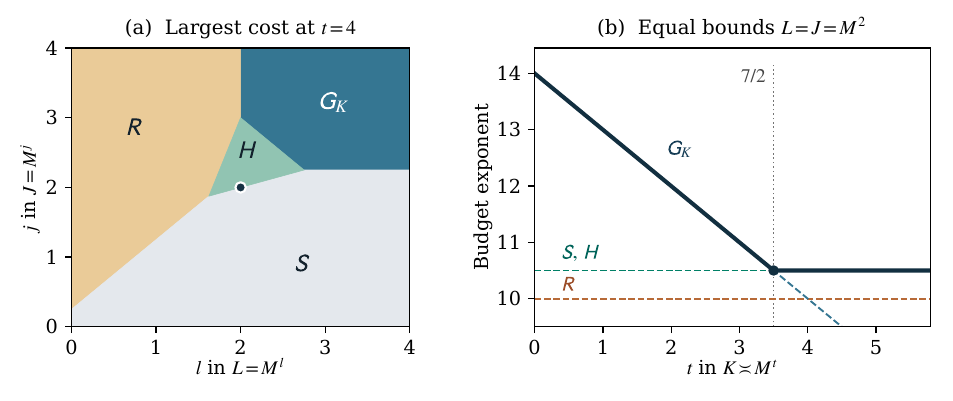}
\vspace{-4pt}
\caption{Budget exponents in the interior for $p=s=2$. Left, the term attaining \eqref{eq:exponents} at $K\asymp M^4$ when $L=M^l$, $J=M^j$. Here $a=\min(l,j+3)$ and $c=\min(j,l+3)$. Right, at $l=j=2$ the exponent falls from $14$ to $21/2$ as $t$ increases to $7/2$. The dashed lines show individual terms. The solid line describes both policies at the level of powers of $M$.}\label{fig:replication}
\end{figure}

\textbf{Budget exponents.}
Suppose $\ell=M^{a+o(1)}$, $\kappa=M^{c+o(1)}$, $K=M^{t+o(1)}$. Put $q=s+p/2$ and let $v=s$ in the full class and $v=0$ in the interior. For either policy the exponent of the budget in $M$ is
\begin{equation}\label{eq:exponents}
 \max\big\{2(a+c+q)-t,\ 2c+2q-2v,\ 
       2a+2q+1/2,\ 3(a+c+q)/2\big\}.
\end{equation}
For unlimited revisits omit the first entry.
Figure~\ref{fig:replication} shows which term controls the budget.

\textbf{What a fixed limit implies.}
Define the paired cost
\begin{equation}\label{eq:rate}
 \cN_s(x)=\frac{\ell^2}{w^2}(\sqrt M\vee\kappa^2).
\end{equation}
For fixed $K\ge2$, Theorems~\ref{thm:pre} and~\ref{thm:adaptiveK} give both budgets of order $\cN_s(x)$ with constants depending on $K$. Pairs suffice by applying Theorem~\ref{thm:pre} at $K=2$. A single response fails even for $L=J=1$, as shown in Section~\ref{sec:prooflower}. With both bounds infinite there is no uniform finite budget, by letting both finite bounds grow in the lower bound.

\section{A test with preassigned counts}\label{sec:procedure}

We prove the upper bound of Theorem~\ref{thm:pre}. The test uses deeper groups to fit the projection and pairs to validate it. These tasks impose different requirements on replication.

\subsection{Computing a score at one resolution}\label{sec:sgd}
First consider a scale $b$. In the full class let $\delta\le b\le1$, and in the interior take $b=1$. Use $x_b=\sqrt{b\delta}$ and recalculate $M_b,w_b,\ell_b,\kappa_b,d_b$ at $x_b$. In this subsection we suppress the subscript. Our local alternative is $d_0\ge c_* x$ for a fixed $c_*>0$. Use $m\asymp M$ as in Section~\ref{sec:rates}. We will need the following more flexible version of the budget calculation.

\begin{lemma}[Group size and computation]\label{lem:sgd}
Let the integers $g,k$ satisfy
\begin{equation}\label{eq:computek}
 1\le g\le k,\qquad 2k\le K,\qquad kg\le d,\qquad
                  k\sqrt M\le\kappa^2 .
\end{equation}
Suppose $z\lesssim\ell/\sqrt g$ under both hypotheses. Groups of $2k$ responses and independent pairs suffice to test the local hypotheses with $O(d^2/g)$ calls.
\end{lemma}

The distinction between $k$ and $g$ lets us use a single set of observations for different values of $b$. Only $k$ determines the number of responses at an input. When $b$ is specified and $z\lesssim b$, we can take $g=k$ of order $K\wedge(\ell^2/b^2)\wedge(\kappa^2/\sqrt M)\wedge\sqrt d$ whenever $\kappa^2\ge\sqrt M$. If $\kappa^2<\sqrt M$, the paired branch proved below uses $O(\ell^2\sqrt M/w^2)$ calls.

\textbf{The procedure.}
Choose a small fixed $\lambda_*>0$ and then a small $c>0$. Set
\[
 \lambda=\lambda_*/d,\quad \eta=c kg/d,\quad
 N=\lceil c^{-3/2}d^2/(kg)\rceil,\quad N_v=\lceil c^{-3/2}d^2/g\rceil .
\]
Starting at $\beta_0=0$, take a fresh input at every step. Write $\bar F_{t1},\bar F_{t2}$ for the feature averages in its two halves, each of length $k$. Compute
\begin{equation}\label{eq:iter}
 \beta_{t+1}=(1-\eta\lambda)\beta_t+
 \eta\bar F_{t1}\{h_t/\ell-\langle\beta_t,\bar F_{t2}\rangle\},
 \qquad \bar\beta=N^{-1}\sum_{t=0}^{N-1}\beta_t.
\end{equation}
Estimate a vector $\widehat\nu$ by averaging
$(h-\ell\langle\bar\beta,F(Z_1)\rangle)\Psi_m(Y_2)$ on $N_v$ fresh pairs.
Run the entire procedure a second time with independent observations. Reject when
$\langle\widehat\nu_1,\widehat\nu_2\rangle$ exceeds a suitable constant times $w^2$. The two fits must also be independent. The complete budget is $4kN+4N_v$.

\begin{proof}[Proof of Lemma~\ref{lem:sgd}]
Let $G=Q^*Q$, $H_\lambda=G+\lambda I$ and
\[
 \theta_\lambda=H_\lambda^{-1}Q^*h,\qquad
 A_\lambda=H_\lambda^{-1}Q^*D_m,\qquad
 \nu_\lambda=D_m^*(h-Q\theta_\lambda).
\]
These population quantities are used only in the analysis. Spectral calculus and \eqref{eq:bridges} give
\begin{equation}\label{eq:lambdabias}
 \|\nu_\lambda-\nu_m\|\lesssim
 \min\{\lambda LJ,\sqrt\lambda L,\sqrt\lambda J\}.
\end{equation}
Indeed, the ridge residual between two copies of $Q$ has operator norm at most $\lambda$, and with $Q$ on just one side its norm is at most $\sqrt\lambda/2$ on the fitted space. Target coverage allows the last bound even when $L=\infty$. Discard infinite terms. The minimum is at most $C\sqrt{\lambda_*}w$. Also $\|\theta_\lambda\|\lesssim\ell$, $\|A_\lambda\|_{\op}\lesssim\kappa$ and $\|QA_\lambda\|_{\op}\lesssim1$. For the first two bounds use the smaller of the bridge bound and $C/\sqrt\lambda$. If $\ell<L$ then $d=\ell^2$, and if $\kappa<J$ then $d=\kappa^2$. In what follows constants may depend on $\lambda_*$.

\textbf{A bound on the iterates.}
Put $v=\theta_\lambda/\ell$, $f=\EE[F\mid X]$, $e_t=\beta_t-v$ and $T=I-\eta H_\lambda$. The residual at $v$ satisfies
\[
  h/\ell-Qv=r_0+r_1,\qquad
  \|r_0\|_\infty\lesssim g^{-1/2},\quad \|r_1\|_2^2\lesssim1/(kg).
\]
Take $r_0=(h-P_Zh)/\ell$ and use the endpoint assumption. The other term has squared norm $O(1/d)$ by the target bridge when $\ell=L$. Otherwise use $\|P_Zh-Q\theta_\lambda\|\le1$ and $d=\ell^2$.

Let $\xi_t$ be the random product in \eqref{eq:iter} minus its conditional expectation given the past. Independence of the halves given the input yields
\[
 e_{t+1}=Te_t+\eta\xi_t,\qquad
 S_{t+1}=TS_tT+\eta^2\EE[\xi_t\otimes\xi_t],
 \quad S_t=\EE[e_t\otimes e_t].
\]
We claim that for a constant $C_1$ there are positive operators $R_t$ with
\begin{equation}\label{eq:trcontrol}
 S_t\preceq C_1(\eta/g)I+R_t,\qquad
 \max_{t\le N}\operatorname{tr}R_t+
      \eta\sum_{t<N}\operatorname{tr}(GR_t)\le C_1 .
\end{equation}
Only the second term in the operator bound will be controlled in trace.

For the induction suppose $S_t\preceq I/g+R_t$ with $\operatorname{tr}R_t\le H_0$, where $H_0>2\|v\|^2+1$ is fixed. Then $\|\EE[\beta_t\otimes\beta_t]\|_{\op}\le C_{H_0}$. Conditional on the new input, with expectation also over the previous iterates, the second moment of the scalar residual in \eqref{eq:iter} is at most $C_{H_0}/g+C\{r_1(X)^2+\langle f,R_t f\rangle\}.$ The noise contribution is bounded by $C_{H_0}\operatorname{tr}(\operatorname{Cov}(F\mid X))/k$ since the new input is independent of the past. Multiply by the conditional second moment $f\otimes f+\operatorname{Cov}(F\mid X)/k$ of the other half. Using bounded features and centering gives a positive $W_t$ with
\begin{equation}\label{eq:wt}
 \EE[\xi_t\otimes\xi_t]\preceq C_{H_0}G/g+W_t,\qquad
 \operatorname{tr}W_t\lesssim_{H_0} 1/(kg)+\operatorname{tr}(G R_t).
\end{equation}
Set $R_0=v\otimes v$ and $R_{t+1}=T R_t T+\eta^2 W_t$. The other term is bounded by $C_{H_0}(\eta/g)I$ since $\eta\sum_{j\ge0}T^jGT^j\preceq I$. For small $c$, $T^2\preceq I-\eta H_\lambda$, and consequently
\[
 \operatorname{tr}R_{t+1}+\tfrac12\eta\operatorname{tr}(GR_t)
 \le\operatorname{tr}R_t+C_{H_0}\eta^2/(kg).
\]
As $N\eta^2/(kg)=O(\sqrt c)$ and $\eta\le c$, both induction bounds hold for small enough $c$. Summing proves \eqref{eq:trcontrol}.

\textbf{From iterates to a test.}
Write $\bar e=\bar\beta-v$. The conditional score mean differs from $\nu_\lambda$ by $-\ell A_\lambda^*H_\lambda\bar e$, where $H_\lambda\bar e=(e_0-e_N)/(\eta N)+N^{-1}\sum_{t<N}\xi_t .$ For either term we bound the Hilbert--Schmidt norm of its uncentered second moment after multiplication by $\ell A_\lambda^*$. For the endpoint term, \eqref{eq:trcontrol} gives $C\frac{\ell^2\kappa^2}{(\eta N)^2}(1+\eta\sqrt M/g)\lesssim c w^2.$ For the sum of martingale differences, orthogonality, \eqref{eq:wt} and $A_\lambda^*GA_\lambda\preceq C I$ give
\[
 C\left\{\frac{\ell^2\sqrt M}{gN}
 +\frac{\ell^2\kappa^2}{N^2}\left(\frac{N}{kg}+\frac1\eta\right)\right\}
 \lesssim c^{3/2} w^2 .
\]
Here the dimension enters as $\sqrt M$ only on terms controlled in operator norm. Both estimates use $k\sqrt M\le\kappa^2\le d$ and $kg\le d$.

The validation noise adds at most $C\ell^2\sqrt M/N_v$ in the same norm. Indeed, for every fixed validation record the expected squared scalar residual over the fit is at most $C\ell^2$ by the operator norm bound on $\EE[\bar\beta\otimes\bar\beta]$. We may now integrate against the probe outer product. This argument needs no conditional fourth moments. Combining the three estimates gives
\[
 \|\EE[(\widehat\nu-\nu_\lambda)(\widehat\nu-\nu_\lambda)^*]\|_{\rm HS}\lesssim c w^2 .
\]
If $\mu,\Sigma$ denote the mean and covariance of $\widehat\nu$, the inner product of independent runs has mean $\|\mu\|^2$ and variance $2\mu^\top\Sigma\mu+\|\Sigma\|_{\rm HS}^2$. By \eqref{eq:lambdabias} and the last display we can make $\|\mu-\nu_m\|/w$ and $\|\Sigma\|_{\rm HS}/w^2$ arbitrarily small. A threshold at one quarter of the squared lower bound for $\|\nu_m\|$ on alternatives now suffices by Chebyshev's inequality.
\end{proof}

\textbf{The paired branch.}
If $\kappa^2<\sqrt M$, use the same ridge and iteration with
$k=1$, $N=N_v=\lceil C_0\ell^2\sqrt M/w^2\rceil$ and
$\eta=c/\sqrt N$. Bounded features and $\|v\|\lesssim1$ give
$\EE\|\xi_t\|^2\lesssim1+\EE\|e_t\|^2$.
As $\|T\|_{\op}\le1$, iterating
$\EE\|e_{t+1}\|^2\le(1+C\eta^2)\EE\|e_t\|^2+C\eta^2$
bounds the second moments uniformly for $t\le N$.
The telescoping identity and martingale orthogonality now bound
the trace of the fitting error second moment by $C\ell^2\kappa^2\{(\eta N)^{-2}+1/N\} \lesssim \ell^2\sqrt M/N.$ The independent validation contribution has Hilbert--Schmidt norm
at most $C\ell^2\sqrt M/N$ as before. Taking $C_0$ large gives
the claimed test, without any restriction on $z$.

\subsection{Choosing the scale without reallocating calls}\label{sec:preplan}
For a specified $b$ and $z\lesssim b$, Lemma~\ref{lem:sgd} and the paired test give the local cost
\[
 N_b=\max\left\{d_b^2/K,\ b^2\kappa_b^2/w_b^2,\
                \ell_b^2\sqrt{M_b}/w_b^2,\ d_b^{3/2}\right\}.
\]
This proves the interior upper bound. In the full class $b$ is unknown. Two observations complete the proof.

First, $N_*=\sup_{\delta\le b\le1}N_b=N_\delta$. Only the second entry could increase. With $a=1+p/(2s)$ it equals $\min(J^2\delta^{-a}b^{2-a},L^2\delta^{-2a}b^{2-2a})$. For $a\ge2$ both powers are nonincreasing. For $1<a<2$, monotonicity gives
$\kappa_b\le\kappa_\delta$ and $\ell_b\le\ell_\delta$.
Since $\kappa_b w_b\le\ell_b$,
$(\ell_\delta\kappa_\delta)^{3/2}\ge
\ell_b^{3/2}\kappa_b^{3/2}\ge \ell_b\sqrt{w_b}\,\kappa_b^2$.
With $\ell_b\ge1$, this yields
\[
 \frac{b^2\kappa_b^2}{w_b^2 d_\delta^{3/2}}
 \le \frac{b^2 w_\delta^{3/2}}{w_b^{5/2}}
 =\delta^{a/4} b^{2-5a/4}
 \le\max\{\delta^{a/4},\delta^{2-a}\}\le1 .
\]
The high-dimensional cost is what permits evaluation at a single endpoint.

Second, the data can be collected before estimating $z$. If $\kappa_\delta^2<\sqrt{M_\delta}$ use pairs at the finest scale throughout. Otherwise take $g_b=1\vee\lfloor d_b^2/(2N_*)\rfloor$, $k=g_\delta$. Then
\[
 2k\le K,\quad k\le\sqrt{d_\delta},\quad
 k\le\kappa_\delta^2/\sqrt{M_\delta},\quad k\le \ell_\delta^2/\delta^2 .
\]
If $\ell_\delta<L$, then $d_\delta=\ell_\delta^2$ and $z\le1\le\ell_\delta/\sqrt k$. Use the finest scale. This also works when $\ell_\delta=L$ and $u=L/\sqrt k\ge1$.

When $L=\infty$, $\ell_\delta<L$ always holds and we bypass the pilot. For $u<1$ with $L$ finite, reserve an independent pilot of order $N_*$ calls arranged in pairs. Minimize the paired version of $\|h-Qv\|^2$ over $\|v\|\le CL$ and take the positive part, denoted by $\widehat z^2$. The empirical Gram matrix, right hand side and target second moment have errors of order $N_*^{-1/2}$ with any fixed high probability, by second moments in Hilbert--Schmidt, vector and scalar norm. Uniformly over the ball this gives $|\widehat z^2-z^2|\lesssim L^2/\sqrt{N_*} \le u^2 d_\delta^{-1/4}.$ An approximate infimum suffices. If $\widehat z^2\le2u^2$, then $z\le2u$ on this event. Use $b=\delta$, relying on $d_0\ge\delta$. Otherwise round $\widehat z$ upwards to the next point of $\{\delta,2\delta,4\delta,\ldots\}$, capped at one. Then $b\asymp z$ and $d_0^2\gtrsim b\delta$ under the alternative.

For all candidate scales with $\kappa_b=J$, reserve a common collection of groups of size $2k$ and independent validation pairs, twice. Use Lemma~\ref{lem:sgd} with $g=g_b$. Indeed $g_b\le k$, $k\sqrt{M_b}\le J^2$ and $g_b\le\ell_b^2/b^2$. If $g_b>1$ then $kg_b\le d_\delta^2d_b^2/(4N_*^2)\le d_b$. Otherwise $k\le\sqrt{d_\delta}\le d_b$, since $w_b\le\sqrt{w_\delta}$ and $L,J\ge1$. Each fit and evaluation uses prefixes of these collections costing $O(d_b^2/g_b)=O(N_*)$ calls. We pay for all reserved data.

On the remaining scales $\kappa_b=L/w_b<J$, we have $\ell_b=L$ and $d_b=L^2/w_b^2$. Allocate separate batches of the local sizes for these scales. The four costs are proportional to powers of $b$ with exponents $-2a,2-2a,-a-1/(4s),-3a/2$, all strictly negative. Their sum over this dyadic range is $O(N_*)$. If the finest scale belongs to this range, $N_\delta=N_*$ gives the prescribed $k$ there. Thus all counts are set before the pilot. Conditional on the pilot we perform just one independent test. Allocating a small fixed part of each error probability to pilot failure completes the upper bound.

\section{Why the four costs are necessary}\label{sec:prooflower}

We give the proof of the lower bounds, with the probability estimates for the longer constructions in the supplement. A private random variable can be generated from the uniform coordinate of each input. A random permutation of fine cells in that coordinate, followed by independent shifts within cells, makes the visible experiment arbitrarily close to one in which the coordinate carries no information about the private variables. With $N_{\rm cell}$ cells the cost in total variation is at most $n(n-1)/N_{\rm cell}$ for $n$ calls, irrespective of the number of revisits. The projections and their norms are invariant under such relabeling. See Section~\ref{sec:hide}. We can thus work with hidden inputs, closing each family under relabelings for the visible lower bound.

\subsection{One Gram entry}
Take $b=1/4$ in the interior and a sufficiently large constant times $\delta$ in the full class. Set $a=b\lambda_0\asymp x$ with $\lambda_0\le1/8$, using the same $b$ on both sides. Let $S,T,R$ be private fair signs independent of the fair public label $H$. Under the null they are independent of each other. Under the alternative tilt their joint law by $1+\lambda_0 ST$. Take $h=H$. For centered, bounded, orthonormal output functions $g_1,g_2,f_1$, use the conditional density $1+\eta_0\{(H+bS)g_1/\ell+(R+\tau T)g_2/\kappa+R f_1\}.$ Here $g_1,g_2$ are functions of the retained coordinate and $f_1$ is a function of a separate raw coordinate. Take a small fixed $\eta_0$. Use $F=(g_1,g_2)$ and introduce the probe $f_1$ at resolution of order $M$. Rounding this resolution changes only constants. For clarity write $\rho=0$ or $\lambda_0$ and put
$B_2=1+\tau^2$, $D_Z=1+b^2(1-\tau^2\rho^2/B_2)$,
$D_Y=1+b^2(1-\rho^2)$. The retained nonconstant directions are
$C=H+bS$ and $V=R+\tau T$. The raw range adds $R$. Hence $P_ZH=(C-b\tau\rho V/B_2)/D_Z,\qquad P_YH=(C-b\rho T)/D_Y .$ It follows that $d_0^2=b^2\rho^2/(B_2D_ZD_Y)$ and $z+y\asymp b$.
Each residual has supremum norm at most $(b+1+\rho)b$ and norm at
least $b\sqrt{(1-\rho^2)/(1+b^2)}$. Thus both endpoint ratios
are below two. Also $P_ZR=V/B_2-(b\tau\rho/B_2)P_ZH$ and
$\|R-P_ZR\|^2=\tau^2(1/B_2-b^2\rho^2/(B_2^2D_Z))\asymp\tau^2$.
This gives the required residual spectrum and exact approximation
after activation. Before activation $d_0\lesssim x$ suffices.
The coefficient norms for the two projections are
$O(\ell+w\kappa)$ and $O(\kappa+w\ell)$, giving the two bridges.
The loss is zero under the null and of order $a^2/b$ under the
alternative. Choose constants to ensure separation. In the interior
$z>1/5$ for small $\delta$. Averaging over the private variables
gives the same single-response density $1+\eta_0 H g_1/\ell$
on either side, proving the single-response claim as well.

Reveal $R$ and supply independent noisy signs at each visit, conditional on the private signs, with means $u S$ and $v T$, where $u=b/(2\ell)$ and $v=\tau/(2\kappa)$. Replacing $bS/\ell,\tau T/\kappa$ in the density by twice the two readings simulates the original response after averaging. Under the null let $m_i,q_i$ be the posterior means of $S,T$ at input $i$. The likelihood ratio for the whole adaptive record is $\mathcal L=\prod_i(1+\lambda_0 m_i q_i).$ The choice probabilities cancel for a given history. The two posteriors factor under the null. Each posterior mean is a martingale. For a new reading $D$ of the first sign, $m'=(m+uD)/(1+umD)$, so the conditional variance of the increment is at most $C u^2$. Write $A_i,B_i$ for the two conditional increment variances. Conditional independence gives the increment variance of $m_iq_i$ as $q_i^2A_i+m_i^2B_i+A_iB_i$.

The sum of the terminal second moments of $m_i$ is at most $Cnu^2$, and the analogous bound holds for $q_i$. Since each input is visited at most $K$ times, the maximal inequality for the stopped martingales bounds the sum of the expected pre-visit squares of $m_i$ by $4CKnu^2$. Expanding $-\log\mathcal L$ and using the zero means of the products gives
\[
 {\rm KL}(P_0,P_1)\lesssim\lambda_0^2\sum_i\EE_0 m_i^2 q_i^2
 \lesssim n\lambda_0^2\min\{Ku^2v^2,u^2,v^2\}.
\]
The latter two bounds use the terminal squares and $|m_i|,|q_i|\le1$. The two-point testing inequality gives both $\mathsf G_K$ and $\mathsf R$, even with adaptive visits.

\subsection{An unknown direction}
In Section~\ref{sec:strong} a raw measurement supplies noisy versions of $m\asymp M$ private signs. The retained channel weakly measures a linear combination of these signs and one further private sign. Its coefficient may be arbitrarily small without changing the projection space. The construction puts the residual probe eigenvalue at order $\tau^2$. The direction of the combination is unknown. With preassigned counts $k_i$, the likelihood cross moment for two directions has one factor per input. Its dependence on the two directions is through their inner product. Mixing independent sign directions bounds the second moment by $\exp\{C n^2 w^4/(\ell^4 m)\},\qquad n=\sum_i k_i.$ Thus $\mathsf S$ calls are necessary. For adaptive visits,
Section~\ref{sec:strong} bounds the information carried by
the rows selected from the history. This gives the lower
bound $\mathsf S/\sqrt{\Lambda_S}$, where
$\Lambda_S=M\wedge\log\{e(K\wedge(\ell^2/b_*^2))\}$.

\textbf{Why an unknown projection can remove the search gain.}
In Section~\ref{sec:common} a policy can query any category.
One shared component limits information at frequently visited
categories. A second one matches their marginal variances under
the two Gaussian mixtures. A sparse graph bounds the predictable
covariance of the null score. Mixing across two halves of the
categories and integrating the score tails against the allocation
weights gives a second lower bound
\begin{equation}\label{eq:strongall}
 n_{\rm ad,K}\gtrsim\mathsf S/\sqrt{\log(eR_*)}.
\end{equation}
Since $\log(eR_*)\le1+\tfrac34\log M\le M$, the two bounds
give $\mathsf S/\sqrt{j_S}$ by \eqref{eq:room12}.

\subsection{Projection onto many retained features}
Let $D\asymp d$. Give each input an independent row $f_i$
uniform on $\{\pm D^{-1/2}\}^D$. Two shared Gaussian directions
induce dependence between rows. Changing their covariance and
offsetting it by the covariance of two private effects preserves
the entire marginal record of each input. After simulating bounded
readings from Gaussian measurements, we compare both priors to a
common reference with independent rows.

Section~\ref{sec:generalhigh} shows where the logarithm enters.
For preassigned counts $k_i$ the conditional divergence is
bounded on a good row list by a constant times
\[
 \sum_{i\ne l}(1\wedge k_i/D)(1\wedge k_l/D)
                      \langle f_i,f_l\rangle^2 .
\]
The expectation of this sum over the unconditioned row list is at most $n^2/D^3$. With adaptive counts,
conditioning on the final allocation would discard information.
We bound the predictable likelihood increments instead. A
simultaneous bound over subsets controls the row sum, and a
martingale maximal bound costs a factor $\log D$.

For $K\le\sqrt d$, the Gram cost dominates $\mathsf H$.
Otherwise $\Lambda_H\asymp\log d$. We need the comparison only
when $\mathsf H\ge\mathsf R\vee\mathsf S$, since
$\ell^2/b_*^2\le d^3$ implies $\Lambda_S\le3\Lambda_H$.
Then $\ell^2\ge b_*^2\sqrt d$ and $\kappa^2\ge\sqrt{dM}$.
The construction works when $d\le M^{A_s}$ for any fixed $A_s$.
For larger $d$, take $A_s$ as in Section~\ref{sec:highfree}.
A bounded random effect and an additional fitted feature there
allow arbitrary growth of the stability bounds. The two arguments
give $\mathsf H$ for preassigned counts and
$\mathsf H/\sqrt{\Lambda_H}$ for adaptive visits, completing the
lower bounds in Theorems~\ref{thm:pre} and~\ref{thm:adaptiveK}.

\section{Adaptive upper bounds}\label{sec:screening}

\subsection{The projection cost at intermediate depths}\label{sec:upperH}
We first reduce the projection cost while paying the full
search cost. Write $\mathsf A_K=\mathsf G_K\vee\mathsf R\vee\mathsf S$.

\begin{proposition}[Adaptive projection]\label{prop:projection}
In both classes, uniformly in $K,L,J$,
\begin{equation}\label{eq:jointcost}
 n_{\rm ad,K}\lesssim
 \mathsf A_K\vee\mathsf H/\sqrt{\Lambda_H}.
\end{equation}
\end{proposition}

Sections~\ref{sec:toolsH} and~\ref{sec:free9} prove this bound
under the original moment assumptions. By Section~\ref{sec:prooflower}
it is sharp if $\ell/w\gtrsim M^{3/4}$ or if
$\mathsf S\lesssim\mathsf G_K\vee\mathsf R\vee\mathsf H/\sqrt{\Lambda_H}$.
For $s=p=2$ in the interior, $L=J=M^3$, $d=M^9$ and
$K\asymp\sqrt d\,(\log d)^c$ with fixed $c>0$, we obtain
\[
 n_{\rm pre,K}\asymp d^{3/2},\qquad
 n_{\rm ad,K}\asymp d^{3/2}(\log d)^{-\min(c,1/2)} .
\]
At $c=1/2$ the Gram cost stops determining the rate.

\textbf{How the test handles large conditional means.}
Section~\ref{sec:free9} first separates output directions by
their measured variation and changes the group size in a
stochastic gradient accordingly. A second iteration estimates
the correction to a preliminary fit. Sharing some observations
isolates one product of estimation errors that still needs
screening.

The main difficulty is the bias of the screen on a small set
of inputs. Its linear approximation can fail precisely where
a large fraction of that product is concentrated. The test
groups candidates whose features have large inner products.
It uses extra readings on a random sample of these groups to
estimate their contribution. On the remaining vectors the
average fourth power of the inner products is small. At each step
we contract their fourth moment tensor with three independent
pilot estimates and remove inputs with large contractions.
This localization needs only second moments of the estimates.

\subsection{Search under second moments}\label{sec:upperS}
The next lemma lets the search procedure compare independent
fits around a common centre. A row represents a direction in
which a fitting error might be large. Two records per update
suffice to identify exceptional rows by exchanging records.

\begin{lemma}[Selecting rows by exchanges]\label{lem:swap13}
Condition on the common data. For each of at most $M^b$ rows let
\[
 F(Y)=\mu+\sum_{1\le |S|\le r} f_S(Y_S),\quad
 V_j=\sum_{|S|=j}\EE f_S^2,\qquad V=\sum_j V_j,
\]
where $Y_i$ are independent, $r,b$ fixed, and each kernel integrates
to zero in every argument separately. Suppose for every nonempty $J$
\[
 \sum_{S\supseteq J}\EE[f_S^2\mid Y_J]\le d=M^{-c}
 \quad\text{almost surely},\qquad c>0.
\]
Take two independent copies of the full record list. For fair
independent signs $\epsilon$ use the indicated record at every time,
giving $Y^\epsilon$. Let $W=\Var_\epsilon F(Y^\epsilon)$ conditional
on the pairs. For any fixed $\eta,B>0$, except with probability
$O(M^{-B})$, simultaneously on all rows, $V\le M^\eta(W+d),\qquad W+|F(Y^*)-\mu|^2\le M^\eta(V+d)$ for any fixed number of fresh runs $Y^*$. Also $\EE W\le V$.
\end{lemma}

\begin{proof}
Write $F_j=\sum_{|S|=j} f_S$, $\chi_S=\prod_{i\in S}\epsilon_i$,
$D_S=\EE_\epsilon\chi_S f_S(Y^\epsilon_S)$ and
$A_j=\sum_{|S|=j}D_S^2$. Distinct choices in this signed average
are orthogonal by centering, so $\EE A_j=2^{-j}V_j$.
By Jensen the nonnegative kernels $D_S^2$ obey the same slice
bound $d$ given the pairs indexed by $J$. For fixed integers $p\ge1$, $\EE|A_j-\EE A_j|^{2p}\lesssim_{r,p}d^p(V_j+d)^p .$ Indeed in the centered expansion an isolated set in the intersection
graph gives zero. Order each connected component from a root so
each subsequent set meets an earlier one. There are $k\le p$ roots
and only boundedly many orders and root positions. Bound each
factor by $D_S^2+\EE D_S^2$ and sum in reverse order. Given the
pairs on the earlier union $I$, summing conditional expectations
over $S$ meeting $I$ costs $O_{r,p}(d)$ by grouping by the exact
nonempty intersection with $I$, since $|I|\le2pr$. Roots are disjoint
from $I$ and cost $O(V_j)$ each. This bounds the moment by
$C_{r,p}\sum_{k=1}^p V_j^k d^{2p-k}$.

Conditional on all first records, $2^j\sum_{|S|=j}D_S$ averages
to $F_j$ on those records, taking the first sign positive.
Swapping pairs multiplies $D_S$ by $\chi_S$ and preserves joint law.
Hence by Jensen and random swaps $\EE|F_j|^{2p}\lesssim_{r,p}\EE A_j^p\lesssim_{r,p}(V_j+d)^p .$ Here for a sign polynomial $\sum a_S\chi_S$ the squared $L^{2p}$
norm is at most $\sum (2p-1)^{|S|}a_S^2$, by conditioning on one
sign at a time, expanding
$\EE_\epsilon|a+\epsilon b|^{2p}\le(a^2+(2p-1)b^2)^p$
and using the triangle inequality in $L^p$.

Take $0<\alpha<\eta/(2r+2)$. By these moments, Jensen and a
union bound with $p$ large, simultaneously
\[
 V_j\lesssim_r A_j+M^\alpha d,\qquad
 \EE_\epsilon F_j(Y^\epsilon)^2+|F_j(Y^*)|^2
       \lesssim M^\alpha(V_j+d).
\]
For the first bound when $V_j>M^\alpha d$ use the centered moment
at half the mean. The degree-$j$ sign projection of $F_j$ has
squared norm $A_j$, and lower orders have zero such projection.
Thus $A_j\lesssim_r W+\sum_{l>j}\EE_\epsilon F_l(Y^\epsilon)^2$.
Descend from $r$ to one and sum. Total variance gives $\EE W\le V$.
\end{proof}

Mark when $W>M^{-c/2}$. Taking $\eta=c/24$, with high probability all rows with
$V\ge M^{-c/3}$ are marked, while unmarked rows have deviations
at most $M^{-c/5}$ on fresh runs. The expected marked mass is
at most $M^{c/2}$ times the weighted sum of $V$ for fixed weights.
If only $\widetilde F$ is observed with
$\max_{\rm rows}|\widetilde F-F|\le M^{-c/3}$ with probability
$1-o(1)$ per run, mark instead when
\[
 \Pr_{\epsilon,\epsilon'}\{|\widetilde F(Y^\epsilon)-
    \widetilde F(Y^{\epsilon'})|>M^{-c/4}\}>p_r
\]
for independent choices on the same pairs. For the exact difference
the conditional second moment is $2W$ and the fourth is $O_r(W^2)$
by the sign bound. Thus it exceeds $\sqrt W$ in magnitude with
probability at least $4p_r$ when $W>0$, for small fixed $p_r$.
With high probability the conditional probability of either
approximation failing anywhere is below $p_r/2$, by Markov.
Hence $W>4M^{-c/2}$ suffices for marking and marking requires
$W\gtrsim_r M^{-c/2}$ by Chebyshev. The same detection and
fresh-run conclusions follow. The expected mass times the indicator
of this good event satisfies the same bound up to constants. All sign choices reuse the same two records
per time.

\textbf{Completion of the proof of Theorem~\ref{thm:adaptiveK}.}
To see when search needs a separate procedure, put
$t=\kappa^2/\sqrt M$, $h_0=\ell^2/b_*^2$ and write
\begin{equation}\label{eq:localprice}
 j=j_S\wedge(K/t)^2\wedge(h_0/t)^2,\qquad
 \mathsf S/\sqrt j=\mathsf G_K\vee\mathsf R\vee\mathsf S/\sqrt{j_S}.
\end{equation}
If $j$ stays bounded, Proposition~\ref{prop:projection} suffices
because $\mathsf S\lesssim\mathsf S/\sqrt j$. Suppose $j\to\infty$.
Then $\ell/w=o(M^{3/4})$, so $s+p/2<3/4$.
Both bridges are available at their original bounds. Indeed
$\ell<L$ would imply $\ell/w\ge w^{-2}$, while $\kappa<J$
would imply $t/h_0\ge b_*^2/(w^2\sqrt M)\ge M^{p-1/2}$
by \eqref{eq:newpar}, contradicting $t/h_0\le j^{-1/2}$.
Hence $\ell=L$, $\kappa=J$ and $t\le h_0\le(\ell/w)^2 M^{-p}$.
With $\kappa_0=\kappa\vee(M/j)^{1/4}$ redefine
$d=\ell\kappa_0/w$, $g=\kappa_0^2\sqrt{j/M}\ge1$ in this local argument.
Take $N=\lceil A d^2/g\rceil$, $\sigma=N^{-1/2}$ and
$k=1\vee\lfloor g/2\rfloor$. Thus $2k\le K$, $g\le h_0$.

The role of $R_*$ in the upper bound is now explicit. Since
$N\asymp A\mathsf S/\sqrt j$ and $j\to\infty$,
\[
 \frac{1}{M\sigma}\asymp\frac{\sqrt A}{R_*j^{1/4}},\qquad
 R_*\ge e^{j-1}.
\]
Consequently for any fixed $C>0$ we can choose $c_U>0$ so
that $\exp(C c_U j)/(M\sigma)=o(1)$ in Section~\ref{sec:search10}. The same $R_*$
limits the gain in the lower bound \eqref{eq:strongall}.

The test needs $z/\ell\lesssim g^{-1/2}\wedge U^{-300000}$,
where $U=\exp(c_Uj)$. This holds in the interior. In the
full class use the paired pilot in Section~\ref{sec:preplan}
with cutoff $\ell(g^{-1/2}\wedge U^{-300000})$.
Its squared scale error is $O_{\Pr}(\ell^2\sigma)$, negligible
since $\sigma g=o(1)$ and $U$ grows sufficiently slowly.
As there, stay at $\delta$ below twice the squared cutoff.
Otherwise use the selected scale $b\asymp z$ with local parameters
and $h_0=\ell_b^2/b^2$. If $b/\delta$ exceeds a sufficiently
large fixed power of $j$, preassignment suffices there.
Indeed $\mathsf S_b\le\mathsf S(b/\delta)^{-1-p/(2s)}$,
$\mathsf G_K,\mathsf R$ do not increase and
the original costs satisfy
$\mathsf H/\mathsf S\le(\ell/w)M^{-3p/4-1/8}\le M^{-1/8}$
by $t\le h_0$.
Otherwise $\ell_b=L,\kappa_b=J$ for large $M$, the two
logarithms decrease by at most $O(\log j)$, and the local
$\mathsf G_K,\mathsf R$ still do not increase. Thus the local
cost $\mathsf S_b/\sqrt{j_b}$ is covered. If $j_b$ is bounded
use the local preassigned bound since $\mathsf H_b\le\mathsf H$.
For diverging $j_b$ the required residual bound follows from
$z\lesssim b$. These bounds are uniform by subsequence extraction.

Section~\ref{sec:search10} constructs the local test in $O(N)$
calls. After Lemma~\ref{lem:swap13} identifies exceptional rows,
we group the other inputs by their first readings and revisit
a random sample of groups and intersections. Centred Poisson
sums control the screening bias. Interpolation over subsets
of independent fits cancels terms in which a fit occurs twice.
Since $N\asymp\mathsf S/\sqrt j$, \eqref{eq:localprice}
completes the upper bound. \hfill$\square$

\section{Discussion}
The rates separate the value of choosing replication counts
from the value of choosing inputs after observing their responses.
A computational question remains. Can one achieve the same uniform
bounds without enumerating exchanges and fitting simultaneous
constraints over direction nets?

The tests use known stability and smoothness bounds. The companion
article \citep{inference} studies positive tolerances, unknown
smoothness at fixed depth and incomplete coverage. Here the rates
count all calls, including failed candidates. They do not by
themselves calibrate a finite-sample test.

\label{mainend}

\begin{acks}[Correspondence]
Zhiru Zheng is the corresponding author.
\end{acks}

\section*{Statement on AI use}
The authors used generative AI tools, including OpenAI Codex,
to assist with literature searches, checking proof steps, examples,
algorithms and counterexamples, internal numerical checks
(concerning projection identities, stochastic recursions and screening
calculations), and editing the article and supplement. The authors
independently reviewed the proofs line by line, verified all mathematical
arguments, calculations and references, and take full responsibility for
the correctness and originality of the article and its supplement.

\clearpage
\setcounter{section}{0}
\setcounter{subsection}{0}
\setcounter{equation}{0}
\setcounter{theorem}{0}
\setcounter{lemma}{0}
\setcounter{corollary}{0}
\setcounter{proposition}{0}
\setcounter{definition}{0}
\setcounter{remark}{0}
\setcounter{assumption}{0}
\setcounter{example}{0}
\setcounter{figure}{0}
\setcounter{table}{0}
\renewcommand{\thesection}{S\arabic{section}}
\renewcommand{\theequation}{S.\arabic{equation}}
\renewcommand{\thetheorem}{S\arabic{theorem}}
\renewcommand{\thelemma}{S\arabic{lemma}}
\renewcommand{\thecorollary}{S\arabic{corollary}}
\renewcommand{\theproposition}{S\arabic{proposition}}
\renewcommand{\thedefinition}{S\arabic{definition}}
\renewcommand{\theremark}{S\arabic{remark}}
\renewcommand{\theassumption}{S\arabic{assumption}}
\renewcommand{\theexample}{S\arabic{example}}
\renewcommand{\thefigure}{S\arabic{figure}}
\renewcommand{\thetable}{S\arabic{table}}
\renewcommand{\theHsection}{S\arabic{section}}
\renewcommand{\theHequation}{S.\arabic{equation}}
\renewcommand{\theHtheorem}{S\arabic{theorem}}
\renewcommand{\theHlemma}{S\arabic{lemma}}
\renewcommand{\theHproposition}{S\arabic{proposition}}
\renewcommand{\theHcorollary}{S\arabic{corollary}}
\renewcommand{\theHdefinition}{S\arabic{definition}}
\renewcommand{\theHremark}{S\arabic{remark}}
\renewcommand{\theHassumption}{S\arabic{assumption}}
\renewcommand{\theHexample}{S\arabic{example}}
\renewcommand{\theHfigure}{S\arabic{figure}}
\renewcommand{\theHtable}{S\arabic{table}}
\phantomsection
\begin{center}
{\large\bfseries SUPPLEMENTARY MATERIAL}\\[4pt]
{\normalsize\itshape Supplement to Replication and adaptive sampling in tests for representation loss}\\[6pt]
\end{center}
\noindent Sections~\ref{sec:hide}--\ref{sec:free9} below prove Theorems~\ref{thm:pre}--\ref{thm:adaptiveK} and Proposition~\ref{prop:projection}. Section and equation numbers prefixed by S refer to this supplementary material.

\section*{Guide to the proofs}
\begin{center}
\begin{tabular}{@{}lllr@{}}
\hline
Result & Argument & Section & Page\\
\hline
All lower bounds & Visible inputs & \ref{sec:hide} & \pageref{sec:hide}\\
Theorems \ref{thm:pre}--\ref{thm:adaptiveK} & Search with unknown direction & \ref{sec:strong} & \pageref{sec:strong}\\
Theorems \ref{thm:pre}--\ref{thm:adaptiveK} & Uniform row bound & \ref{sec:rowbound} & \pageref{sec:rowbound}\\
Theorems \ref{thm:pre}--\ref{thm:adaptiveK} & Gaussian comparison & \ref{sec:generalhigh} & \pageref{sec:generalhigh}\\
Theorems \ref{thm:pre}--\ref{thm:adaptiveK} & Unrestricted growth & \ref{sec:highfree} & \pageref{sec:highfree}\\
Theorem \ref{thm:adaptiveK} & Search with shared nuisance & \ref{sec:common} & \pageref{sec:common}\\
Theorem \ref{thm:adaptiveK} & Adaptive search & \ref{sec:search10} & \pageref{sec:search10}\\
Proposition \ref{prop:projection} & Scale selection and screening & \ref{sec:toolsH} & \pageref{sec:toolsH}\\
Proposition \ref{prop:projection} & Two stochastic iterations & \ref{sec:free9} & \pageref{sec:free9}\\
\hline
\end{tabular}
\end{center}

\section{Hiding the private coordinate}\label{sec:hide}
Following \citet{relatedColt} (see also \citealp{BM,Shah}), permute
$N$ equal private cells uniformly and shift independently and uniformly
within each cell modulo its length. This unitary relabeling fixes $H$,
preserving model and loss. Precompute $n$ inputs and potential readings,
revealing observations only on request. Given displays in distinct cells the relabeled
coordinates are independent uniforms conditioned on distinct cells.
Thus coupling to hidden inputs costs at most $2\binom n2/N$ in total
variation, including displayed collisions. Close the family under
relabelings and let $N$ grow.

\section{Search with an unknown direction}\label{sec:strong}
Take $m$ a small fixed multiple of $M=x^{-1/s}$ rounded down to a dyadic,
$\tau_m=m^{-p/2}$, and $(b,\lambda)=(1/4,c_*x)$ in the interior
($x=\sqrt\delta$), $(c_*x,1/8)$ in the full class ($x=\delta$).
Fix $c_*$ large then $\delta$ small so $b\le1/4,\lambda\le1/8$.
Set $\rho=b/\ell$, $r=\lambda\tau_m$, $k=K\wedge\lfloor\rho^{-2}\rfloor$,
$j_K=m\wedge\log(ek)$. Since $r\rho\asymp w/\ell$, $b\asymp b_*$
and $j_K\asymp\Lambda_S$ even for $K=\infty$, the claimed preassigned
and adaptive lower bounds are
\begin{equation}\label{eq:strongbudgets}
 \sqrt m/(r^2\rho^2)\asymp\mathsf S,\qquad
 \sqrt{m/j_K}/(r^2\rho^2)\asymp\mathsf S/\sqrt{\Lambda_S}.
\end{equation}

Test $u=0$ against $1/2\le q=\|u\|\le2$ in $\RR^m$.
Independently of a fair sign $H=h(H)$ draw private independent fair
signs $V_1,\ldots,V_m$, then signs $T,S$ with
$\EE[T\mid V]=\tau_m u^\top V$, $\EE[S\mid T,V]=\lambda T$,
valid since $2\tau_m\sqrt m=o(1)$. Set $e_u=u/q$ (arbitrary unit
vector at zero), $W=e_u^\top V-\tau_m qT$, $C_H=H+bS$, $D_0=1+b^2$.
For bounded centered normalized cosines $g,g_1,g_2$ with $g_1\perp g_2$,
give $Y=(Z,A_1,\ldots,A_m)$ conditional density on the unit cube
\begin{equation}\label{eq:strongchannel}
 \tfrac12\prod_{j=1}^m(1+cV_jg(A_j))
 +\tfrac12\{1+(c/\ell)C_Hg_1(Z)+\varepsilon Wg_2(Z)\}.
\end{equation}
Small fixed $c>0$ and $0<\varepsilon\le c/\sqrt m$ ensure positivity.
The marginal density is one and given $H$ the density depends only
on $Z$, preserving the reference posterior. Retain $Z$, fit $F=2g_1/c$,
use zero probes below $m$, then $2g(A_j)/c$ for $j\le m$. Thus
$Q1=C_H/\ell$, $D_mv=v^\top V$, $\|D_m^*D_m\|_{\rm HS}=\sqrt m$
and the probe second moment is $4I/c^2$. No uniform density bound is needed.

\textbf{Geometry.}
The retained span has generators $1,C_H,W$, with $W\perp C_H,H$,
$\EE W^2=1-\tau_m^2q^2$. Hence $P_ZH=C_H/D_0$, $z^2=b^2/D_0$.
Expansion of \eqref{eq:strongchannel} and integration against products
of distinct $g(A_j)$ show the full space adds exactly all functions of $V$.
At zero $W$ depends only on $V$ and $S$ is independent of $V$, giving
$\Delta=0$. Otherwise the full space contains
$T=(e_u^\top V-W)/(\tau_m q)$, while $N=S-\lambda T$ is orthogonal to
$T$ and functions of $V$. Thus $P_YH=(H+bN)/(1+b^2(1-\lambda^2))$,
$y^2=1-1/(1+b^2(1-\lambda^2))$. This gives $\Delta\asymp b\lambda^2$
and $\Delta\ge\delta$ for large $c_*$. Both endpoint ratios are
$\le(b+1+\lambda)/\sqrt{1-\lambda^2}<2$, and $z>1/5$ in the interior.

The bridge coefficients $\ell/D_0,\ell b\lambda\tau_m u^\top/D_0$
work since $\ell\le L$, $\ell w\le J$. The residual probe Gram is
identity on $e_u^\perp$. The remaining eigenvalue is
$\tau_m^2q^2(1-b^2\lambda^2/D_0)$ since
$(I-P_Z)e_u^\top V=\tau_m q(T-b\lambda C_H/D_0)$, spanning the
loss direction on alternatives. This verifies the spectral condition
at active resolutions for every allowed $\varepsilon>0$.
Below $m$ use $\|d_{\rm loss}\|\lesssim b\lambda\lesssim x$.

\subsection{Reduction and the preassigned lower bound}
After Section~\ref{sec:hide} set $\varepsilon=0$ in the data law only,
at coupling cost $O(n\varepsilon\sqrt m)$, arbitrarily small for fixed $n$.
Give $H,V$ on first use and fresh signs $D$ independent given the input,
each of mean $\rho S$. Mixing the product density equiprobably with
$1+c(H/\ell+D)g_1(Z)$ simulates \eqref{eq:strongchannel} after averaging.
As $\EE[S\mid V]=ru^\top V$, integrating this tilt of the sign law gives
the likelihood ratio against the null and update of the initially zero
null posterior mean $m_i$ of $S_i$,
\begin{equation}\label{eq:stronglr}
 \prod_i(1+r m_i u^\top V_i),\qquad
 m_i'=(m_i+\rho D)/(1+\rho m_iD).
\end{equation}
Policy factors cancel at fixed histories. For preassigned counts $k_i$
and seed, null $m_i$ is independent of $V_i$ with
$\EE_0m_i^2\lesssim k_i\rho^2$ by its $O(\rho)$ martingale increments.
The cross moment factors over inputs with terms
$1+r^2\EE_0[m_i^2]\langle u,u'\rangle$. Mixing independent fair
$u_j=\pm1/\sqrt m$, bounding $1+t\le e^t$ and using
$\cosh t\le e^{t^2/2}$ and $\sum k_i\le n$ gives second moment
$\le\exp(Cn^2r^4\rho^4/m)$ for every seed. Total variation proves
the first bound in \eqref{eq:strongbudgets}.

\subsection{Information available to an adaptive policy}
Let $\overline P$ mix $N(0,I_m/m)$ restricted to $\|u\|\le2$.
Removing $\|u\|<1/2$ at the end costs $o(1)$ by Gaussian concentration.

\textbf{Posterior covariance.}
Even omitting any one factor of \eqref{eq:stronglr}, the posterior
density is proportional to $e^{-m\|u\|^2/2}f(u)$ with $f$ log-concave
(ball indicator times positive affine factors). Tilting by $e^{tv^\top u}$
for unit $v$ gives normalizer
$e^{t^2/(2m)}\int e^{-m\|u-tv/m\|^2/2}f(u)\,\dd u$.
The integral is log-concave by successive one-dimensional integration.
Indeed for parallel slices of a jointly log-concave function of masses
$a,b>0$ match normalized quantiles by $y=T(x)$. Integrate the intermediate
slice at $(1-\theta)x+\theta T(x)$. Log-concavity and
$1-\theta+\theta T'\ge(T')^\theta$ give mass $\ge a^{1-\theta}b^\theta$.
Use positive interval interiors, zero masses being immediate.
Two log derivatives thus bound posterior covariance by $I_m/m$.

\textbf{Weighted information.}
Omitting the queried factor gives mean and covariance $\mu_-,\Sigma_-$.
For $V=V_i$, $a=rm_i$, $a'=rm_i'$ the means obey
\[
 \mu=\mu_-+\frac{a\Sigma_-V}{1+aV^\top\mu_-},\qquad
 \mu'-\mu=\frac{(a'-a)\Sigma_-V}
 {(1+aV^\top\mu_-)(1+a'V^\top\mu_-)} .
\]
Both denominator factors exceed $1/2$, so
$|V^\top(\mu_--\mu)|\le2r$. Before sign $t$ on row $i_t$ put
$\omega_t=\rho^2(1-m_{i_t}^2)^2$,
$B_n=n\rho^2$, $A_n=\sum_t\omega_t V_{i_t}V_{i_t}^\top$.
By \eqref{eq:stronglr}, $|m'_{i_t}-m_{i_t}|\le2\sqrt{\omega_t}$.
Fresh $V$ leaves the posterior unchanged. Thus the $\overline P$-martingale
$\mu_t$ starts at zero with squared increments $\lesssim r^2\omega_t/m$,
giving $\EE_{\overline P}\|\mu_n\|^2\lesssim r^2 B_n/m$.
The predictive ratio is $(1+a'V^\top\mu_-)/(1+aV^\top\mu_-)$.
Bound conditional divergence by chi-square, sum by the chain rule,
then apply conditional Jensen after seeing $V_{i_t}$ but before the sign, giving
\begin{equation}\label{eq:strongkl}
 \operatorname{KL}(\overline P,P_0)
 \lesssim r^2\EE_{\overline P}\sum_t\omega_t(V_{i_t}^\top\mu_{t-1})^2+r^4 B_n
 \le r^2\EE_{\overline P}[\mu_n^\top A_n\mu_n]+r^4 B_n .
\end{equation}

\textbf{Simultaneous subsets.}
Except with probability $Ce^{-c'm}$ every subset $I$ of $l\ge1$
of the $n$ possible fresh vectors satisfies
\begin{equation}\label{eq:strongsubset}
 \Big\|\sum_{i\in I} V_iV_i^\top\Big\|_{\op}
 \le C\{l\log(en/l)+m\}.
\end{equation}
Indeed $\EE e^{tv^\top V_i}\le e^{t^2/2}$ for unit $v$ bounds a
small exponential moment of $(v^\top V_i)^2$. Use exponential Markov
over a $1/4$-net of size $9^m$ and $\le(en/l)^l$ subsets, leaving a
summable $e^{-2l}$. By monotonicity take
\begin{equation}\label{eq:strongn}
 n=\left\lfloor c_1\sqrt m/(r^2\rho^2\sqrt{j_K})\right\rfloor,
 \qquad B_n\gtrsim c_1/r^2\gtrsim c_1m^p
\end{equation}
with small fixed $c_1>0$. For $K\le\rho^{-2}$ row weights are
$\le K\rho^2$ with sum $\le B_n$. Apply \eqref{eq:strongsubset}
to the largest $\lceil n/K\rceil$ squared projections along a maximizing
direction to obtain $\|A_n\|_{\op}\lesssim B_n\log(eK)+K\rho^2m$.
Since $m=o(B_n)$, combining with the deterministic $B_nm$ gives
$O(B_n j_K)$.

\subsection{The weight accumulated under unrestricted revisits}
For $K>\rho^{-2}$ put $h_0=\log(e/\rho^2)$, so $j_K\asymp h_0\wedge m$.
The deterministic bound suffices for $h_0\ge m$. Otherwise
$m^p\lesssim B_n\lesssim m^{p+2s+1/2}$ by \eqref{eq:strongn}, hence
$\log n\le C\log m+h_0$ even for superpolynomial $n$.

\textbf{One row.}
At each prefix
$\EE_0[(m_i'-m_i)^2\mid\text{past}]=\rho^2(1-m_i^2)^2/(1-\rho^2m_i^2)$
dominates the next weight. Thus expected remaining weight over the full
sequence is at most one by the bounded martingale. Crossing two more
units has probability $\le1/2$ with overshoot at most one, so restarting
gives conditional tail $Ce^{-c'j}$ at $j$. For fixed $u,V_i$ this
persists up to constants since the remaining likelihood ratio
$(1+r m_{i,\mathrm{end}}u^\top V_i)/(1+r m_i u^\top V_i)\le3$
with $S_i$ hidden.

\textbf{Counting crossings.}
Let $w_i=\sum_{t:i_t=i}\omega_t$, $N_j=\#\{i:w_i\ge j\}$.
Fix $u$, all $V_i$ and the seed. At most $\lfloor B_n\rfloor$ rows
reach one. After the triggering sign expose that row's remaining sequence
for analysis. By conditional independence the enlarged past at each new
crossing reveals only the new row's observed prefix about its sequence.
For $j\ge3$ count crossings whose exposed remainder weighs $\ge j-2$.
This dominates $N_j$ since the crossing weight is at most two.
Stopping at crossings or exhaustion and padding with zeros gives conditional
success probabilities $\le p_j=1\wedge Ce^{-c'(j-2)}$. Thus
$\EE e^{N_j}\le e^{(e-1)B_np_j}$, $\Pr(N_j\ge1)\le B_np_j$.
With $j_0=\lceil C_2(\log(e+B_n)+\log m)\rceil$ for large $C_2$,
except with mixture probability $O(m^{-4})$, all $w_i<j_0$ and
$N_j\lesssim B_ne^{-c'j}+\log m$ for $3\le j\le j_0$.

\textbf{Summation.}
Apply \eqref{eq:strongsubset} to the largest $\lceil B_n/3\rceil$
squared projections for weights capped at three. For the excess
use \eqref{eq:strongsubset} again at each integer level since
$(w_i-3)_+\le\sum_{j\ge3}\ind\{w_i\ge j\}$.
Extend $F(v)=v\log(en/v)$ on $(0,n]$ by $F(0)=0$, $F(v)=n$ above $n$.
\[
 \|A_n\|_{\op}\lesssim B_n h_0+j_0m+\sum_{j=3}^{j_0}F(N_j)
 \lesssim B_n h_0+j_0m+j_0\log m\log(en)\lesssim B_nj_K.
\]
Indeed $F$ is increasing and subadditive,
$\sum_{j\ge3}F(B_ne^{-c'j})\lesssim B_n\sum_{j\ge3}e^{-c'j}(h_0+j)$,
$j_0=O(\log m)$ and $m\log m=o(B_n)$ since $p>1$.
For either cap use $\|\mu_n\|\le2$ and $\|A_n\|_{\op}\le B_nm$ on
exceptions. Equation~\eqref{eq:strongkl} gives
$\operatorname{KL}(\overline P,P_0)\lesssim r^4B_n^2j_K/m+r^4B_n+r^2B_nm^{-3}
\lesssim c_1^2+o(1)$ since $r^2\sqrt m=o(1)$. Take $c_1$ small, apply
Pinsker and remove the small prior ball to get \eqref{eq:strongbudgets}.

\section{A uniform bound for collections of input rows}\label{sec:rowbound}
Both projection comparisons allow selection after inspecting rows.

\begin{lemma}\label{lem:rows}
Let $n\le D^2$ and let $f_1,\ldots,f_n$ have jointly independent
fair entries $\pm1/\sqrt D$. For deterministic $q$ with
$\log(en)=o(q)$ and $q\log(en)=o(D)$, with probability tending to one,
\[
 \sup_{\substack{0\le p_i\le1\\\sum_i p_i\le q}}
 \sum_{i\ne j}p_ip_j\langle f_i,f_j\rangle^2\le Cq^2/D .
\]
\end{lemma}
\begin{proof}
For $m=\lceil q\rceil$, $F_I=(f_i)_{i\in I}$, with high probability
$\|F_I\|_{\op}\le C_0$ for all $|I|\le2m$. The entries of $\sqrt D F_Ix$
for unit $x$ are independent sub-Gaussians of proxy variance one.
Gaussian integration bounds their squared exponential moments by
$(1-2a)^{-1/2}$ at $0<a<1/2$. Sum the $e^{-cD}$ tails over $1/2$-nets
of sizes $5^{|I|}$ and all such sets.

For disjoint $I,J$ of sizes $\le2m$ condition only on $F_I$ with
norm $\le C_0$. For $j\in J$, standard normal $g$ and small $a>0$,
\[
 \EE e^{aD\|F_I^*f_j\|^2}
 =\EE e^{\sqrt{2aD}\langle F_Ig,f_j\rangle}
 \le\EE e^{a\|F_Ig\|^2}\le(1-2aC_0^2)^{-|I|/2}.
\]
Multiplying over $J$ bounds the probability of
$D\sum_{i\in I,j\in J}\langle f_i,f_j\rangle^2>Cm^2$
on this event by $e^{-cm^2}$, summable over both sets. A random
bipartition counts each ordered distinct pair with probability $1/4$,
giving the same order within $2m$ rows. Allow separate weights in the
two slots. A bilinear maximum occurs at vertices supported on at most
$m$ rows each. Apply the bound to their union.
\end{proof}

\section{A common projection comparison for both allocation rules}
\label{sec:generalhigh}
With \eqref{eq:params}, \eqref{eq:newpar}, assume $\tau\log d\to0$
and $d^{3/2}\gtrsim b^2\kappa^2/w^2\vee\ell^2\sqrt M/w^2$, where
$b=4096\delta$ in the full class and $1/4$ in the interior.
Thus $\ell\gtrsim bd^{1/4}$, $\kappa\gtrsim(dM)^{1/4}$,
$b\le1/4$ and $x/b\le1/4096$ for small $\delta$. We prove lower
bounds $d^{3/2}$ and $d^{3/2}/\sqrt{\log d}$ respectively for
preassigned and adaptive visits.

\subsection{Two priors and a common design}
Let $D=\lfloor d/512\rfloor$, $a=\ell/\sqrt D$, $g=\kappa/\sqrt D$,
$\rho=1/2$. Under prior $j=0,1$ draw $\sigma_1,\sigma_2\in\RR^D$
with independent standard normal coordinate pairs of correlation
$j\rho$, conditioning both squared norms to be $\le2D$ at cost $o(1)$.
Each fresh input draws independent uniform $f\in\{\pm D^{-1/2}\}^D$
and fair signs $H,S,R,N$, with public target $H$.
Set $B_*=20\sqrt{\log D}$, $v=1/(1000\sqrt{\log D})$, $u=bv$.
Independently draw standard normals $U,T$ of correlation $-j\rho ag/(uv)$,
feasible since $ag=(512+o(1))w$ and $(x/b)\tau\log D=o(1)$.
All private draws come from the uniform coordinate and persist on
revisits. With tildes denoting clipping at $\pm B_*$, put
\[
 C=H+bS+a\langle\sigma_1,f\rangle+u\widetilde U,\qquad
 V=R+g\langle\sigma_2,f\rangle+v\widetilde T .
\]
Each response reports a fresh uniform label among five. Label one
supplies $f$ and the others a sign of respective mean
$\eta C/\ell$, $\eta V/\kappa$, $\varepsilon W$ or $\eta R$.
The $W$ below is bounded. Take arbitrarily small $\varepsilon>0$
and small fixed $\eta>0$ since $|\langle\sigma_l,f\rangle|\le\sqrt{2D}$
and $uB_*=0.02b$, $vB_*=0.02$. Delete only the last sign, fit the first
three measurements and use the last sign as sole probe from the first
dyadic resolution $\ge M$ onwards, zero elsewhere.

\subsection{Projection geometry and the weak measurement}
At fixed parameter disjoint labels give the sum of individual conditional
ranges. Project by $P$ onto all functions of $f$ supplied by label one
and the remaining two signals $C'=H+bS+u\widetilde U$, $V'=R+v\widetilde T$.
Write $D_1=\|C'\|^2$, $D_2=\|V'\|^2$, $D_0=D_1D_2-\omega^2$,
$\omega=uv\EE[\widetilde U\widetilde T]$. Thus $\omega=0$ under the
null and $\omega=-\rho ag+o(w)=-(256+o(1))w$ otherwise by Gaussian
tails and Cauchy--Schwarz (clipping error $O(D^{-90})$, $w\gtrsim D^{-1}$).
Directly $PH=(D_2C'-\omega V')/D_0$, $PR=(D_1V'-\omega C')/D_0$.
For $e=H-PH$, $r_0=R-PR$ set
\[
 z^2=\|e\|^2=1-D_2/D_0,\quad s_0^2=\|r_0\|^2=1-D_1/D_0,\quad
 t=\langle e,r_0\rangle=\omega/D_0 .
\]
Thus $z^2/b^2=1/(1+b^2)+o(1)$, $s_0^2/v^2\to1$ uniformly,
and $220w\le |t|\le270w$ on alternatives.
Use $W_0=r_0-te/z^2$, $A_0=\|W_0\|^2=s_0^2-t^2/z^2$,
$W=W_0+\tau N$ for label four. As $(t/z)^2=o(v^2)$, $A_0/v^2\to1$.
Every $\varepsilon>0$ adds $W\perp\ran P,H$, giving $P_ZH=PH$ and
\[
 \begin{aligned}
 r_Z=R-P_ZR&=\frac{t}{z^2}e+\frac{\tau^2 W_0-A_0\tau N}{A_0+\tau^2},\\
 s_Z^2=\|r_Z\|^2&=\frac{t^2}{z^2}+\frac{A_0\tau^2}{A_0+\tau^2}.
 \end{aligned}
\]
Since $A_0/\tau^2\to\infty$ and $|t|/z\le270\tau/(0.95\cdot4096)$,
$0.9\tau^2\le s_Z^2\le1.01\tau^2$. Adding only $r_Z$ gives
$d_{\rm loss}=t r_Z/s_Z^2$, $y^2=z^2-t^2/s_Z^2$.
Loss vanishes at the null. Otherwise $200x\le\|d_{\rm loss}\|\le300x$,
so $\Delta=\|d_{\rm loss}\|^2/(z+y)\ge\delta$ since $z+y\le2.02b$.
In the interior $z\to1/\sqrt{17}>1/5$.

For endpoints, $e=z^2H-(D_2/D_0)(bS+u\widetilde U)+tV'$ gives
$\|e\|_\infty\le1.3b$. Also $\|r_0\|_\infty=O(1)$ and
$|t|\|e\|_\infty/z^2\le0.1\tau$, so $W_0,W$ are bounded.
In supremum norm the contribution from $W_0$ to $r_Z$
is $O(\tau^2\log D)=o(\tau)$.
Hence $\|r_Z\|_\infty\le1.2\tau$, $\|d_{\rm loss}\|_\infty\le360x$.
With $z\ge0.95b$, $y\ge0.94b$, $\|H-P_YH\|_\infty\le1.4b$,
both endpoint ratios are below two.

Since $a\|\sigma_1\|\le\sqrt2\ell$, $g\|\sigma_2\|\le\sqrt2\kappa$,
bounded features recover $C',V'$ at costs $O(\ell),O(\kappa)$.
Thus $PH,PR$ cost $O(\ell+w\kappa),O(\kappa+w\ell)$, proving coverage
and the bridges with fitted probe projection $(\eta/5)PR$.
The probe residual after full retained projection spans the loss direction
when active and has squared norm $(\eta/5)^2s_Z^2\asymp M^{-p}$.
Earlier use $\|d_{\rm loss}\|\le300x$. Conditional on its label the
deleted sign is independent of $H$, preserving the reference posterior.

\subsection{Comparison with a two-channel Gaussian experiment}
For $n\le D^{3/2}$ take $\varepsilon=o(1/n)$, replacing sign four
by a fair coin in the data law at variation cost $O(n\varepsilon)=o(1)$.
Remove prior conditioning at cost $o(1)$. Reveal $f,H,S,R,N$ for
$n$ independent rows in advance. Give on each call
\[
 Y_1=\frac{\langle\sigma_1,f\rangle}{\sqrt D}+\frac{uU}{\ell}+G_1,
 \qquad
 Y_2=\frac{\langle\sigma_2,f\rangle}{\sqrt D}+\frac{vT}{\kappa}+G_2,
\]
with hidden $U,T$ and fresh independent standard normal noises,
using new rows for fresh inputs. For sign simulation put
\[
 c_j=\frac{2(-1)^{j+1}(5!)^2}{j(5-j)!(5+j)!},\qquad
 g_0(y)=5\sum_{j=1}^5 c_j e^{j^2/50}\sin(jy/5).
\]
Direct summation gives $\sum c_j j=1$ and $\sum c_j j^{2l+1}=0$
for $1\le l\le4$. For standard normal $G$ this yields
$\EE g_0(G+s)=5\sum c_j\sin(js/5)=s+O(|s|^{11})$. Use the same labels, simulating signs two
and three with means $\eta\{(H+bS)/\ell+g_0(Y_1)\}$ and
$\eta\{R/\kappa+g_0(Y_2)\}$. Bounded $g_0$ permits fixed $\eta$.
Other labels use revealed variables and fresh randomness.

With probability $1-o(1)$ both norm bounds hold and
$|U|,|T|,|\langle\sigma_l,f\rangle|\le B_*$ throughout by Gaussian
tails. Thus no clipping is needed and the means in the Gaussian
experiment are $O(\sqrt{\log D/D}+b/\ell+1/\kappa)=O(D^{-1/4})$.
Given parameters and rows, averaging fresh noises costs $O(D^{-11/4})$
per call. Coupling while histories agree gives total variation $o(1)$
for either prior and any hidden policy.

\subsection{Information in an adaptive sequence of Gaussian observations}
Fix revealed inputs and seed. For $F_0$ with rows $f_i^\top$ put
$C_0=F_0F_0^\top-I_n$. The means $X_{il}/\sqrt D$ have centered
Gaussian numerators with covariance
\[
 \Xi_j=I_n\otimes B_{\rm g}+C_0\otimes T_j,\quad
 B_{\rm g}=\operatorname{diag}(1+u^2/a^2,1+v^2/g^2),\quad
 T_j=\begin{pmatrix}1&j\rho\\j\rho&1\end{pmatrix},
 \quad j=0,1.
\]
Same-row terms $j\rho,-j\rho$ cancel since $\|f_i\|=1$, and private
terms are independent across rows. Compare to independent rows of
covariance $B_{\rm g}$. Set $\mathcal C=C_0\otimes T_j$,
$B_l=(B_{\rm g})_{ll}$, $n=\lfloor c_*D^{3/2}/\sqrt{j_0}\rfloor$,
$q=n/D$, with $j_0=1$ for preassignment and $\log D$ for adaptive
visits. Pad smaller budgets. For prefix counts $k_i$ set
\[
 p_{il}=\frac{k_i}{D+k_i B_l},\qquad
 z_{il}=\frac{\sqrt D}{D+k_i B_l}
       \sum_{t:\,i_t=i}Y_{tl},\qquad
 P_*=\operatorname{diag}(p_{il}),\qquad
 \mathcal B=P_*^{1/2}\mathcal C P_*^{1/2}.
\]
Here $i_t$ is the row chosen at step $t$. Since $p_{il}\le w_i=1\wedge(k_i/D)$,
$\sum w_i\le q$, $\log n=o(q)$ and $q\log n=o(D)$,
Lemma~\ref{lem:rows} gives
$\|\mathcal B\|_{\rm HS}^2\le4\sum_{i\ne h}w_iw_h\langle f_i,f_h\rangle^2
\lesssim q^2/D$ for all policies and prefixes with probability $1-o(1)$.
Fix such rows and take $c_*$ small so $\|\mathcal B\|_{\op}\le1/2$.

\textbf{Path likelihood.}
Let $J_*$ select the two coordinates at each chosen row and $Y_*$
stack observations. Given row effects the density factors into successive
Gaussian densities and common policy factors. The latter cancel at a fixed
record, holding $J_*$ fixed when integrating effects even for adaptive
actions. Compare Gaussian densities at that record with covariances
$\Sigma_{\rm b}=I+J_*(I_n\otimes B_{\rm g})J_*^\top/D$ and
$\Sigma_j=\Sigma_{\rm b}+J_*\mathcal C J_*^\top/D$.
Block inversion gives $J_*^\top\Sigma_{\rm b}^{-1}J_*/D=P_*$,
$J_*^\top\Sigma_{\rm b}^{-1}Y_*/\sqrt D=z_*=(z_{il})$.
Determinant and inverse identities give
\[
 \begin{aligned}
 \log L_j={}&-\tfrac12\log\det(I+\mathcal B)
       +\tfrac12 z_*^\top\mathcal C z_*\\
       &-\tfrac12 z_*^\top\mathcal C P_*^{1/2}
         (I+\mathcal B)^{-1}P_*^{1/2}\mathcal C z_* .
 \end{aligned}
\]

\textbf{Reference innovations.}
The reference posterior factors over rows and channels since policy
factors cancel. Each $X_{il}$ has posterior mean $B_lz_{il}$ and
variance $DB_l/(D+k_iB_l)$. Updated $z_{il}$ thus have conditionally
independent centered normal increments of variance
$D/[(D+k_iB_l)(D+(k_i+1)B_l)]=\Delta p_{il}$.
Hence $\EE_{\rm b}z_*z_*^\top=\EE_{\rm b}P_*$ at termination.
Zero diagonal gives $\EE_{\rm b}z_*^\top\mathcal C z_*=0$ and
$\log\det(I+\mathcal B)\le\operatorname{tr}\mathcal B=0$.
Since $\|\mathcal B\|_{\op}\le1/2$, the conditional transcript laws
satisfy $\operatorname{KL}(\mathbb P_{\rm b},\mathbb P_j)
\le\EE_{\rm b}\sum_s p_s(\mathcal C z_*)_s^2$ over row-channel pairs $s$.

\textbf{Preassigned counts.}
Fix counts before generating rows, supply the records in row order
and replay the policy. Then $P_*$ is deterministic and the bound is
$\operatorname{tr}(P_*\mathcal C P_*\mathcal C)=\|\mathcal B\|_{\rm HS}^2
\lesssim c_*^2$.

\textbf{Adaptive visits.}
For $M_s=(\mathcal C z_*)_s$ the accumulated conditional variance
is $V_s=\sum_l\mathcal C_{sl}^2p_l$.
Gaussian increments make $\exp(\gamma M_s-\gamma^2 V_s/2)$ a mean-one martingale.
With $v_0=D^{-2}$ and $\gamma=\pm\sqrt{y/v}$,
$\Pr_{\rm b}\{|M_s|\ge2\sqrt{yv},\,V_s+v_0\le2v\}\le2e^{-y}$.
Cover $V_s+v_0\in[v_0,2q+v_0]$ by $O(\log D)$ dyadic intervals,
take a union over $2n$ coordinates and integrate to obtain
$\EE_{\rm b}\max_s M_s^2/(V_s+v_0)\lesssim\log D$.
Pathwise $\sum_s p_s(V_s+v_0)=\|\mathcal B\|_{\rm HS}^2+v_0\sum_s p_s
\lesssim q^2/D+2qv_0$. Therefore
$\operatorname{KL}(\mathbb P_{\rm b},\mathbb P_j)
\lesssim(\log D)(q^2/D+q/D^2)\lesssim c_*^2+o(1)$.
Pinsker and the triangle inequality give variation below $1-\alpha-\beta$
for small $c_*$, including $o(1)$ for exceptional lists, prior conditioning
and simulation. Section~\ref{sec:hide} transfers this to visible inputs.

\section{A projection lower bound without a growth restriction}\label{sec:highfree}
Fix $0<\xi_0\le1/1000$, $A_s>(s+1)/\xi_0$.
For $d\le M^{A_s}$ use Section~\ref{sec:generalhigh} since
$\tau\log d\to0$. For larger $d$ we use bounded private noise
and one extra retained measurement.

\subsection{A design with a compensating measurement}
Take $b=10^5\delta$ in the full class, $1/4$ in the interior,
so $x/b\le10^{-5}$ and $b\le1/4$ for small $\delta$.
Choose even $p_0$ with $p_0(1/8-\xi_0)>10$ for score truncation,
integer $r_A\ge p_0+2$ for endpoint integrability,
$v_A=1/(2r_A+3)$, $c_A=5000/v_A$ and $C_D$ with
$4c_A\sqrt{2/C_D}\le0.001$. Put $D=\lfloor d/C_D\rfloor$,
$a=\ell/\sqrt D$, $g=\kappa/\sqrt D$, $t=\min\{1/4,b/(100a)\}$,
$\zeta=c_A/C_D$, $\mu=\zeta g/t$. Then $ag=(C_D+o(1))w$,
$at\le b/100$, $a\vee g\le\sqrt{2C_D}$.
If $t=1/4$, $\mu\le0.001$, otherwise $\mu=100\zeta ag/b=O_{r_A}(\tau)$,
so eventually $\mu\le0.06$. By the growth assumption
\begin{equation}\label{eq:hf-t}
             1/t\lesssim M^s\le D^{\xi_0} .
\end{equation}

Draw independent fair signs $H,S,R,T,N$, a uniform unit vector
$f\in\RR^D$ and $A$ of density $p_A(v)\propto(1-v^2)^{r_A}$ on $(-1,1)$,
so $\EE A^2=v_A$ by parts. The public target is $H$.
For fixed $\|\sigma\|=\sqrt D$ put $\theta=\langle\sigma,f\rangle$,
$U=\theta+tA$. For independent standard normal $G$ define
\[
 m(u)=\EE[A\mid G+tA=u],\qquad
 c_t=\frac{\EE[A m(\theta+tA)]}{t\EE A^2},\qquad
 h_t(u)=m(u)-c_tu .
\]
Here $c_t$ uses spherical input at fixed $\sigma$ and is direction independent.
The conditional density in $m$ is proportional to
$p_A(v)e^{tuv-t^2v^2/2}$, giving $|m|\le1$, $m(0)=0$,
$0\le m'=t\Var(A\mid G+tA=u)\le t$, $|m''|\le8t^2$.
Subtracting $m(\theta)$ inside the numerator gives $0\le c_t\le t$.
Under hypothesis $j=0,1$ draw a private sign $V$ with
\begin{equation}\label{eq:hf-v}
 \EE_j[V\mid\theta,A]=j\alpha_0\{A-m(U)\},\qquad \alpha_0=1/4.
\end{equation}
Both probabilities lie in $[1/4,3/4]$. The private uniform coordinate supplies all private draws,
which persist on revisits. Put $C_1=H+bS+aU$, $C_2=R+\mu V+\tau T$.
Report a fresh uniform label among six and respectively $f$ or a sign of mean
\begin{equation}\label{eq:hf-tags}
 \eta C_1/\ell,\qquad \eta C_2/\kappa,\qquad
 \eta h_t(U)/(t\sqrt D),\qquad \epsilon W,\qquad \eta R .
\end{equation}
Since $|h_t(u)|\le2t|u|$ and $|U|\le\sqrt D+t$, small fixed $\eta$
works with arbitrarily small $\epsilon>0$ for bounded $W$ below.
Deleting only the last sign preserves the reference posterior as
$R$ is independent of $H$. Fit the first four readings in disjoint
slots and use the last sign as sole probe starting at the first dyadic
resolution $\ge M$, zero elsewhere.

\subsection{Checking the geometry at every fixed direction}
After removing functions of $f$, signal four gives
$K'=h_t(U)-\EE[h_t(U)\mid f]$ up to scale, with $\EE[AK']=0$ by
choice of $c_t$. Set $\xi=V-j\alpha_0(A-m(U))$, centered given $A,f$.
Then $V-\EE[V\mid f]=\xi+j\alpha_0(1-tc_t)A-j\alpha_0K'$.
Removing $K'$ leaves
$V^\circ=\xi+j\alpha_0(1-tc_t)A=V+j\alpha_0 h_t(U)+j\alpha_0 c_t\theta$.
The remaining signals $C_1'=H+bS+atA$, $C_2'=R+\mu V^\circ+\tau T$
cost $O(\ell),O(\kappa)$ in fitted coefficients since $a\|\sigma\|=\ell$,
$\mu t\sqrt D=\zeta\kappa$, $c_t\le t$.

Project by $\Pi$ onto $L^2(f)+\spn\{K',C_1',C_2'\}$.
On $H,R$ this agrees with fitted projection. Put
$D_i=\|C_i'\|^2$, $v_0^2=D_2-1=\mu^2\EE[(V^\circ)^2]+\tau^2$,
$s_*^2=\mu^2+\tau^2$, $\omega=\langle C_1',C_2'\rangle
=j\alpha_0 at\mu(1-tc_t)v_A$, $D_0=D_1D_2-\omega^2$.
Conditional variance and contraction give $3/4\le\EE[(V^\circ)^2]\le1$.
On alternatives $\omega/w=(1250+o(1))(1-tc_t)$, so
$1100w\le\omega\le1300w$.
Use the projection formulas of Section~\ref{sec:generalhigh}
with $(P,C',V',t)$ there replaced by $(\Pi,C_1',C_2',q_0)$ here.
Thus for $e=H-\Pi H$, $r_0=R-\Pi R$,
$z^2=1-D_2/D_0$, $s_0^2=1-D_1/D_0$,
$q_0=\langle e,r_0\rangle=\omega/D_0$.
Take $W_0=r_0-(q_0/z^2)e$, $A_0=s_0^2-q_0^2/z^2$,
$W=W_0+\tau N$ for label five. Every $\epsilon>0$ adds exactly
$W\perp H,\ran\Pi$ to the retained span, keeping $P_ZH=\Pi H$.
In particular $r_Z=(q_0/z^2)e+(\tau^2 W_0-A_0\tau N)/(A_0+\tau^2)$
and $s_Z^2=q_0^2/z^2+A_0\tau^2/(A_0+\tau^2)$.

Now $1\le D_0\le1.07$, $0.95b\le z\le1.01b$, so $z>1/5$ in
the interior. On alternatives $1000w\le q_0\le1300w$.
Since $s_0^2=(v_0^2-\omega^2/D_1)/(1+v_0^2-\omega^2/D_1)$
and $|\omega|/b\le0.013\tau$, we have $0.70s_*^2\le A_0\le s_*^2$
and $0.4\tau^2\le s_Z^2\le1.01\tau^2$.
The raw space adds only $r_Z$, giving $d_{\rm loss}=q_0r_Z/s_Z^2$,
zero under the null and of length $990x$ to $2100x$ otherwise.
Thus $\Delta\ge\delta$ on alternatives as $z+y\le2.02b$.

For endpoints $|V^\circ|\le1.75$, so the projection formulas give
$\|e\|_\infty\le1.3b$, $\|r_0\|_\infty\le3s_*$,
$\|W_0\|_\infty\le4s_*$. Since
$4\tau^2s_* /(0.70s_*^2+\tau^2)\le3\tau$,
$\|r_Z\|_\infty\le5\tau$ and $\|d_{\rm loss}\|_\infty\le16250x$,
hence $y\ge0.94b$, $\|H-P_YH\|_\infty\le1.47b$.
This also bounds $W$. Fitted target and probe projections cost
$O(\ell+w\kappa),O(\kappa+w\ell)$ as required. The residual probe
spans the loss direction when active with squared norm
$(\eta/6)^2s_Z^2\asymp\tau^2$. Earlier use $\|d_{\rm loss}\|\le2100x$.
Feature norm is at most one and the probe bounded.

\subsection{Replacing the spherical prior and adding observations}
For $n\le D^{3/2}$ set $\epsilon=o(1/n)$ and replace sign five by
a fair coin in the data law at variation cost $O(n\epsilon)$.
Couple the uniform spherical and Gaussian priors on each side by
$\sqrt D\,\sigma_G/\|\sigma_G\|$ and $\sigma_G\sim N(0,I_D)$, keeping
the spherical $c_t$. On $n$ independent rows Gaussian norm and scalar
tails bound both lists of projections by $O(\sqrt{\log D})$ and
their differences by $O((\log D)/\sqrt D)$ simultaneously with
probability $1-o(1)$. Elsewhere clip probabilities to $[1/4,3/4]$
as needed.

Fix the coupled parameters and row auxiliaries except $V$.
Its initial log odds have $\theta$ derivative $O(t)$ and third-label
likelihoods given $V$ are independent of $\theta$. At a common history
the posterior sign probabilities thus differ by $O(t)$ times the
projection difference. Since $\mu/\kappa=\zeta/(t\sqrt D)$, predictive
means differ by $O(D^{-1/2})$ times that difference, also immediate
for other labels. Chain rule divergence costs $O(n(\log D)^2/D^2)=o(1)$
on good lists. Pinsker and averaging justify replacement.

Reveal all $f_i,H_i,S_i,R_i,T_i,N_i$ in advance, keeping $A$ hidden.
Set $F(u)=(10u,m(u)/t)$. Each call adds independent standard normal
noises to
\begin{equation}\label{eq:hf-oracle}
                 D^{-1/2}(F(U),V/t).
\end{equation}
On good lists the means are $O(D^{-1/4})$ by \eqref{eq:hf-t}.
The sine randomization in Section~\ref{sec:generalhigh} reproduces
each within $O(D^{-11/4})$. Their coefficients in the sign means
are bounded since $c_t/t\le1$, $\mu t/\kappa=\zeta/\sqrt D$,
so small fixed $\eta$ works. Averaging fresh noises and coupling
while histories agree costs $O(nD^{-11/4})$, hence $o(1)$ overall.

Fix side $j$. Under $\mathbb P$ use
$\theta_i=\langle\sigma_G,f_i\rangle$. Under $\mathbb Q$ replace them
by independent standard normals. Then $\EE_{\mathbb Q}[A\mid U]=m(U)$,
so $V$ is fair independent of $U$ under the common reference.
Condition on initially supplied variables and seed.

\textbf{Revelations and stopping.}
After $l$ paid calls on an open row let $Y=(Y_1,Y_2)$ sum the
first two observed coordinates. Set $k_V=\lfloor Dt^2\rfloor$,
$k_U=\lfloor D/t^2\rfloor$, both diverging. Apply the following rules in order.
\begin{enumerate}
\item If $|tY_2|/\sqrt D>1/32+4l/D$, stop the experiment.
\item If $|tY_2|/\sqrt D>1/64+2l/D$ or $l=k_U$, reveal $U,V$
and close the row.
\item Otherwise, if $l=k_V$, reveal only $V$.
\end{enumerate}
Simulate closed rows from known means with fresh noise.
Policies for \eqref{eq:hf-oracle} may ignore extra observations,
which preserve the common reference. Rule 1 stops with probability
$o(1)$ since crossing from the previous smaller threshold with
scaled drift at most $1/D$ requires fresh noise of size
$\gtrsim\sqrt D/t$.

\subsection{How the other rows change one posterior}
Treat readings and revelations as separate actions with row known
beforehand. Write $\mathcal L_l(v)$ for the row-$l$ history likelihood
at projection $v$, integrating out private variables. Policy and stopping
factors cancel at fixed histories. Given $\theta_i$, the private
posterior uses only local data under either law. Thus on an open row
the $\mathbb P,\mathbb Q$ posteriors $p_i,q_i$ of $(\theta_i,A_i,V_i)$
have ratio $r_i(\theta_i)$. Put $C_{il}=\langle f_i,f_l\rangle$,
$s_l=(\log\mathcal L_l)'(\theta_l)$. Then
\begin{equation}\label{eq:hf-score}
 I_i:=\EE_{p_i}|(\log r_i)'(\theta_i)|^2
 \le\EE_{\mathbb P}\left[
       \left(\sum_{l\ne i} C_{il}s_l\right)^2
                       \,\middle|\,\text{history}\right].
\end{equation}
Indeed given $\theta_i=v$ the remaining Gaussian projections are
$C_{il}v+\widetilde\theta_l$ in law with residual independent of $v$.
Thus $r_i(v)$ is proportional to the integral of
$\prod_{l\ne i}\mathcal L_l(C_{il}v+\widetilde\theta_l)$ over this
possibly singular residual. Differentiating inside this integral and applying
conditional Jensen gives \eqref{eq:hf-score}.
At fixed histories open likelihoods have bounded first derivatives
by Gaussian smoothing and bounded $A$, closed ones have translated
compact densities vanishing to order $r_A$ at the endpoints. This
justifies differentiation, using scores only on positive densities.

\textbf{Two entropy bounds.}
Return to $l$ counting calls on the current row.
The first two coordinates have negative log likelihood, up to constants,
$\Phi(u)=l\|F(u)\|^2/(2D)-Y^\top F(u)/\sqrt D$. Before any compared
action $|tY_2|/\sqrt D\le1/32+4l/D$. Thus $|m|\le1$, $|m''|\le8t^2$
give $\Phi''\ge100l/D-8l/D-8(1/32+4l/D)\ge-1/4$.
Before including $V$ data, the reference posterior
$e^{-\theta^2/2-\Phi(\theta+tA)}p_A(A)$ up to scale has negative
log Hessian at least $\operatorname{diag}(1,2r_A)-(1,t)^\top(1,t)/4
\succeq I_2/2$. The $\theta$ marginal retains curvature $1/2$ by
factoring out $e^{-\theta^2/4}$ and integrating as in
Section~\ref{sec:strong}. Including noisy or revealed $V$ multiplies
this marginal by a factor of bounded oscillation ratio since both
probabilities in \eqref{eq:hf-v} lie in $[1/4,3/4]$. As $r_i$ depends
only on $\theta$, the entropy inequality below gives
\begin{equation}\label{eq:hf-ent}
                  \operatorname{KL}(p_i,q_i)\le C I_i .
\end{equation}
Under the reference posterior $U,V$ remain independent and $A$ given
$U$ has a bounded density tilt of $p_A(A)e^{-(U-tA)^2/2}$ up to scale.
The conditional posterior ratio is proportional to $r_i(U-tA)$,
gaining $-t$ upon log differentiation in $A$. Given $U,A$ both laws
agree on $V$. Data processing and the conditional entropy bound give
\begin{equation}\label{eq:hf-vent}
 \operatorname{KL}(p_i^V,q_i^V)
 \le\EE_{p_i^U}\operatorname{KL}(p_i^{V\mid U},q_i^{V\mid U})
 \le C t^2 I_i .
\end{equation}

Indeed for $q\propto e^{-B}$ on an interval with $B''\ge\gamma>0$,
increasing transport between $p,q$ has squared cost at most
$2\operatorname{KL}(p,q)/\gamma$ and
$\operatorname{KL}(p,q)\le(2\gamma)^{-1}\EE_p|(\log(p/q))'|^2$.
Transporting $q$ to $p$ by $T_0$ and integrating by parts leaves,
above $\gamma\EE_q(T_0-X)^2/2$, at least
$\EE_q[T_0'-1-\log T_0']\ge0$ for coordinate $X$.
In reverse, strong convexity, $\log T_0'\le T_0'-1$ and integration
by parts bound divergence by
$\EE_p[(\log(p/q))'(X)(X-T_0(X))-\gamma|X-T_0(X)|^2/2]$.
Complete the square. First use smooth positive densities on a common
compact interval. Condition on expanding interior intervals and replace
the ratio $r$ by $r+\epsilon$ before normalization, controlling the
derivative integral by $|r'|^2/r$ on $r>0$ and passing transport costs
by Fatou on quantiles. A bounded density tilt of $q$ costs at most
its maximum-to-minimum ratio in the entropy bound by
$\operatorname{Ent}_q(h)=\inf_{a>0}\EE_q[h\log(h/a)-h+a]$ for $h\ge0$.

\textbf{Cost of one action.}
The reference marginal of $U$ has initial negative log curvature
$1-tm'(U)\ge1-t^2$, still $\ge1/2$ after adding $\Phi$.
For the noisy $V$ coordinate, both predictive laws mix the same
two unit-variance normals. Using the component of reference weight
$\ge1/2$ in the denominator bounds divergence by chi-square at most
$2\{\exp(4/(t^2D))-1\}\{p_i(V=1)-q_i(V=1)\}^2\lesssim I_i/D$
by \eqref{eq:hf-t}, \eqref{eq:hf-vent} and Pinsker.
Given this coordinate the reference marginal of $U$ is unchanged.
For the others $F/\sqrt D$ is $O(D^{-1/2})$-Lipschitz. Increasing
transport of the conditional $U$ laws and convexity of Gaussian
mixture divergence bound the average cost by
${C\operatorname{KL}(p_i,q_i)}/{D}$, since conditional divergence
averages to at most the joint divergence by data processing and
the chain rule. Thus by \eqref{eq:hf-ent} a paid reading, a reveal
of $V$ and a joint reveal cost $\lesssim I_i$ times the respective
predictable weights $1/D,t^2,1$, evaluated just before each action.
After closure the weight is zero.

\subsection{The score process at a fixed Gaussian parameter}
Include $\sigma_G$ in the filtration for analysis only.
The complete density of $(U,V)$ at $(u,v)$ is
$t^{-1}p_A((u-\theta_i)/t)\{1+vj\alpha_0((u-\theta_i)/t-m(u))\}/2$.
It vanishes at moving endpoints with integrable derivative.
Given $U,V$ readings are parameter free, so even after partial
reveals $s_i$ is the conditional mean of the complete log derivative,
a martingale changing only on visits to row $i$. This derivative is
bounded by $C/[t(1-A^2)]$, giving by the maximal inequality
\begin{equation}\label{eq:hf-moment}
       \EE_{\mathbb P}\max_{\rm times}|s_i|^{p_0}\le C t^{-p_0}
\end{equation}
Given the enlarged past, the conditional score increment variance
$v_a$ at action $a$ satisfies
\begin{equation}\label{eq:hf-variance}
 \begin{array}{ll}
 v_a\lesssim 1/D &\text{for a paid reading},\\
 v_a\lesssim t^2 &\text{for revealing only }V,\\
 v_a\lesssim t^{-2}(1+b_i^2) &\text{for a complete reveal},\\[2pt]
 b_i=t\|Y-l F(\theta_i)/\sqrt D\|/\sqrt D .&
 \end{array}
\end{equation}

\textbf{A reading or a reveal of $V$.}
At fixed $\theta_i$ in coordinates $(A,V)$ the posterior log
derivative is the centered joint log derivative, of oscillation
\begin{equation}\label{eq:hf-osc}
               Ct(1+l/D+|tY_2|/\sqrt D).
\end{equation}
The sign probabilities contribute $O(t)$ and old noisy $V$ data
nothing. For the other coordinates the derivative is
$F'(\theta_i+tA)^\top(Y/\sqrt D-lF(\theta_i+tA)/D)$.
The first slope is constant, so its $Y_1$ term has zero oscillation. The second varies by $O(t^2)$ with
$|F_2|\le1/t$ and $F_2$ varying by $O(t)$, proving \eqref{eq:hf-osc}.
At a separate reveal $l=k_V$ below threshold, so this oscillation
is $O(t)$ and bounds the score change by conditional expectation.

Before a paid reading the oscillation is $O(t)$ for unknown $V$
and $O(1/t)$ for known $V$. The respective Gaussian mean diameters
are $O(1/(t\sqrt D))$ and $O(t/\sqrt D)$. For fresh noise $G'$ the
new log likelihood oscillates by at most $C(1+\|G'\|)$ times this
bounded diameter. Tilting a law changes the mean of a bounded function
by at most a constant times its oscillation times the log weight
oscillation (use density ratios below one unit and the trivial bound
otherwise). Thus the updated mean of the centered old derivative is
$O((1+\|G'\|)/\sqrt D)$, also bounding the new log density derivative
at fixed $(A,V)$ by bounded $F'$. Differentiation of the predictive likelihood
sums these two posterior averages, giving $v_a\lesssim1/D$.

\textbf{Complete reveal.}
Before revelation the posterior density of $A$ at fixed $\theta_i$
is proportional to $p_A(A)e^{B_i(A)}$ with
$\|B_i'\|_\infty\le C(1+b_i)$. Indeed the Gaussian derivative is
$t F'(\theta_i+tA)^\top(Y/\sqrt D-lF(\theta_i+tA)/D)$.
Replacing $F(\theta_i+tA)$ by $F(\theta_i)$ costs $O(lt^2/D)=O(1)$.
Averaging the two $V$ likelihoods with probabilities \eqref{eq:hf-v},
or retaining one after its reveal, adds bounded log derivative since
both probabilities are bounded below. For $L_0=C(1+b_i)\ge2$ this
posterior has $\EE(1-A^2)^{-2}\lesssim L_0^2$. Outside boundary
strips of width $1/L_0$ this is pointwise, inside the tilt varies by
at most a factor $e$ and the ratio of integrals with powers
$r_A-2,r_A$ is $O(L_0^2)$. The conditional second moment of the
complete score now proves the last bound in \eqref{eq:hf-variance}.

\textbf{Total costs.}
Let $J_i$ count paid calls before closure or termination including
the trigger, and $M_i$ sum the first two noise coordinates.
Even fixing private variables, martingale isometry gives
$\EE\sum\|M_i\|^2\le2n$. Completed rows have $J_it^2/D\ge1/2$
or $t\|M_i\|/\sqrt D\ge1/64$ by the early threshold and $|m|\le1$.
Since $J_it^2/D\le1$ and
$b_i^2\lesssim t^2\|M_i\|^2/D+(J_it^2/D)^2$,
$\EE_{\mathbb P}\sum_{\rm completed}(1+b_i^2)\lesssim nt^2/D$.
Revealing only $V$ requires $k_V\ge Dt^2/2$ calls.
For the information weights $w_a$ and $q=n/D$, \eqref{eq:hf-variance} gives
\begin{equation}\label{eq:hf-totals}
 \EE_{\mathbb P}\sum_a w_a\lesssim q,\qquad
 \EE_{\mathbb P}\sum_a v_a\lesssim q .
\end{equation}
Stop also before $\sum_a w_a$ exceeds $C_{\epsilon_0}q$, with
probability $\le\epsilon_0$ under $\mathbb P$ for suitable
$C_{\epsilon_0}$. Use the same observable rule under the reference.
Both bounds persist.

\subsection{Information across rows}
\textbf{Preassigned counts.}
Take $n=\lfloor c_*D^{3/2}\rfloor$. Fix seed and counts before rows.
Prescribed records can be replayed in any policy order with these counts.
Omit the cumulative weight stop. For the next expectations fix the list
and $\sigma_G$. Independently extend each row to its prescribed $k_i$
calls, stopping that row just after a rule 1 violation. Actual histories
are prefixes up to the first global violation.
For the extended sums $w_i',v_i'$ of weights and score increment
variances, the proof of \eqref{eq:hf-totals} gives
$\EE w_i'+\EE v_i'\lesssim k_i/D$ uniformly, using noise cost
$2k_i$, complete reveal cost
$\EE[\ind_{\rm completed}(1+b_i^2)]\lesssim k_i t^2/D$
and at least $Dt^2/2$ calls for revealing $V$ alone.
In prescribed order $X_i=\sum_{l\ne i} C_{il}s_l$ is a martingale
independent of row $i$. Doob's inequality and orthogonality give
\[
 \EE\sum_i w_i'\max_{\rm times}|X_i|^2
 \lesssim \sum_{i\ne l}\frac{k_i k_l}{D^2} C_{il}^2 .
\]
Average using $\EE C_{il}^2=1/D$ off the diagonal. By the chain
rule and \eqref{eq:hf-score} before conditioning on $\sigma_G$,
divergence to the reference is $O(n^2/D^3)$ since the extended
sum dominates the stopped one. Rule 1 costs $o(1)$ in probability.
Pinsker on both sides suffices for small $c_*$.

\textbf{Adaptive visits.}
Take $n=\lfloor c_*D^{3/2}/\sqrt{\log D}\rfloor$ for small fixed
$c_*>0$. With probability $1-o(1)$,
\begin{equation}\label{eq:hf-list}
 \begin{aligned}
 \max_{i\ne l}|C_{il}|&\lesssim\sqrt{(\log D)/D},\\
 \sum_{i\ne l}u_i u_l C_{il}^2&\lesssim q^2/D
 \quad\text{for }0\le u_i\le D^{1/12},\
              \sum_i u_i\le (C_{\epsilon_0}+2)q .
 \end{aligned}
\end{equation}
The first follows by the Gaussian projection tail and a union bound.
For the second repeat the proof of Lemma~\ref{lem:rows} with standard normal
entries divided by $\sqrt D$, rescaling weights and budget by
$D^{-1/12}$. The budget still dominates $\log n$ and its product
with $\log n$ is $o(D)$. The same exponential moments hold and
all norms exceed $1/2$ with high probability, so normalization
costs a constant. Fix such a list.

Let $w_i',v_i'$ sum $w_a,v_a$ on row $i$. Always
$w_i'\le t^{-2}+t^2+1\le D^{1/12}$. Except with probability
$O(D^{-12})$ all first-two-coordinate noise sums over $l$ readings
are $O(\sqrt{l\log D})$ by a union over $n$ precomputed sequences
of length $n$. Thus $b_i^2\lesssim1+\log D$ at each complete reveal
since $l\le D/t^2$, giving $\max v_i'\le D^{1/12}$
by \eqref{eq:hf-variance} and \eqref{eq:hf-t}.

For each $i$ the martingale $X_i=\sum_{l\ne i}C_{il}s_l$ has
accumulated predictable variance $V_i^*=\sum_{l\ne i}C_{il}^2v_l'$.
Outside probability $O(D^{-8})$,
\begin{equation}\label{eq:hf-max}
 \max_{\rm times}|X_i|^2
 \lesssim (\log D)V_i^*+D^{-3/4}(\log D)^3
 \qquad\text{for every }i .
\end{equation}
Indeed $\EE\sum_a|\Delta_a|^{p_0}\le Cnt^{-p_0}$ for active score
increments by \eqref{eq:hf-moment}. Use
$|x+y|^{p_0}-|x|^{p_0}-p_0 x^{p_0-1}y\ge c|y|^{p_0}$
by strict convexity and scaling, summing conditional expectations
over each martingale and then over rows.
Set increments above $D^{1/8}$ in magnitude to zero and subtract
conditional means. These increments are bounded by $2D^{1/8}$ with
conditional variance $\le v_a$. The chance of any truncation is
$O(nt^{-p_0}D^{-p_0/8})$. The expected sum of absolute centering
corrections is $O(nt^{-p_0}D^{-(p_0-1)/8})$, so both truncation and
corrections exceeding $D^{-1/4}$ cost $O(D^{-8})$ by \eqref{eq:hf-t},
since $3/2+1/8+1/4-p_0(1/8-\xi_0)<-8$.
In $X_i$ multiply the correction bound by $\max_{i\ne l}|C_{il}|$.

Truncated centered $X_i$ increments are bounded by
$B_0=C D^{-3/8}\sqrt{\log D}$. Crossing $2(\sqrt{yv}+B_0y)$ in
magnitude before accumulated variance exceeds $v$ costs $\le2e^{-y}$. Indeed use $e^x\le1+x+x^2$ for $|x|\le1$ to form the exponential
supermartingale with linear coefficient $\pm\min\{1/B_0,\sqrt{y/v}\}$
and variance coefficient minus its square. Take dyadic variance
levels from $B_0^2$ to $12nD^{1/4}$, a deterministic upper bound,
and $y=C\log D$. Union over levels and rows proves \eqref{eq:hf-max}
since truncated variance is at most $V_i^*$.

On good events split $v_i'$ into at most $1+\sum_i v_i'/q$ lists
of mass $\le q$, splitting weights if needed. Apply \eqref{eq:hf-list}
to each list plus $w_i'$, both halved. Then
$\sum_i w_i'V_i^*\lesssim_{\epsilon_0}(q^2/D)(1+\sum_i v_i'/q)$.
Since $\sum_iw_i'\le C_{\epsilon_0}q$, \eqref{eq:hf-max} and
\eqref{eq:hf-totals} imply
\begin{equation}\label{eq:hf-sum}
 \EE_{\mathbb P}\sum_i w_i'\max_{\rm times}|X_i|^2
 \lesssim_{\epsilon_0} q^2(\log D)/D+o(1).
\end{equation}
Indeed $\max_{i,{\rm times}}|X_i|\le
n\max_{i\ne l}|C_{il}|\max_{l,{\rm times}}|s_l|$ and
$\EE\max_{l,{\rm times}}|s_l|^4\le Cnt^{-4}$ by \eqref{eq:hf-moment},
so Cauchy--Schwarz bounds the exceptional contribution by
\[
 C_{\epsilon_0}qn^2(\log D/D)\sqrt n\,t^{-2}D^{-4}=o(1).
\]

By the chain rule and \eqref{eq:hf-score}, conditioning only on
observed history before each action, the stopped divergence to the
common reference is at most $C\EE_{\mathbb P}\sum_a w_a X_{i_a}^2$
for the chosen row $i_a$, using pre-action scores. The Gaussian
direction stays hidden. By \eqref{eq:hf-sum} this costs at most
$C_{\epsilon_0}c_*^2+o(1)$. For policies ignoring extras, original
variation is at most stopped variation plus the stop probability
under $\mathbb P$, since records are available without stopping and the
positive difference on stopping costs at most that probability.
Apply Pinsker on both sides with common stopping rules, take
$\epsilon_0$ small then $c_*$ small and average over lists. Including
previous comparisons gives variation below $1-\alpha-\beta$.
Section~\ref{sec:hide} applies since at most $n$ fresh inputs are
used and relabeling preserves projection and stability.
This proves the bounds as $D\asymp d$.

\section{How a shared projection limits search}\label{sec:common}
Put $R=1\vee(M^{3/4}w/\ell)$ and $j_0=\log(eR)$.
For $R>M^{1/1000}$ Section~\ref{sec:strong} suffices in
\eqref{eq:strongall} since then $\Lambda_S\lesssim\log M\lesssim j_0$.
Otherwise round a small multiple of $M$ down to a dyadic $m$
and put $r=2m$, $a=m/2$. We construct two matrices on $r$
categories. Their concatenation $B=[B_0,B_1]$ has singular
values between positive constants.

\textbf{Matching the single-category variances.}
Put $h_0=2^{\lfloor .4\log_2 m\rfloor}$ and $N=m/h_0$.
Index from zero and write $b(k)$ for the two leading bits
of $k<h_0$ as a residue modulo four.
Choose distinct shifts $s_k$ in $\mathbb Z_N$ congruent to
$b(k)$ modulo four, whose uniform measure has nonconstant Fourier
coefficients $O(\sqrt{\log N/h_0})$. Sample without replacement
within each class. The expected coefficients vanish and exposing
one draw changes the conditional expected sum by at most two
by a transposition. Apply the bounded increment inequality to
both parts and sum over frequencies.

With $H_{yk}=(-1)^{y\cdot k}/\sqrt{h_0}$ using binary inner products,
stack two orthogonal matrices to obtain $B_1$, $O_L[(v,y),(u,k)]=\ind_{v=u} H_{yk},\qquad O_R[(v,y),(u,k)]=\ind_{v=u+s_k} H_{yk}.$ Then $E=I-B_1B_1^\top$ is an orthogonal involution with zero
diagonal blocks. Opposite blocks indexed by $u,v$ share at most
one column. Hence $K_*=(E_{ij}^2)$ has $h_0^2$ entries $h_0^{-2}$
per row, all others zero. It averages within blocks and then
over shifts, so differs from taking the opposite half mean by
$O(\sqrt{\log M/h_0})$ in operator norm.
Designate as pivots the left rows with $v=0\bmod 4$ and the
right rows with $b(y)=0$. The corresponding submatrix of
$O_LO_R^\top$ has norm $1/2$. Indeed $O_R^\top$ on these rows
gives equal entries for the four $k$ sharing the same lower bits
within each right block. Exactly one goes to a left pivot block.

\textbf{Controlling concentrated allocations.}
On each half match sockets with degrees $d_0,4d_0$ on $m$ rows
and $m/4$ columns, $d_0$ a large fixed integer.
There is a matching with at least $(d_0-2)k$ neighbors for every
$k\le c m$ rows. With $l=(d_0-2)k$ the failure bound
$\binom mk\binom{m/4}l(4l/m)^{d_0k}\le(C_{d_0}k/m)^k$
sums to $o(1)$ for small $c$. Merge parallel edges and sign the
incidence matrix to have norm $\le4\sqrt{d_0}$ by
\citet[Theorems 3.2 and 5.3]{MSS} and bipartite symmetry. Each universal covering tree embeds
in the infinite $4d_0$-regular tree.
Add $d_0^{3/5}I$ on the pivot rows and combine the halves
block diagonally as $B_0$. The normalized columns of $B_1$
restricted to all pivots have squared operator norm at most
$(1+1/2)/2$. Thus the pivot embedding and $B_1$ together have
a bounded left inverse. The perturbation after rescaling $B_0$
is $O(d_0^{-1/10})$, proving the singular value assertion.

As in sparse expansion estimates \citep{GMM}, for $q=3/2$,
\begin{equation}\label{eq:spreadDual}
 \|z\|_q\lesssim r^{-1/3}\|z\|_1+\|B_0^\top z\|_q .
\end{equation}
On the largest $\lfloor cm\rfloor$ entries retain the first
edge at each column in decreasing order of magnitude.
At most two sockets per row on average are discarded in every
prefix, including merged edges. By summation by parts the
discarded $q$-weight is at most $2\|z\|_q^q$ on this support.
The lower norm factor there is at least
$(d_0-2)^{1/q}-\{2(4d_0)^{q-1}\}^{1/q}-d_0^{3/5}>0$
by H\"older. The remaining vector has $q$-norm
$O(r^{-1/3}\|z\|_1)$ and $B_0^\top$ is bounded in that norm.
Let $Q$ be an orthonormal basis matrix for $\ker B^\top$,
$P=QQ^\top$, $V=\sqrt r\,Q$.

\subsection{The statistical experiment}

As in Section~\ref{sec:strong} take $(b,\lambda)=(1/4,c_*x)$
in the interior and $(c_*x,1/8)$ in the full class. Take $c_*$ large
and $\delta$ small so $b\le1/4$, $\lambda\le1/8$. Put $\rho=b/\ell$
and $\tau_m=m^{-p/2}$, $\gamma=\lambda\tau_m$,
$\sigma=\gamma r^{1/4}/R$, so $b\gamma\asymp w$.
For independent standard normal vectors $G_0,G_1,Z$ use
\[
 (u,g)=
 \begin{cases}
 (0,\sigma B_0G_0+2\gamma B_1G_1),&\text{null},\\
 (2Q^\top Z/\sqrt r,\sigma B_0G_0+2\gamma(I-P)Z),&\text{alternative}.
 \end{cases}
\]
Restrict their norms to twice the square root of the dimension,
$\|g\|_\infty\le C\sigma\sqrt{\log r}$, $\|Vu\|_\infty\le
C\sqrt{\log r}$ and $1/2\le\|u\|\le2$ on alternatives.
As $a=r/4$, these restrictions cost $o(1)$ by Gaussian tails.
Also $\sigma\sqrt{\log r}=o(1)$ since $p>1$.
Write $g=B_0d_0'+B_1d_1'$ with $\|d_0'\|\lesssim\sigma\sqrt r$,
$\|d_1'\|\lesssim\gamma\sqrt r$ by the left inverse applied
to the second term.

Independently draw a uniform category $I$ in $[r]$ and four fair
signs $H,A,N_1,N_2$. Only $H$ is public, with $h=H$. Write
$V_I$ for the row of $V$ as a column and set $D=A V_I,\qquad T=N_2+\tau_m u^\top D,\qquad C=H+b(N_1+\lambda T),\qquad C_g=C+bA g_I.$ All private variables are held fixed on a revisit.
Put $q=\|u\|$, $e=u/q$ for $q>0$ and take any unit $e$ at zero.
Let $v_T=1+\tau_m^2 q^2$ and $W=e^\top D-\tau_m q T/v_T$.
With four equally probable labels report respectively
a sign of mean $\eta C_g/\ell$ for small fixed $\eta$,
a signed feature specified below, a sign of mean $\varepsilon W$
for $0<\varepsilon\le c/\sqrt r$, and $(I,A)$.
These are valid since $\tau_m\sqrt r=o(1)$. Delete only the last
report. Use the first sign and the signed feature in separate
slots, zero elsewhere. The probes are zero below $m$, then
$4D$ only on the last label, with second moment $4I_a$.
The design is common.

On label two choose $j=0,1$ fairly. With probability
$|(B_j)_{Ik}|/l_j$ report $A\operatorname{sgn}((B_j)_{Ik})e_k$
in slot $j$ and otherwise report zero, using maximum absolute
row sums $l_0=O(1),l_1=\sqrt{h_0}$. The fitted space is spanned
by $C$ and $A g'_I$, $g'\in\ran B$. Indeed representing $C$
costs at most
$O(\ell+b\sigma\sqrt r+b\gamma\sqrt{rh_0})=O(\ell)$
since $R\le M^{.001}$. Label two adds only functions of $I$
and these contrasts, orthogonal to $D,C$ since $B^\top V=0$.
Beyond the fitted
space, the retained range can add only $W$ and functions of $I$,
orthogonal to $H,C$ since $W\perp T$ and the signs are centered.
Thus
\[
 D_Z=1+b^2(1+\lambda^2 v_T),\qquad
 P_ZH=P_{\mathcal U}H=C/D_Z,\qquad
 P_{\mathcal U}D=b\gamma u C/D_Z .
\]
Projections act coordinatewise. The second bridge costs $O(\ell w)=O(J)$.
Under the null, adjoining functions of $(I,A)$ leaves $P_ZH$ unchanged.
Otherwise $e^\top D$ and $W$ recover $T$. Removing it from $C$
gives $H+bN_1$, orthogonal to $T$ and all functions of $(I,A)$.
Hence $P_YH=(H+bN_1)/(1+b^2)$, $z^2=1-D_Z^{-1}$ and
$y^2=b^2/(1+b^2)$ on alternatives. Thus $\Delta\asymp b\lambda^2$
with $\Delta\ge\delta$ for large $c_*$ and $d_0\asymp b\lambda\asymp x$.
The residual ratios are at most two, since
$\|T\|_\infty\le 1+o(1)$ and the ratio for $Z$ is bounded by
$b(1+\lambda^2v_T)+1+\lambda\|T\|_\infty$. The interior
condition holds since $b=1/4$ there.
The residual of $e^\top D$ equals
$\tau_m q(T-b\lambda v_T C/D_Z)/v_T$.
It spans the lost direction on alternatives and has squared norm
$\tau_m^2q^2(1-b^2\lambda^2v_T/D_Z)/v_T$.
Every probe direction orthogonal to $e$ has residual eigenvalue one.
Choosing $m/M$ sufficiently small proves \eqref{eq:dic} also
below activation.

\textbf{Adaptive information.}
Let a policy query any category $i$ for a normal reading of
mean $\rho(g+\gamma Vu)_i$ and variance one with fresh errors.
Use the unrestricted priors first. Given the policy seed,
let $X$ stack the responses and $C_*$ stack rows $\rho\sigma e_i^\top$.
Under the null the latent covariance in these units is
$\Sigma=B_0B_0^\top+\zeta B_1B_1^\top$, $\zeta=4\gamma^2/\sigma^2=4R^2/\sqrt r$.
The alternative adds $\zeta E$. At each prefix put
\[
 D_*=C_*^\top C_*,\quad V_*=I+C_*\Sigma C_*^\top,\quad
 S=C_*^\top V_*^{-1}X,\quad A=C_*^\top V_*^{-1}C_* .
\]
These formulas apply on the realized path. The sequential
densities multiply as for the fixed rows there, since policy
factors cancel. Under the null $S$ has conditionally Gaussian
martingale increments with predictable covariance sum $A$.
Indeed after appending a row, block inversion adds the residualized
row transposed times the null innovation divided by its variance,
and the outer product of that row divided by the same variance.
The row is residualized using the predictive coefficients
$V_{*,{\rm new,old}}V_{*,{\rm old,old}}^{-1}$.

Take $n\le c\sqrt r/(\rho^2\gamma^2\sqrt{j_0})$ calls.
Then $\operatorname{tr}D_*\le r\alpha_*$,
$\alpha_*=c/(R^2\sqrt{j_0})$. On visited coordinates
$A^{-1}$ is the sum of the restricted $D_*^{-1}$ and $\Sigma$.
Thus $\|z\|_1\le\sqrt r\,(z^\top D_*^{-1}z)^{1/2}$ there,
and \eqref{eq:spreadDual} gives by duality
$v^\top Av\lesssim r^{1/3}\|v\|_3^2$.
In fact for some nonnegative path-dependent $T$,
\begin{equation}\label{eq:cubicdual}
 A\preceq\operatorname{diag}T,\qquad
 \|T\|_3\lesssim r^{1/3},\quad\|T\|_1\le 2r\alpha_* .
\end{equation}
For any $H\succeq0$ integrate the dual bound against $N(0,H)$
to get $\operatorname{tr}(AH)\lesssim r^{1/3}
\|\operatorname{diag}H\|_{3/2}$. Separation from the convex set of
diagonals with the stated $3$-norm bound minus the positive cone
would contradict this inequality. For the last constraint take the
harmonic mean of that diagonal majorant and $D_*$, adding a vanishing
ridge before inversion. Both dominate $A$ and the mean is at most
twice either matrix. Choose $T$ beforehand for each possible count vector.

Now $J_*=A^{1/2}EA^{1/2}$ has $\zeta\|J_*\|_{\op}=o(1)$.
By Gaussian integration on each path the log likelihood ratio is
\[
 -\tfrac12\log\det(I+\zeta J_*)+\tfrac\zeta2 S^\top E S
 -\tfrac{\zeta^2}2 S^\top E A^{1/2}(I+\zeta J_*)^{-1} A^{1/2} E S .
\]
This follows by determinant multiplication and matrix inversion,
also for singular $A$. Since $\EE_0 SS^\top=\EE_0 A$, the linear
terms cancel in expectation. Using $\log(1+x)\le x$ gives
$\mathrm{KL}(\mathbb P_0,\mathbb P_1)\le\zeta^2\EE_0\sum T_i Y_i^2$
with $Y=ES$.

The bracket of $Y_i$ is bounded by $b_i=(K_*T)_i\lesssim
B_*=(r/h_0^2)^{1/3}$ by H\"older. The exponential martingale gives
$\Pr_0(|Y_i|>u,b_i\le v)\le2e^{-u^2/(2v)}$.
The mixing bound and $\|T\|_2\lesssim\sqrt r$ give at most
$Cr\log M/(h_0\alpha_*^2)$ indices with $b_i>8\alpha_*$.
By \eqref{eq:cubicdual} and $\EE_0\max Y_i^2\lesssim B_*\log r$
their expected contribution to $\sum T_iY_i^2$ is
$O(r(\log M/(h_0\alpha_*^2))^{2/3} B_*\log r)=o(r\alpha_*^2)$,
since $\alpha_*\ge M^{-.01}$. Elsewhere, above
$u^2=C\alpha_*\log(e/\alpha_*)$ with $C$ large, the integrated
third moment per coordinate is $O(\alpha_*^3)$. H\"older
and Jensen give $O(r^{1/3}(r\alpha_*^3)^{2/3})$ for these terms.
Below $u$ use $\|T\|_1$. Altogether
\[
 \mathrm{KL}(\mathbb P_0,\mathbb P_1)\lesssim
 \zeta^2r\alpha_*^2\log(e/\alpha_*)\lesssim c^2\log(e/c).
\]
Take $c$ sufficiently small and use Pinsker's inequality.

By Section~\ref{sec:hide} work with hidden inputs. Setting
$\varepsilon=0$ in the transcript alone costs $O(n\varepsilon\sqrt r)$
by sequential coupling. Simulate and store $I,H,A,N_1,N_2$ from
their common law. Only label one needs a query at $I$. Follow the
original policy with its seed, padding queries at the end. Write
$\mu=\rho(\gamma(Vu)_I+g_I)$ and take bounded $F_*(y)=\sum_{j=1}^3 c_j e^{j^2/2}\sin(jy),\qquad \sum c_jj=1,\qquad \sum c_jj^3=\sum c_jj^5=0 .$ The Vandermonde determinant ensures a unique solution. For
$Y_*\sim N(\mu,1)$ the expectation of $F_*(Y_*)$ is $\mu+O(|\mu|^7)$.
Report a sign of mean $\eta\{(H+bN_1+b\lambda N_2)/\ell+A F_*(Y_*)\}$,
valid for small $\eta$. The averaged mean error is $O(|\mu|^7)$,
so uniformly on the restricted priors the total coupling cost is at most $Cn(\rho\gamma a^{1/4}\sqrt{\log r})^7 \lesssim a^{9/4}(w/\ell)^5(\log r)^{7/2}=o(1)$ since $a\le m$ and $s+p/2>1/2$. Each call costs at most one query.
Restricting either prior costs at most its discarded mass
by contraction. Take the Gaussian variation distance strictly below $1-\alpha-\beta$,
then let $\varepsilon$ decrease. This proves \eqref{eq:strongall}.

\section{Search with second moments}\label{sec:search10}
\begin{proof}[Search step of Theorem~\ref{thm:adaptiveK}]
Take the parameters and residual bound of Section~\ref{sec:upperS}
for $j\to\infty$. We fit around a common centre and exchange
records at each update to locate unstable directions. A Poisson
pilot screens inputs. Group revisits and calibration correct the
screening bias. Interpolation cancels terms that repeat a fit.

Write $\Psi=\Psi_m$, $W=1\vee(\|\Psi\|/\sqrt M)$,
$T_{\rm cut}=M^{-\epsilon_0}/\sigma$, $\Psi_t=\Psi\ind_{W\le T_{\rm cut}}$,
$D=e^{\epsilon j}$ and $U=D^{C_1}$ ($c_U=C_1\epsilon$).
Fix polynomial margins and $C_1$ as below, then $\epsilon_0=c/20$
and finally $\epsilon>0$ small enough that
\begin{equation}\label{eq:gaps10}
 U^{10^8}\{M^{3/4}\sigma+(M\sigma)^{-1}+M^{-\epsilon_0}
                        +M^{-\delta_0}+1/K+1/h_0\}=o(1).
\end{equation}
This uses $\ell/w\ge M^{s+p/2}$ and $R_*\ge e^{j-1}$.
Choose $A$ last. Batches use $N$ fresh inputs unless specified.

\textbf{Choosing a common centre.}
With $c$ from \eqref{eq:chgap13} set $\omega=M^c$,
so $\omega^{-1/40}=o(U^{-3000})$. Fix small $\lambda>0$ before $A$.
Write $y=h/\ell$, $f=\EE[F\mid X]$, $G=Q^*Q$,
$\Sigma=\EE FF^\top$, $N_X=\operatorname{Cov}(F\mid X)$,
$Q\theta_*=P_Zh/\ell$, $\|\theta_*\|\le C_*$ and
$W_t=W\ind_{\{W\le T_{\rm cut}\}}$.

Estimate $\mathcal W(b)=\EE W_t^2(y-f^\top b)^2$ by averaging
$W_{t1}^2(y-F_2^\top b)(y-F_3^\top b)$ over $N$ triples.
Replacing the symmetric quadratic part by its positive part
$\widehat B$ gives $\widehat{\mathcal W}$. With a fresh empirical
$\widehat\Sigma$, retain eigenvalues above $\omega^{-4}$ in
$\widehat\Sigma+\widehat B$ to get $S$ with support projection $P$.
With high probability
\[
 \operatorname{tr}S\lesssim1,\quad
 \Sigma\preceq S+C\omega^{-4}I,\quad
 B=\EE W_t^2ff^\top\preceq S+o(\omega^{-1/40})I .
\]
Indeed raw error is $O_{\Pr}(\sigma)$ and weighted coefficient errors
are $O_{\Pr}(T_{\rm cut}\sigma)$ by Hilbert--Schmidt control and
$\EE W_t^4\lesssim T_{\rm cut}^2$. The latter give uniform error
$o_{\Pr}(\omega^{-1/40})$ on fixed balls. Positive trace costs at
most a constant times the average of $W_t^2$ by the nuclear norm.
Condition on these events. In this argument write $R_0=dG+\lambda I+\omega S,\quad T=R_0^{-1},\quad J=T\omega S,\quad Z(b)=dTQ^*y+Jb .$ Restrict $J$ to $\ran P$ in a measurable basis obtained by ordered Gram--Schmidt.

We select $b,x\in\ran P$ with bounded norms. The resulting
population centre and its discrepancy satisfy
\begin{equation}\label{eq:anchor13}
 \begin{aligned}
 \theta_c&=Z(b)-TJx,\qquad
 u=\omega S(Z(b)-b)-J^\top Jx=\omega S(\theta_c-b),\\
 d G(\theta_c-\theta_*)&=-\lambda\theta_c-u-Jx .
 \end{aligned}
\end{equation}
We require $\|u\|+\|Jx\|\lesssim\lambda$ and
$\widehat{\mathcal W}(b)\le U^{-2000}+\omega^{-1/40}$.
Indeed inversion of $dG+\lambda I$ then gives $\|\theta_c\|\lesssim1$,
$\|G(\theta_c-\theta_*)\|+\|Q(\theta_c-\theta_*)\|^2\lesssim\lambda/d$.
Also $\mathcal W(\theta_c)\lesssim U^{-2000}$ since
$\|S^{1/2}(\theta_c-b)\|^2\lesssim\lambda/\omega$.
These constants are independent of small $\lambda$.

A witness is $b_*=P\theta_*$,
$Z_*=Z(b_*)=\theta_*-\lambda T\theta_*$ and
$x_*=-(I+J^\top J)^{-1}\lambda J^\top\theta_*$.
Then $u=x_*$, $\|x_*\|^2+\|Jx_*\|^2\le\lambda^2 C_*^2$
and $b_*$ passes the weighted check with slack by the bound
on $B$ and $\mathcal W(\theta_*)\lesssim z^2/\ell^2$.

\textbf{Estimating the affine map.}
For each of two independent runs compute the intercept and every
column on the same groups, with conditionally independent halves of length $k$.
Put $n=\lfloor N/k\rfloor$, $\eta=kg\log^3 M/d$. From zero run
$2n$ steps and average immediately before the last $n$ updates, $X^+=X+\eta\{\bar F_1(y e_0^\top-\bar F_2^\top X) -(\lambda I+\omega S)X/d+[0,\omega S]/d\},$ where $e_0$ selects the intercept. Denote the resulting affine
map and linear part by $\widehat Z_s,\widehat J_s$ for $s=1,2$.
For analysis put
$\mathcal Z=[Z_*,J]$, $E_s=[\widehat Z_s(b_*),\widehat J_s]-\mathcal Z$,
$L=\operatorname{diag}(1,(I+J^\top J)^{-1/2})$.
For any fixed $\epsilon_a>0$ we claim with arbitrarily high probability
\begin{equation}\label{eq:anchorgram13}
 \|\omega SE_1 L\|_{\rm HS}+
 \|((\mathcal Z+E_1)^\top(\mathcal Z+E_2)-\mathcal Z^\top\mathcal Z)L\|_{\rm HS}
 \le\epsilon_a .
\end{equation}
Besides the weighted check impose, with fixed $C_2$ large
relative to $1+C_*$,
\[
 \begin{gathered}
 \|b\|\le C_*+1,\quad
 \langle\widehat Z_1(b),\widehat Z_2(b)\rangle\le C_2^2,\quad
 \|x\|^2+\langle\widehat J_1x,\widehat J_2x\rangle\le C_2^2\lambda^2,\\
 \|\omega S(\widehat Z_1(b)-b)-\widehat J_1^\top\widehat J_2x\|
          \le C_2\lambda .
 \end{gathered}
\]
Write $v=(1,b-b_*)$, $q=\|L^{-1}(0,x)\|$. Then $\|v\|\lesssim1$,
$\|L^{-1}v\|\lesssim1+\|Z(b)\|$. Thus the two Gram discrepancies
are at most $C\epsilon_a(1+\|Z(b)\|)$ and $\epsilon_a q^2$.
Consequently $\|Z(b)\|\lesssim1$, $q\lesssim\lambda$, and
\eqref{eq:anchorgram13} transfers the last check to $u$.
For $\epsilon_a$ sufficiently small relative to $\lambda$ the witness
passes strictly. Search a fixed ordered mesh of size $M^{-20}$ on bounded
balls, returning nonrejection on failure. The witness slack suffices
since $\|J\|\lesssim_\lambda\sqrt\omega$ and
\eqref{eq:anchorgram13} bounds all tested coefficients polynomially.

\textbf{Column moments.}
Constants below may depend on $\lambda$. Put $D_0=I-\eta R_0/d$,
a positive contraction. For $J_i'=D_0^iJ$,
\[
 \|J_i'\|_{\rm HS}^2\lesssim\omega,\quad
 \|\Sigma^{1/2}J_i'\|_{\rm HS}^2\lesssim1,\quad
 \|QJ_i'\|_{\rm HS}^2\lesssim\omega/d
\]
by $0\preceq D_0^iT\preceq T$, $dG\preceq R_0$ and
$\omega S^{1/2}TS^{1/2}\preceq I$.
Shift the intercept by the columns times $b_*$.
Consider this recursion and its right multiplication by $L$.
Write $Z=\mathcal Z,\mathcal ZL$ respectively, $h'=\omega,1$.
The target row $ye_0^\top$ is unchanged.
For $V_i=\EE(X_i-Z)(X_i-Z)^\top$ we use
\[
 V_i\preceq D_0^iZZ^\top D_0^i+Ch'\eta I/g+R_i,\quad
 \max_i\operatorname{tr}R_i+\eta\sum_i\operatorname{tr}(GR_i)
 \le\operatorname{polylog} M ,
\]
with $R_i\succeq0$, $\operatorname{tr}(\Sigma R_i)\le1$ and,
for $h'=1$, $\|R_i\|\le1$.

Inductively $\|\EE X_i X_i^\top\|\lesssim h'$ and
$\EE\|\Sigma^{1/2}X_i\|_{\rm HS}^2\lesssim1$ by the transient
bounds. The centred innovation $\Xi_i$ satisfies
\begin{equation}\label{eq:anchorstep13}
 \begin{aligned}
 \EE\Xi_i\Xi_i^\top&\preceq Ch' G/g+K_i/g^2+E_i',\\
 \operatorname{tr}K_i&\lesssim1,\qquad
 \operatorname{tr}E_i'\lesssim
 \omega/d+\|QD_0^i Z_*\|^2+\operatorname{tr}(GR_i)
 \end{aligned}
\end{equation}
with positive remainders. Indeed multiply $ff^\top+N_X/k$ by
the expected squared conditional residual plus
$\operatorname{tr}(N_X\EE X_i X_i^\top)/k$.
The endpoint residual contributes $O(1/g)$ and the identity
part of $V_i$ costs $O(h'\eta/g)=o(1/g)$ pointwise. The other
prediction terms give the trace remainder by the column bounds
and $\|Q\lambda T\theta_*\|^2\lesssim1/d$. The measurement term
allows $K_i=C\{\Sigma+\EE_X N_X\operatorname{tr}(N_X\EE X_iX_i^\top)\}$
of bounded trace by the weighted induction bound and
$\operatorname{tr}N_X\lesssim1$. For $h'=1$ take $K_i=C\Sigma$.

Summing $D_0$ conjugations of $Ch'G/g$ times $\eta^2$ gives the
identity term. Propagate $K_i/g^2+E_i'$ similarly as $R_i$.
Since $D_0^2\preceq I-\eta R_0/d$, absorb
$C\eta^2\operatorname{tr}(GR_i)$ in the trace recursion.
Using $\sum_i\|QD_0^iZ_*\|^2\lesssim1/\eta$, the remaining
cost is $O(n\eta^2/g^2+n\eta^2\omega/d+\eta)$, polylogarithmic.
In particular $\eta^2\sum_i\operatorname{tr}E_i'
\lesssim (\omega g^2/d)\operatorname{polylog} M=o(\omega^{-50})$.
The propagated $K_i$ terms cost $o(1)$ in trace against $\Sigma$
since
$\|D_0^l\Sigma D_0^l\|\lesssim d/(\eta\omega(l+1))+\omega^{-4}$
and $\eta^2g^{-2}\{d\log(en)/(\eta\omega)+n\omega^{-4}\}=o(1)$.
For $K_i=C\Sigma$ the same sum bounds the operator norm.
This closes the induction.

For either run write $V_0'=\EE E_sE_s^\top$,
$V_1'=\EE E_sL^2 E_s^\top$. Up to superpolynomially small
initial error the averages have error
$(d/n)\sum_{i<2n}T J_i\Xi_i$ with
$J_i=D_0^{(n-1-i)_+}-D_0^{2n-1-i}$.
Martingale orthogonality gives
\[
 AV_0'\preceq C(\omega g/d)I+R',\quad
 \operatorname{tr}R'\lesssim1,\quad A\operatorname{tr}V_0'\lesssim1+\omega g,
 \qquad AV_1'\preceq C(T/\omega+\omega^{-4}I).
\]
Indeed $d^2/n\asymp g^2/A$, $TJ_iGJ_iT\preceq T/d$ with left trace $O(1)$ by $\operatorname{tr}G=O(1)$, and $TJ_i\Sigma J_iT\preceq C(T/\omega+\omega^{-4}I)$.
The averaged trace remainder times $g^2$ is $o(\omega^{-40})$.
Thus leading constants are uniform for large fixed $A$.
The squared Hilbert--Schmidt means for $\omega S E_1L$ and
$\mathcal Z^\top E_2L$ are $O(1/A)$ by $\omega\operatorname{tr}(S^2T)\lesssim1$
and $\|\mathcal Z\|_{\rm HS}^2\lesssim\omega$. For
$E_1^\top\mathcal Z L$ use $\|\mathcal Z L\|\lesssim1$ on $R'$
and $\omega^2g/d=o(1)$. Finally
$\EE\|E_1^\top E_2 L\|_{\rm HS}^2=\operatorname{tr}(V_0'V_1')
\lesssim A^{-2}\{\omega g(1+\omega g)/d+1/\omega\}$
by $\operatorname{tr}V_1'\le\operatorname{tr}V_0'$.
Markov proves \eqref{eq:anchorgram13}.

\textbf{Two private recursions.}
Condition on the common observations and successful anchor checks.
Let $C=Q^*D_m=GA_m$. We use, decreasing $\xi$ and $c$ if necessary,
\begin{equation}\label{eq:chgap13}
 g^2/d+\kappa_0^2/M+g^3\kappa_0^2/d^2\lesssim M^{-\xi},
 \qquad 100c<\xi .
\end{equation}
Indeed when $\ell/w=M^b$, $b\le3/4$ and
$\kappa_0^2/\sqrt M\lesssim 1+M^{2b-p}$, the last term costs at most
$Cj^{3/2}(M^{-2b}+M^{4b-3p})$. The middle term costs
$O(M^{-1/2}+M^{1-p})$. These are fixed power margins for $p>1$.

Each site consists of a fresh group, with
$B_i=G-\bar F_{1i}\bar F_{2i}^\top$ and
$h_i=\bar F_{1i}y_i-Q^*y$, centred jointly. From zero run
two successive recursions with disjoint sites, $a^+=D_0a+\eta(\omega Sx/d+B_i a),\qquad z^+=D_0z+\eta\{Q^*y+(\omega S b-\widehat q)/d+h_i+B_i z\}.$ Here $b,x$ are the selected anchor arguments. Each recursion has
$2n$ steps and returns the average before the last $n$ updates,
$\widehat q$ and $\widehat\theta$ respectively.
Their mean paths are $(I-D_0^i)Jx$ and
$(I-D_0^i)\{\theta_c-T(\EE\widehat q-Jx)\}$.
Thus $\EE\widehat\theta-\theta_c$ is superpolynomially small.
The scaled ideal centred error is
$W_0=\sqrt N C^\top(\widehat\theta-\EE\widehat\theta)$.
Signs and the fixed response divisor can be inserted subsequently.

\textbf{Truncating the expansion in independent sites.}
Write $\Pi$ for changing fixed powers of $\log M$.
Expanding gives sums of canonical kernels, each centred in every
argument, because a site occurs at most once per monomial.
Different site sets are orthogonal. For $V\preceq aI+R$,
$R\succeq0$, conditional independence of the halves gives
\begin{equation}\label{eq:chstep13}
 \EE B_i V B_i^\top\preceq
 C'(ga+\|R\|_{\op})(G/g+\Sigma/g^2)+E,\qquad
 E\succeq0,\quad\operatorname{tr}E\lesssim\operatorname{tr}(GR).
\end{equation}
Multiply $ff^\top+N_X/k$ by
$f^\top Vf+\operatorname{tr}(N_XV)/k$, retaining $f^\top Rf$
in the trace remainder.

A path of second moments has size $s$ if it is bounded by $aI+R_i$
with
\[
 a\le s\eta/g,\quad
 \max_i\operatorname{tr}R_i+\eta\sum_i\operatorname{tr}(G R_i)\le s,
 \qquad\max_i\|R_i\|_{\op}\le s/\sqrt\omega .
\]
One more random site maps size $s$ to size $\delta s$,
$\delta=M^{-c/3}$. Indeed propagate
\eqref{eq:chstep13} by $D_0$ with factor $\eta^2$ per innovation.
For $u=(\eta+\omega^{-1/2})s$ the $G$ term costs
$O(u\eta/g)I$. The other terms cost trace plus energy at most
$C(n\eta^2u/g^2+\eta s)$ by $D_0^2\preceq I-\eta R_0/d$.
Their operator bound is $C u\{\eta d/(\omega g^2)+n\eta^2/(\omega^4g^2)\}+C\eta s$ by $\Sigma\preceq R_0/\omega+C\omega^{-4}I$.
These give the stated contraction.

The first random order on each deterministic mean has size $\Pi$.
Its innovation covariance is bounded by
$C'(G/g+\Sigma/g^2)+E_i$, where
$\operatorname{tr}E_i\lesssim\omega/d+\|QD_0^i\theta_c\|^2$
up to negligible error. Use the endpoint bound, the anchor estimates
and $\|QD_0^i Jx\|^2\lesssim\omega/d$ as in
\eqref{eq:anchorstep13}. The propagated trace remainder costs
$O(n\eta^2\omega/d+\eta)$.
An averaged first-stage component of size $s$ passes into the
second stage by $-(I-D_0^i)T$ with size at most $\Pi s$,
since $TGT\preceq T/d$ and $n\eta/d\le\Pi$.
Consequently degree $r\ge1$ has size at most
$\Pi(r+1)\delta^{r-1}$ by splitting at its first-stage degree.
For each degree the new innovation is orthogonal to the past,
so the propagation sums already count all time choices.
Jensen handles averaging. For any prescribed $A_1$ one may
retain a fixed degree $l$ with omitted second moment
$O(M^{-A_1})$ in squared norm of $W_0$ and in any bounded
coefficient direction, since $N$ is polynomial and
$CC^\top\preceq C'G$ has bounded trace.
In particular the coefficient covariance has operator norm
$O(\Pi/\sqrt\omega)$.

\textbf{Covariance of the score.}
A centred innovation in either recursion contributes to $W_0$
through the transpose of $(\sqrt N/n)A_i$, where $A_i=d T L_i C,\qquad L_i=J_i\ \text{or}\ -J_i(I-\bar D)T,\qquad J_i=D_0^{(n-1-i)_+}-D_0^{2n-1-i}.$ Here $\bar D$ averages $D_0^i$ over the second averaging window.
The second formula transfers first-stage innovations. The $L_i$
are bounded, self-adjoint and commute with $T$.
We have
\begin{equation}\label{eq:chread13}
 \begin{gathered}
 \|A_i\|_{\op}\lesssim\kappa_0\sqrt\omega,\quad
 \|G^{1/2}A_i\|_{\op}\lesssim1,\quad
 \|G^{1/2}A_i\|_{\rm HS}^2+
          \|\Sigma^{1/2} A_i\|_{\rm HS}^2\lesssim\kappa_0^2 .
 \end{gathered}
\end{equation}
For the first bound use $dTG=I-\lambda T-J$.
For the $G$ bounds use
$A_i^\top GA_i\preceq C'd C^\top T C
\preceq C'A_m^\top GA_m$.
For the raw bound expand
$A_i=L_i(I-\lambda T-J)A_m$.
Then $\|\Sigma^{1/2}L_iJ\|_{\rm HS}\lesssim1$
since $\|\omega S^{1/2}L_i T S^{1/2}\|_{\op}\lesssim1$,
$\operatorname{tr}S\lesssim1$, $\Sigma\preceq S+C\omega^{-4}I$
and $\|J\|_{\rm HS}^2\lesssim\omega$.

The full innovations have second moments at most
$C'(G/g+\Sigma/g^2)+E_i'$ with
$\sum_i\operatorname{tr}E_i'\lesssim
\Pi(n\omega/d+1/\eta)$.
Indeed add the deterministic-mean bound and
\eqref{eq:chstep13} for the centred path of size $\Pi$,
where $\Pi(\eta+\omega^{-1/2})=o(1)$.
By orthogonality and \eqref{eq:chread13},
\begin{equation}\label{eq:chcov13}
 \operatorname{Cov}W_0\preceq C'I+E,\quad
 E\succeq0,\quad\operatorname{tr}E\lesssim\kappa_0^2/g,\qquad
 \operatorname{tr}\operatorname{Cov}W_0\lesssim\kappa_0^2 .
\end{equation}
The $G$ terms give the bounded operator and trace $O(\kappa_0^2)$,
the raw terms cost $O(\kappa_0^2/g)$ in trace and the last terms cost
$\Pi\kappa_0^2\omega g\{\omega/d+1/(n\eta)\}=
o(\kappa_0^2/g)$.
In particular no logarithm multiplies the leading terms.

\textbf{Slices at fixed observations.}
For either a bounded coefficient direction or a bounded direction of
$W_0$, write $F=\sum_I F_I$ for its centred canonical expansion.
For every nonempty set $B$ of at most $l$ sites, fix any allowed
values there. Integration over the remaining sites gives $\sum_{I\supseteq B}\EE_{-B} F_I^2 =\EE_{-B}\left|\prod_{i\in B}(I-\EE_i)F\right|^2 .$ Indeed distinct surviving sets remain orthogonal off $B$.
Evaluate the product of differences chronologically.
At the first fixed site retain only $\eta$ times the centred
innovation at its fixed value. At later fixed sites retain only
$\eta B_i$ applied to the incoming difference.
Between them propagate linearly with ordinary random updates.
A first-stage difference still enters the second stage as a
constant force, which drops out after the first fixed second-stage
site. In each stage set output contributions before its last
required site to zero. Incoming states at fixed sites still
use all earlier updates, including the first-stage average in
the second-stage force.

The state immediately after the first fixed update has squared
mean norm $O(\eta^2)$, since $\|B_i\|_{\rm HS}+\|h_i\|\lesssim1$
uniformly and the incoming second moment has bounded operator norm.
Between fixed sites the path has size $\Pi\eta^2$ with the final
operator restriction on $R_i$ dropped. Indeed deterministic
propagation of a state of trace $s$ costs $O(s)$ in trace plus
energy. From this relaxed bound the first random order has
full size $\Pi s$ by the contraction calculation with $u=O(s)$.
Subsequent orders contract. Transfer between stages preserves
the relaxed bound up to $\Pi$ by the same $TGT$ estimate.
Each later fixed site restarts with trace at most $C\eta^2$
times the incoming operator bound. There are only a fixed number
of restarts. This proves a squared coefficient slice bound
$\Pi\eta^2$.

For a score direction use \eqref{eq:chread13} after the last
fixed site. If it lies in stage two, its deterministic propagated
contribution has squared mean at most $CN\kappa_0^2\omega/n^2$.
Otherwise the deterministic force from the first average costs
at most $\Pi N\eta^2\kappa_0^2\omega/d^2$, by the coefficient
slice bound and $\|T(I-\bar D)C\|_{\op}\lesssim
\kappa_0\sqrt\omega/d$.
The remaining second-stage innovations cost at most
\[
 \Pi\frac{N}{n^2}
 \left\{n\eta^2(1/g+\kappa_0^2\omega/g^2)
                           +\kappa_0^2\omega\eta\right\}
\]
by \eqref{eq:chstep13} applied to the relaxed size bound,
since the trace remainders sum to $O(\Pi\eta)$.
Thus every squared score slice is at most
$\Pi N\kappa_0^2\omega/n^2
\lesssim\Pi\omega g^3\kappa_0^2/d^2\le M^{-\xi/2}$.
All slice estimates survive degree truncation by nonnegativity.

\textbf{Using the exchanges.}
Use Lemma~\ref{lem:swap13} with slice bound $M^{-c}$ on coefficient
directions, relaxing to $M^{-c_5}$ only for row selection,
$0<c_5<c/10$. At each private site draw two independent groups
separately from candidate inputs. Recompute both stages under
fair exchanges, holding common data fixed.
Condition on any independent polynomial list of bounded directions.
For fixed bounded $F$ put $a=F^\top(\widehat\theta-\theta_c)$.
The moment estimate in the lemma and the truncation tail give
$\EE[a^2\ind_{|a|>\omega^{-1/8}}]\le M^{-20}$ for sufficiently
large fixed degree and moment order, since the variance is
$O(\Pi/\sqrt\omega)$ and the squared slice $O(\Pi\eta^2)$.
Integrate over a fresh feature and apply Markov.
Clip $R=(y-F^\top\widehat\theta)/C_0$ to $[-1,1]$ with fixed slack
at $\theta_c$. Put $v=\sqrt N\EE R\Psi_t$ using separate readings.
Directional Cauchy--Schwarz gives
\begin{equation}\label{eq:chspl13}
 \sqrt N\EE_{\rm fresh} R\Psi_t
     =v_c-W_0/C_0+e_0',\quad
 \|e_0'\|\lesssim\omega^{-1/8}\sqrt N/T_{\rm cut}+o(M^{-1})
                     =O(\omega^{-3/40}),
\end{equation}
with high probability, where $v_c$ uses $\theta_c$ and the
same truncation. This bounds the omitted tail of the
\emph{difference} using $\Pr(W>T_{\rm cut})\lesssim T_{\rm cut}^{-2}$.
The deterministic centre satisfies $\|v_c-\sqrt N\nu_m/(C_0\ell)\| \lesssim\lambda\sqrt N\, w/(C_0\ell)+O(\sqrt N/T_{\rm cut})$ by \eqref{eq:anchor13}. The last term is $o(\sqrt N\, w/\ell)$.

Estimate all $Cx'$ on the listed probe directions from one fresh
batch of $N$ pairs. Among $C'\log M$ block means of
$F_1(x'{}^\top\Psi_2)$ take $c_{x'}$ minimizing median distance
to the others. Bounded directional second moments and the binomial
bound give simultaneous Hilbert error $O(\sigma\sqrt{\log M})$.
Under each exchange evaluate $\sqrt N c_{x'}^\top\widehat\theta$.
Up to $\sqrt N c_{x'}^\top\EE\widehat\theta$, which cancels in
differences, this approximates the degree truncation of
$x'{}^\top W_0$ to $M^{-c_5/3}$ simultaneously with high probability
per run. Indeed condition on normalized estimation errors and apply
the coefficient moment bound and a union bound, using $c_5<c/10$.
This permits the approximate rule of Lemma~\ref{lem:swap13}. By \eqref{eq:chcov13} the weighted sum of the row
variances is at most $C D^{C'}\kappa_0^2/M$ for a list with
summed frame bound $D^{C'}I/M$. Taking the geometric exponent
sufficiently small, the marked rows have polynomially small
weighted mass with high probability.

For analysis split $W_0=X+Y$ by the spectral projection of its
conditional covariance above twice the constant in
\eqref{eq:chcov13}, putting that part in $Y$. Then
\[
 \operatorname{Cov}X\preceq C''I,\qquad
 \EE\|X\|^2\lesssim\kappa_0^2,\qquad
 \EE\|Y\|^2\le 2\operatorname{tr}E\lesssim\kappa_0^2/g.
\]
Both projections inherit the slice bounds. With the negligible
truncation variance restored, each directional variance is bounded
by that of the sum by zero cross covariance. Hence on unmarked
rows both fresh projections are uniformly polynomially small by
the lemma's moment bound and the degree tail. The split is for
analysis only and allows dependence. The last trace bound is
uniform for large fixed $A$ since $N/(ng)\asymp1$ and the trace
remainders vanish. Thus $\|Y\|$ is small relative to $\sqrt N w/\ell$
with arbitrarily high fixed probability for large $A$. For independent private runs the inner product of
the two $X$ terms is $O_{\Pr}(\kappa_0)=o_{\Pr}(\kappa_0^2/g)$,
as $g/\kappa_0\lesssim \sqrt{j}\,\kappa_0/\sqrt M$.
Mixed products use the bounded covariance of $X$ against the
independent other run.

\textbf{Fitting and measuring.}
Write $v_*=\sqrt N\nu_m/(C_0\ell)$. For each such fit,
with arbitrarily high probability,
\begin{equation}\label{eq:fit10}
 \EE W_t^2\{\EE[R\mid X]\}^2+\EE\{\EE[R\mid X]\}^2\lesssim U^{-1000}.
\end{equation}
Indeed the weighted raw squared discrepancy from the centre is
$O_{\Pr}(\Pi/\sqrt\omega)$ by contraction and the coefficient
bound applied against $\EE W_{t1}^2 F_2F_2^\top$ of bounded trace. Use \eqref{eq:anchor13}
and $\Pr(W>T_{\rm cut})\lesssim T_{\rm cut}^{-2}$.

Fix an independent validation run $R_{\rm val}$. On fresh data minimize
ordinary paired residual loss over a fixed ball containing the
centre, subject to empirical weighted squared discrepancy from
$R_{\rm val}$ at most $U^{-1500}$, using the same feature reading in
both predictions and a separate weight. Uniform errors are
$O_{\Pr}(\sigma)$ and $O_{\Pr}(T_{\rm cut}\sigma)$ by the coefficient
bounds above. The centre is feasible. Thus the resulting bounded
residual $R^0$ (same divisor, enlarged in advance) satisfies
\eqref{eq:fit10} and, at a null,
$\EE[(\EE[R^0(Y_2,H)\mid Y_1])^2]\lesssim\sigma$
by raw orthogonality and squared error $O_{\Pr}(\sigma)$,
using another reading $Y_2$ at the same input as raw $Y_1$.
Reject first if the inner product of fresh $\sqrt N$-scaled
paired means for $R_{\rm val}$ and a separate run exceeds $C'\sqrt M$.
Its conditional variance is $O(M+\|v_1\|^2+\|v_{\rm val}\|^2)$.
Thus by the preceding product bounds it suffices to treat
$\|v_*\|,\|v_c\|\le C_A M^{1/4}$. Take $\lambda$ small for
the centre bias and $A$ large for the other errors.

All runs use fresh sites unless stated. For any fixed number we have, absorbing signs, the
divisor and negligible errors in \eqref{eq:chspl13}, 
\[
 v_i=v_c+X_i+Y_i,\qquad \|Y_i\|=O_{\Pr}((M/j)^{1/4}),\quad
 \|v_i\|^2\le M^{1-4\delta_0}.
\] The pairs $(X_i,Y_i)$ are conditionally independent across runs.
$\EE X_i X_i^\top\lesssim_+ I$, where $\lesssim_+$ denotes
positive order up to constants. On any polynomial list with
frame bound $D^{C'}I/M$ (summed empirical second moments)
the exchange rule ensures all remaining projections of both
terms have magnitude $\le M^{-2\delta_0}$ with high probability,
for some sufficiently small fixed $\delta_0>0$ (choose $\delta_0\ll c_5$).
Fix integer $l>20/\delta_0$, $L=10^{10}(l+1)^4$,
$\mathcal D=D^L$, $U=\mathcal D^{10^6L}$ and
$P_*=10^6l$, taking $\epsilon$ small enough throughout.
All pilots below use runs other than validation.

\textbf{An exactly centered pilot.}
From here $\omega$ denotes a row weight, $C$ a pilot second
moment and $B$ a normalized probe. Pilot records for a subset
use the arithmetic mean of the clipped residuals from its fits
on the same reading, so $v$ is the mean of their score vectors.

Set $\mathcal E=\{W\le D^5\}$, $B=\ind_{\mathcal E}\Psi/(\sqrt M W)$,
$\omega=W\ind_{\mathcal E}$, $\Psi_l=\ind_{\mathcal E}\Psi$ and $\Psi_h=\Psi_t-\Psi_l$.
A record $X'$ is $R\Psi_l$ on $\mathcal E$ and $\bar R\Psi_h$ otherwise,
using $\lceil D^{10}\rceil$ residuals only for nonzero high probes.
Its mean is $\mu=\sigma v$, its second moment $C$ has bounded norm, and
the high part $C_h$ has trace $O(MD^{-10})$ by \eqref{eq:fit10}.
The expected cost is bounded since $\Pr(W>D^5)\lesssim D^{-10}$.
Use a Poisson number of independent records with mean $N$. Form $Z=N^{-1/2}\sum_l X_l',\qquad P_x(t)=\prod_l(1+it x^\top X_l'/\sqrt N).$ The Poisson generating function gives $\EE Z=v$,
$\operatorname{Cov} Z=C$ and
\begin{equation}\label{eq:s11pois}
 \EE P_x(t)=e^{itx^\top v},\qquad
 \EE P_x(t)P_y(t')=e^{i(tx+t'y)^\top v-tt'x^\top Cy}.
\end{equation}

For standard normal $G$ take $q=\Pr(|G|>h_G)$ with
$h_G^2=c_Gj$, $0<c_G<\epsilon/5$, so $q^{-1}\le D^{1/10}$.
Put
\[
 \begin{gathered}
 \psi(y)=q^{-1}\operatorname{sgn}(y)\ind_{\{h_G<|y|\le2h_G\}}
       +\beta_0 y\ind_{\{|y|>2h_G\}},\\
 \beta_0=\frac{\EE |G|\ind_{\{h_G<|G|\le2h_G\}}}
                   {q\EE G^2\ind_{\{|G|\le2h_G\}}}.
 \end{gathered}
\]
Then $\beta_0\asymp\sqrt j$ and $f_0(y)=\psi(y)-\beta_0 y$
is odd, supported on $[-2h_G,2h_G]$, bounded by $C'q^{-1}$
and has zero first Hermite coefficient. For small fixed $s_0>0$
let $h_1(x)=\EE f_0(s_0 x+G)/s_0$. Estimate $h_1(x^\top v)$
without bias by $\widehat h_1(x)=\frac1{2\pi s_0}\int \widehat f_0(t)e^{-t^2/2} P_x(s_0t)\,dt ,$ with Fourier transform using $e^{-ity}$. This real integral is
a finite combination of normal derivatives. We have
\begin{equation}\label{eq:kernel11}
 \EE\widehat h_1(x)\widehat h_1(y)=
 \sum_{l\ge0}\frac{h_1^{(l)}(x^\top v)h_1^{(l)}(y^\top v)}{l!}
                                (x^\top Cy)^l .
\end{equation}
Expand \eqref{eq:s11pois} in the mixed term. For radius-two
arguments a sufficiently small $s_0$ makes the Gaussian factors
dominate the absolute series. For fixed $C_*>1+\|C\|_{\op}$
chosen from the envelope take $s_0$ so that
$C_*^{l/2} h_1^{(l)}/\sqrt{l!}$ and its first four derivatives are bounded
by $C'q^{-1}8^{-l}$ by Hermite orthogonality.

\textbf{Implementing the linear part by screening.}
Estimate $C_l=C-C_h$ by an independent average of low record
outer products. With high probability the operator error is
$O(\sqrt M\sigma D^5\log M)$ by matrix Bernstein \citep{Tropp}.
Stop if the estimated norm exceeds twice the envelope. Let
$J_B=s_0 B^\top Z+\sqrt{1-s_0^2 B^\top\widehat C_l B}\,G'$,
with independent standard normal $G'$ and jitter variance
at least $1/2$. Then
\begin{equation}\label{eq:cheap11}
 \begin{aligned}
 \EE|\widehat h_1(B)-\EE_{G'}f_0(J_B)/s_0|^2
     &\lesssim q^{-2} j \{B^\top C_hB+o(D^{-100})\},\\
 \Pr(|J_B|>h_G)&\le q+C'(|B^\top v|+\sqrt{B^\top C_h B})+o(D^{-100}).
 \end{aligned}
\end{equation}
These bounds include pilot randomness and hold replacing
$B$ by any fixed vector of norm at most two.
For the first bound compare $P_B(t)$ with
$\exp(itB^\top Z+t^2 B^\top\widehat C_l B/2)$.
Poisson splitting gives independent low and high factors.
For the high factor both expressions differ from the phase of
its mean shift in root mean square by
$O(|t|\sqrt{B^\top C_h B}\,e^{C't^2})$ by \eqref{eq:s11pois}
and the variance of the high sum. For the low factor use the
cross moment with the conjugate phase. Its exponent is
\[
 N\EE[(1+itU_0)e^{-itU_0}-1]
       = t^2 B^\top C_l B/2+O(|t|^3\sqrt M\sigma D^5),
 \quad U_0=B^\top R\Psi_l/\sqrt N .
\]
The real part is at most $C't^2$. Together with the two second
moments this bounds the squared error for the low factors by
$C'(1+|t|^4)e^{C't^2}\sqrt M\sigma D^5\log M$.
Integrate at $s_0t$, using $\|\widehat f_0\|_\infty\lesssim
q^{-1}\sqrt j$. For the second bound replace the high sum by its
mean using the bounded derivative after jitter. Split the low sum
into $N$ independent Poisson batches of mean count one.
Replacing by matched normals costs $O(\sqrt M\sigma D^5)$ by
Taylor through degree two, since the jitter gives bounded derivatives
and the summed absolute third moments have this order.
Normal integration proves the assertion.

\textbf{Cancelling low powers.}
Interpolate the screens to $s_0=0$ from $l+6$ distinct small
positive values with common pilot and independent jitters. The
weights preserve the linear term and cancel powers one through
$l+5$. Thus the combined $h_1$ has zero derivatives through $l+6$
at zero by Taylor expansion in $s_0$. Use this combination throughout.
The kernel identity follows by bilinearity.

\textbf{Separating directions on the validation list.}
First readings mean raw $Y_{1i}$ alone. In null arguments
conditioning on these and independent preparations excludes
targets, private inputs, deep checks and flags.
On $N$ independent inputs observe $B_i,\omega_i$ from one reading.
Brackets denote empirical averages with the original denominator,
also on subsets. Use $[f]=\langle(1+\omega^2)f\rangle$ in the
geometry. By matrix Bernstein, with high probability
$[BB^\top]\lesssim_+ I/M$ and $[1]\lesssim1$. Positive order
up to a constant is denoted by $\lesssim_+$.

Start at $z_i=B_i$. If a normalized nonzero current vector has
absolute inner product above $\mathcal D^{-100}$ with current vectors on
a set $c$ of mass $p_c=[\ind_c]\ge \mathcal D^{-200}/M$, let $Q_c$ project
above $\mathcal D^{-200}/2$ in $[zz^\top\ind_c]/p_c$. Subtract
$a_{ic}=Q_cz_i$ there, zero elsewhere. Retire a row after
$\lceil \mathcal D^{600}\rceil$ memberships and break ties by list order. Each step
decreases the second moment by
$[a_ca_c^\top]\succeq p_c\mathcal D^{-200}Q_c/2$ with $Q_c\ne0$.
Thus the procedure terminates, with
\[
 \sum p_c\lesssim \mathcal D^{200},\quad
 \sum p_c Q_c\lesssim_+ \mathcal D^{200} I/M,\quad
 [zz^\top]+\sum[a_ca_c^\top]\lesssim_+ I/M .
\]
Retired rows have mass $O(\mathcal D^{-400})$. Put $z=b=0$ there
and elsewhere $b=B-z=\sum_c a_c$. Thus $[bb^\top]\lesssim_+I/M$,
and $[[ (z^\top z')^4]]\lesssim \mathcal D^{-200}/M$ by splitting
each anchor's projections at the stopping threshold.

At each nonretired row use ordered pairs $c,d$ of its memberships,
including equal indices. Call a pair close if
$p_{cd}=[\ind_{c\cap d}]\ge 1/(MU)$ and distant otherwise.
Keep distinct labels for singles and ordered pairs even when
sets coincide. For $J=c$ or a close intersection let $P_J$ project above
$\mathcal D^{-100000L}$ in the weighted within-set second moment of $b$.
Put $r_J=(I-P_J)b$, using $cd$ for an intersection.
Each projection has rank at most $4\mathcal D^{100000L}$ and
\[
 \sum_J p_J P_J\lesssim_+ \mathcal D^{101200L} I/M,\quad
 \sum_J [\ind_J(P_Jbb^\top P_J+r_Jr_J^\top)]\lesssim_+
 \mathcal D^{1200} I/M
\]
by commutation and the membership bound.

\textbf{Locating simultaneous projections.}
Freeze groups and denominators. Direct validation will apply
to retired and marked rows. In the ball $\|w'\|\le V=M^{1/4}\sqrt D$
restrict, with $\lambda_1(t)=1\wedge t^2$,
$[\lambda_1(z^\top w')^2]\le D^{-70}/\sqrt M$ and
\begin{equation}\label{eq:sim12}
 [\lambda_1(f^\top w')\lambda_1(g^\top w')]\le \mathcal D^{-35000}/\sqrt M .
\end{equation}
Brackets here include sums over labels.

Use $(a_c,r_c)$, $(a_c,r_{cd})$ on close pairs, and
$(a_c,a_d),(a_c,P_db)$ on distant pairs. Each marginal second
moment has norm $O(\mathcal D^{1200}/M)$ by membership. In each case
$[[(f^\top f')^2(g^\top g')^2]]\lesssim \mathcal D^{-90000L}/M$.
Indeed fix the primed vectors. For the residual pairs bound the
first square by $C\|Q_c f'\|^2$ and integrate the second within
$J$, gaining $\mathcal D^{-100000L}$. Sum using the $Q_c$ bound.
For distant pairs use $p_{cd}<1/(MU)$ and
$\|\sum_c Q_c\|_{\op}+\|\sum_c P_c\|_{\op}\lesssim \mathcal D^{102000L}$
from the minimum group mass.

For a vector $v$ write
$x_c=a_c^\top v$, $u=b^\top v$, $s_J=b^\top P_Jv$.
Check exchanges on $z,b,a_c,P_Jb$. Any mark removes the row.
Use a fresh reference fit, with score mean $v_r$, for the rest of
the marking and the exchange optimization below. Let $\rho_i(u)$
be the largest absolute projection on $z,b,a_c,P_Jb$ in a row.
Write $\rho=\rho_i$. Mark estimated $\rho(v_r)>D^2/2$ using
medians of independent block means of $\sqrt N X'$.
For any fixed $a>0$, enough blocks give error tail $C_at^{-a}$
per projection at $t\ge1$. Split at $D^2/4$. By exchange accuracy
$\rho(v_r)\le2\rho(v_c)$ above this split. Since
$[\rho(v_c)^2]\lesssim\mathcal D^{1200}V^2/M$, a union bound
below it gives marked mass $O_{\Pr}(D^{-390})$ for large $a$.
On remaining rows
\begin{equation}\label{eq:tail13}
 [\rho(v_r)^{P_*}\ind_{\rho(v_r)>D^2}]\le M^{-1/2}U^{-100000},
 \qquad P_*=10^6 l .
\end{equation}
Given the list and reference fit, missing a row with $\rho(v_r)>D^2$
requires error at least $\rho(v_r)/2$ on a maximizing slot.
For $a>P_*$ the conditional expected left side is therefore at most
$C_a D^{-2(a-P_*+2)}[\rho(v_c)^2]$. This uses comparison with $v_c$ only on the indicated tail. Since $U$ and $\mathcal D$ are fixed
powers of $D$, take $a$ large and apply Markov.

We ensure the stated restrictions for every point of the small
ball within $M^{-\delta_0}$ of $v_r$ in all listed projections.
Use $(f,g)=(z,z)$ or a mixed list and write $B=D$ or $\mathcal D$
respectively. Its frame bound is $B^{1201}/M$ and fourth overlap
at most $B^{-190L}/M$. Set $a=f^\top v_r,\ b'=g^\top v_r$,
$Q=10^7 l^2$, $A_0=V^2/M$. At each of $\lceil B^Q\rceil$ stages,
zeroing earlier marks, form $T=M[f^{\otimes 2l}\otimes g^{\otimes 2l}],\quad T_i=T[f_i],\quad u=M[a^{2l-1}(b')^{2l} f],$ where tensor arguments denote contractions starting in the first
slot. Use $4l-1$ independent pilot means rescaled to mean $v_r$
from disjoint batches of $\lfloor N/B^Q\rfloor$ records each.
They have covariance at most $CB^Q I$. Mark row $i$ if contracting
$T_i$ with these estimates in any subset of $k$ corresponding
slots gives norm above $h_k=B^{-L/4+2Qk}$, including $k=0$.
For true contractions $T_{i,S}$ the squared error in expectation
is at most
$\sum_{J\subsetneq S}(CB^Q)^{|S|-|J|}\|T_{i,J}\|^2$
by independence. We have $[\|T_i\|^2]\le B^{1201-190L}$ by
the frame and fourth overlap bounds. For nonempty $S$,
$[\|T_{i,S}\|^2]\le B^{5000+20l} M^{-\delta_0}$
by applying the frame bound on the first slot and then the
Gram operator bound on remaining slots. Indeed for two or more
use absolute row sums by Cauchy, and the scalar product of the
contracted projections has squared average bounded using
$\|v_r\|^2/M\le M^{-2\delta_0}$ and \eqref{eq:tail13}.
Thus the total marked mass is $o_{\Pr}(D^{-400})$.
Where $|f_i^\top u|>2h_{4l-1}$, take a smallest subset whose
true contraction exceeds twice threshold. By the error bound
the survival probability is $O(B^{-3Q})$.

To verify the decrease put $H=[(ab')^{2l}]$, $F=\|u\|^2/M$.
Then $H^2\lesssim A_0 F+A_0^2 B^{-2Q}$. Indeed replace $v_r$
by $v_c$ in $H=v_r^\top u/M$. The error is at most
$CM^{-\delta_0}[|a|^{2l-1}|b'|^{2l}]$.
Every absolute product of total degree $2l$ to $8l$ has average
at most $B^{3000+40l} A_0$, by the frame for $v_c$, the projection
errors, $l\delta_0>10$ and the tail bound.
In $F=[a^{2l-1}(b')^{2l} f^\top u]$ separate new marks,
small contractions and other survivors. By Cauchy and the
survival bound, with $J$ the new marks' share of $H$, $F\lesssim B^{5000+40l}\{\sqrt{F(\EE J+A_0 B^{-3Q})} +h_{4l-1} A_0+B^{-3Q}\sqrt{F A_0}\}.$ Here the expectation is conditional on earlier stages. Absorb
the square roots and sum using $\sum J\le H_{\rm initial}$.
As $H$ decreases, $\EE H_{\rm final}^2\lesssim A_0^2 B^{-Q/2}$.
If either projection at $w'$ is below $B^{-50000}$, use the
other's second moment in the desired product. Else both are
bounded by twice their absolute reference values, so the product
is bounded by $4^{2l}B^{200000l}(ab')^{2l}$. This proves the
restrictions with slack by Markov.

Zero projection slots on direct rows from now on, keeping their
original $B_i$ for the linear decision. Use symmetric $M^{-10}$
meshes on the small ball and on the larger ball
$\|v\|\le M^{1/2-\delta_0}$. Require \eqref{eq:tail13} on both
and the simultaneous bounds only on the small one, doubling
thresholds including the tail cutoff. The indicated nearby points
have retained neighbors, since above $2D^2$ the relative change
in the power is negligible.

Put $k_1(t)=h_1(t)/t^2$ with $k_1(0)=0$ by oddness and the
zero first coefficient. Define the following group functions,
setting them to zero off their sets and on direct rows.
For each close ordered pair and each single group respectively use
\begin{equation}\label{eq:expand12}
 \begin{aligned}
 F_{cd}(v)&=x_c x_d\{k_1(s_{cd})+(u-s_{cd})k_1'(s_{cd})\},\\
 F_c(v)&=2x_c k_1(s_c)\,v^\top y_c,\qquad
 y_c=\sum_{d:\,cd\ {\rm distant}}a_d .
 \end{aligned}
\end{equation}
Write $L_z=h_1(z^\top v)$ and
$L_{cd}=x_c x_d$ times
$k_1(u)-k_1(s_{cd})-(u-s_{cd})k_1'(s_{cd})$
on close pairs and $k_1(u)-k_1(s_c)-k_1(s_d)$ otherwise.
Then $L=L_z+\sum L_{cd}=h_1(z^\top v)+h_1(u)-\sum F_J$
on the nondirect rows. Here $L$ as a function denotes the
remainder. In exponents $L$ retains its numerical meaning.

\textbf{Which groups to revisit.}
For each pilot choice below, use $R^0$ as the validation
residual, writing $R=R^0$ and $\tau_X=\EE[R^0\mid X]$ on the list.
Condition for analysis on the candidate inputs as well as the
list. Write $\tau_i=\tau_{X_i}$, so
$\langle\tau^2\rangle\le U^{-900}$ with high probability.
Below $\pi_J$ is the unweighted fraction of rows in $J$ and
$\langle\cdot\rangle_J$ their average, including direct rows
with functions set to zero. We have
$1/(MU^2)\le\pi_J\lesssim U/M$ and at most $U$ memberships
per row. Select each group independently with probability
$p=U^{-40}$. On the union of selected groups take $\lceil U^{30}\rceil$
residual readings per input, sharing them across groups.
Their expected cost is $O(N)$. Analyze flags generated also
on unselected groups using potential readings, so the flags
$I_J$ are independent of the selection coins.

We give a flag rule with two properties. Put
$\alpha=\sigma\sqrt M U^{-4}$. First, at a null the total
mass of flagged groups is at most $U^{-150}$ with high probability.
Second, on either hypothesis
\begin{equation}\label{eq:flags12}
 \textstyle\sum_J(1-I_J)
       |\langle\omega\tau F_J(v)\rangle|=o_{\Pr}(\sigma).
\end{equation}
Here $v$ denotes a subset mean as specified below.
It differs on every remaining projection from $v_c$ by $O(M^{-2\delta_0})$.
Use group empirical $L^{16}$ norms. Factor out $d_J$, the product
of norms of the two local factors $x_c,x_d$ for a pair,
$x_c,s_c$ for a single, writing $k_1(s)=s k_2(s)$ with $k_2$
continuous. Also extract $\min(1,\max_{i\in J}|s_{iJ}|^l)$ into $d_J$.
By the cancellations, after dividing by this factor on the
attained interval, each smooth function has supremum and total
variation $O_l(D)$, extending by constants. Allow all such
bounded variation functions in the check. Zero factors give
zero contribution. Replace each local factor by an arbitrary element
of its slot's unit ball and allow any projected parameter
in the smooth factor. In a supremum over functions use
the extreme constant and single-step functions with the stated
bounds, with thresholds on either side of a tie. Each slot space has dimension at most
$4\mathcal D^{100000L}$. Its pointwise unit ball envelope $A_j$ has
$L^{16}$ norm at most its dimension, by expanding in a basis
of maximum determinant in the ball (each coordinate is at most
one). At $P_{cd}=0$ also $k_1'(0)=0$.
In the remaining linear factor replace $v$ by an
independent $Z'=Z+N(0,I)$. Write $r_i=r_{cd}$ or $y_c$ there.
Zero all terms on direct rows. Flag on any of four fresh copies
shared over groups if for any resulting function $f$,
\[
 |\langle\omega\bar R f\rangle_J|>2\alpha H_J,\quad
 H_J^2=1+\langle (1+\omega^2)(1+A_1^2)(1+A_2^2)
                    (1+(r^\top Z')^2)\rangle_J .
\]
We have $\sum_J\pi_J d_J(\EE H_J^2)^{1/2}\lesssim U^2/\sqrt M$.
Indeed the extra factors have weighted sum at most
$C\mathcal D^{101200L}V^2/M+O(U M^{-l\delta_0})$
by comparing $s_J$ with its value at $v_c$ and using
$\sum p_J P_J$. With $b_J=\langle\rho^{1000}\ind_{\rho>2D^2}\rangle_J$,
H\"older bounds $d_J$ and $(\EE H_J^2)^{1/2}$ respectively by
$C U^{1/4}(1+b_J^{2/1000})$ and $C U^{1/4}(1+b_J^{1/1000})$.
Use the extra factor sum for $b_J\le1$ and \eqref{eq:tail13} otherwise.

For the true local parameters the group average with $\tau$
is affine in $Z'$, say $b+a^\top Z'$, with mean $t$.
Set $s=\alpha(\EE H_J^2)^{1/2}$. The replacement by $\bar R$
has mean squared error $O(s^2)$ since
$D^2/(N\pi_J U^{30})\lesssim\alpha^2$.
If $r=|t|/s>1$, except with probability $O(1/r)$ all
thresholds and errors are at most $C|t|/\sqrt r$.
Each affine value is this small with probability
$O(r^{-1/3})$ by Chebyshev when $\|a\|\le|t|r^{-1/6}$
and the normal density bound otherwise. Multiply these last
probabilities before conditioning on errors. The expected missed
absolute mean is $O(s)$, proving \eqref{eq:flags12} by summation.

Here are details for false flags. For arbitrary weights $w_i$
and independent signs, the expected squared supremum of
$\sum_i\epsilon_i w_i\omega_i f_i$ within a group is bounded by
$U^3$ times the sum of $w_i^2$ weighted by the integrand of $H_J^2$.
Indeed expand both slots as above. Each smooth function
$k_1,k_1',k_2$ has total variation and supremum $O(D)$ by Taylor
and the inverse powers outside $[-1,1]$. Thus it suffices to
handle affine halfspaces in dimension $l_0\le4\mathcal D^{100000L}+1$.
Under normalized squared weights their $L^2$ log packing numbers
are $O(l_0\log(Cl_0/t))$ at radius $t<1$. For $a$ separated sets
$O(t^{-2}\log(2a))$ sampled points distinguish all pairs with
positive probability, while $n$ points give at most $(n+1)^{l_0+1}$
patterns. Chain the sign bound on dyadic nets and sum over basis pairs.

For centered deep noise the same bound by symmetrization costs
$U^3/(N\pi_J U^{30})$ in squared normalized averages.
Bounded differences for the supremum give tail $\le e^{-U^{10}}$
at $\alpha$. At a null condition only on raw first readings and
independent preparations. Put $m_i^0=\EE[\tau_i\mid Y_{1i}]$.
The sum weighted by $\pi_J$ of squared suprema divided by $H_J^2$
for the $m^0$ averages is $O_{\Pr}(U^{40005}\sigma)$ by Cauchy.
For $\tau-m^0$ apply the sign bound without dividing by $H_J^2$.
Using the minimum group mass, membership, integrating over $Z'$,
then applying H\"older to both envelopes, \eqref{eq:tail13} and
\eqref{eq:fit10}, gives $O(M\sigma^2 U^{-300})$.
Indeed the product of squared envelopes and $1+\rho^2$ has list
$L^2$ norm at most $U^3$ after summing memberships. Use $|\tau|\le1$
before conditioning on any deep checks. Divide by $\alpha^2$ and
apply Markov. Reject if selected flags $\mathcal I$ exceed mass $U^{-150}$.

\textbf{Calibration and second moments.}
Estimate each $F_J(v)$ without bias by using independent pilots
for its linear factors and the Fourier rule for $k_1,k_1'$.
Indeed $k_1(s)=\int_0^1(1-t) h_1''(ts)\,dt$.
Use fresh independent copies by slot even for $c=d$,
shared across groups and rows.
Take derivatives in the Gaussian convolution before substitution of
the pilot product. Use the same main pilot for both
$\widehat h_1(z),\widehat h_1(b)$. Write $H=h_1(z^\top v)+h_1(u)$,
zero on direct rows, and use hats for these random estimates.

Write $\Phi_v(G)$ for the direct sum
of positive-degree derivative tensors of $G$ at the common mean $v$,
using distinct variables for independent pilots. Divide partial
derivatives by the square roots of the corresponding factorials
and multiply degree $l$ by $C_*^{l/2}$. Thus for one $h_1$ the
entries are $C_*^{l/2} h_1^{(l)}(x^\top v)x^{\otimes l}/\sqrt{l!}$.
By \eqref{eq:kernel11}, its differentiated and integrated
versions, and independence, the variance of any linear
combination of estimates is bounded by the squared norm of the
same combination of tensors. This uses the ordinary covariance
bound on a linear slot. Truncation at a sufficiently large
multiple of $\log M$ costs $O(M^{-10})$ in norm, by geometric
decay. We analyze the complete series.

\textbf{Vector calibration.}
At the true $v$ we require, with arbitrarily high fixed probability,
\begin{equation}\label{eq:tests12}
 \begin{aligned}
 \sum_J\pi_J|\langle\omega\tau F_J(v)\rangle_J|^2
                      &\lesssim M\sigma^2 U^{-60},\\
 \|\langle\omega\tau\Phi_v(H)\rangle\|+
 \|p^{-1}\langle\omega\tau\sum_{J\in\mathcal I}\Phi_v(F_J)\rangle\|
                      &\lesssim\sigma .
 \end{aligned}
\end{equation}
Take fresh $R_i$ on the list. With $u^0$ fitted jointly below,
test means against $R-u^0$ on both meshes and for all sets
of flags within the mass limit, using row
vectors
\[
 (\pi_J^{-1/2}\ind_J\omega F_J)_J,\quad
 \omega(\Phi_v(H)-\Phi_0(H)),\quad
 p^{-1}\omega\sum_{J\in\mathcal I}\Phi_v(F_J)
\]
at norm thresholds $\sqrt M\sigma U^{-30},\sigma,\sigma$.
Apply also the second test to the ordinary derivative tensors
of orders one through $l$ of $L$, subtracting their values at
zero. Reject on infeasibility. For each value at zero
use the inner product of means against two fresh residuals at
threshold $\sigma^2$, independently given inputs.

We detail the vector estimates also used below. For centered
independent bounded multipliers, given the rows, the norm of
an average with coefficient vectors $a_i$ is bounded by
$C\sigma(\sqrt{\operatorname{tr}S}+\sqrt{x\|S\|_{\op}})$ except
with probability $e^{-x}$, $S=\langle a_i a_i^\top\rangle$.
Integrate the scalar exponential bound against a standard
normal on their span, obtaining a squared norm moment generating
function bounded by $\det(I-C'tS)^{-1/2}$ at
$C't\|S\|_{\op}=1/2$ in units $\sigma^2$.

For a link of maximum projection change $t\le1$, apply this
to the changes of the coefficients. The first two rows have
bounds for trace and operator norm respectively $C U^5\min(t^2,M^{-2\delta_0}),\qquad C U^5 M^{-1+10/P_*}t^2,$ both multiplied by $M$ for the first row. The same bounds
apply to their values at $t=1$. Indeed derivatives have envelopes
$\mathcal D^{10000}(1+\rho)^4$ including multiplicities, by geometric
decay and the finite linear factors. The trace uses vanishing
at zero, $[\rho^2]\lesssim \mathcal D^{1200}\mathcal R^2/M$, $\mathcal R=M^{1/2-\delta_0}$ and \eqref{eq:tail13}.
For a tensor contract against one vector slot and bound all
others by norms. The summed second moments of $a_c,z,b,P_Jb,r_J,y_c$
are bounded by $C\mathcal D^{4000}I/M$ by the frame bounds and membership.
H\"older with \eqref{eq:tail13} to include $(1+\rho)^8$ loses
at most $O(D^{30}M^{8/P_*})$. For group averages the reciprocal
minimum mass gives the same loss on including this weight.
Projection covers at scale $t$ have log size
$O((1+\mathcal R^2/t^2)\log M)$: starting from zero add or subtract a
listed direction times $ct$ at an error above $t$, decreasing
squared distance by at least $ct^2$. Use mesh representatives.
Chain dyadically to $M^{-10}$, taking $x$ a large multiple of
adjacent log sizes plus $\log M$. In units $\sigma$ this costs
$O(U^4 M^{-\delta_0/2}\log^2 M)$ with an extra $\sqrt M$ on row one.
The final distance is negligible by the same derivative bounds.

At a null set $u^0=m^0$ and condition only on first readings
and independent preparations. All derivatives up to fixed order obey the same bounds by
Gaussian differentiation, decreasing $s_0$ if needed.
On the last row take the union
over all possible flagged sets, of log number
$O(MU^{-148}\log U)$ by the minimum mass and binomial bound.
At zero trace and operator bounds $CU^{85}U^{-150},CU^{85}/M$
suffice. For increments avoid the union as follows.
For tensors with a differentiated local slot in a space $S_J$
(one of $Q_c,Q_d,P_J$), keep group averages in direct sum as
in row one. Restoring any subset costs squared factor $U^2/M$
by $\sum\pi_J S_J\lesssim_+ U^2 I/M$ on that index.
Otherwise replace the undifferentiated $x_c$ by the projection
on a separate vector $\ind_{J\in\mathcal I} Q_cv$ per label.
Their squared norms sum to $\lesssim U^3\mathcal R^2$ by minimum mass
and the frame bound. Apply the second chain on this enlarged
ball with actual representatives. These polynomial savings
absorb the additional $U$ powers and $p^{-1}$.

At the true vector condition instead on inputs, first readings
and flags. Independent fresh residual errors satisfy the same
initial trace bounds without a union. At zero the last separate
inner product, for tensor mean $b$ against $\tau$, has conditional
variance $O(U^{10}(\sigma^2\|b\|^2+\sigma^4)/M)$ by the slice
bound. At a null $\|b\|=o_{\Pr}(\sigma)$ by the operator bound
on $m^0$, and independence about it with \eqref{eq:fit10}.
The fitted list satisfies
$\langle(u^0)^2(1+\rho^8)\rangle\lesssim\sigma U^{40003}$
at the truth by the check below. Thus the deterministic $u^0$
terms, also for the full remainder tensor below, cost at most
$CU^{20100}\sqrt{\sigma/M}$ by Cauchy and slicing, times
$\sqrt M$ for the first row only. This proves \eqref{eq:tests12}
by \eqref{eq:gaps10} and the nearest mesh point.

\textbf{Fitting the scalar remainder.}
Write $L_m=\sum_{a=z,cd}m_aL_a$. As for $F_J$, share four
independent pilots across pairs for $x_c,x_d$, the remaining
linear factor and the smooth function. Set $m_a=0$ on direct
rows and $m_{cd}=0$ off $c\cap d$. Require also
$\langle(u^0)^2\rangle\le\sigma U^{40000}$ and
$\sum_a\langle m_a^2\rangle\le U^2$. Impose the first bound below
on the small mesh and the second on both meshes.
\[
 |\langle\omega(RL-L_m)\rangle|\le\sigma/D,
 \qquad
 \left\|\sum_a\langle\omega(m_a-u^0)\Phi_v(L_a)\rangle\right\|
 \le\sigma .
\]
For null feasibility take $u^0=m^0$. Given first readings
and independent preparations only, $\xi=R-m^0$ has independent
centered bounded entries.

Use $[1]\lesssim1$. For fixed $\gamma>0$ in dimension $\le D^{\gamma}M$ take at most
$D^{\gamma}$ linear slots per row, of bounded norm with summed second
moment $\lesssim_+ D^{\gamma} I/M$. Let $t_i$ be the largest slot change.
Suppose $H,E$ vanish at zero, $|H|\le E$ and
$|\Delta H_i|\lesssim(1\wedge t_i)(E_i+E_i')$ at the two endpoints.
On $\|w\|\le b$, $[E^2]\le s^2$, $[E^4]\le T_1^4$, except with
probability $Ce^{-x}$,
\begin{equation}\label{eq:cover13}
 \sup_w |N^{-1/2}\sum_i\xi_i\omega_i H_i(w)|
 \lesssim sb\{\log^{3/2}(eD(1+\sqrt M/b)(1+T_1/s))+\sqrt x\}.
\end{equation}
This covers Gaussian multipliers. For $e^J$ points
separated by $ts$ in weighted quadratic mean, $t\le1$, sample
$C(1+J)(1+T_1/s)^4t^{-4}=n$ rows by bracket weights. With positive
probability all squared distances retain at least half their values
by the lower tail from $e^{-y}\le1-y+y^2/2$ for $y\ge0$, and half
the points have sample envelope norm $O(s)$ by Markov. Greedy updates
to slot accuracy $c't$ on this sample give distinct endpoints for
these points since each update by a signed slot times $c''t$ reduces
squared parameter error by $\gtrsim t^2$. Count unordered sums of
$m=O(b^2/t^2)$ such steps, padding with zeros. Thus
$J\lesssim1+m\log(e+2nD^{\gamma}/m)$, hence
$J\lesssim b^2t^{-2}\log(eD(1+T_1/s)/t)$ for $t\lesssim b$.
Below $t=\min(1,D^{-2\gamma-2}b/\sqrt M)$ apply Euclidean volume using
$[|\Delta H|^2]\lesssim D^{\gamma}T_1^2\|\Delta w\|/\sqrt M$ by Cauchy.
Summing dyadic sub-Gaussian links from $1\wedge b$, adding
$x+2l$ to the adjacent log sizes at level $l$, gives \eqref{eq:cover13}.

Set $B_0=\sqrt M U^{-100}$. For any small mesh law $\pi$ put $C_\pi=\EE_\pi vv^\top$. Signs are absorbed by
oddness. For pairs take $m_{cd}=m^0+(d_c\vee d_d)\xi$, allowing
convex mixtures of masks with $d_c\in\{0,1\}$, $\sum d_c\le \mathcal D^{403}B_0\sqrt M$.
Against $\pi$ choose $d_c=\ind_{\{\operatorname{tr}(Q_c C_\pi)>1/B_0\}}$,
allowed since $\sum Q_c\lesssim_+\mathcal D^{400}I$. Replace each local
$x_c$ parameter by $(1-d_c)Q_cv$, leaving $u,s_J$ unchanged.
Use two copies of $\bigoplus_c\ran Q_c$ for the two positions. These
extended parameters have squared norm $\lesssim \mathcal D^{401}\sqrt M$
and satisfy the slot conditions above by $p_c\lesssim \mathcal D^{200}/M$.
For $z$ let $Q$ draw 24 independent
$Y_j\sim N(0,U^{-20}I+B_0 C_\pi)$, with prior $Q_0$ omitting
the second term. Put $g_i=\exp(-\sum_j(z_i^\top Y_j)^2)$.
\[
 {\rm KL}(Q,Q_0)\lesssim MU^{-79},\quad
 [\EE_Q(1-g)^2]\lesssim U^{-20},\quad
 \EE_Q g_i^2\le (1+B_0\EE_\pi(z_i^\top v)^2)^{-12}.
\]
Use $m_z=m^0+(1-\EE_Q g)\xi+m'$ allowing convex mixtures and
$\|m'\|_2\le\sqrt M U^{-5}$ (Euclidean list norm).
By finite-dimensional minimax it suffices simultaneously for each
$\pi$ to bound $|\sum_i\xi_i(\EE_Q g_i)f_i|$ by
$D^{-2}+\sqrt M U^{-5}\|f\|_2$, where
$f_i=\omega_i\EE_\pi L_{iz}/\sqrt N$. For pairs use the masked
pair sum instead, $g=1$ and no norm allowance. Our tensor bounds hold uniformly over these families.

Split each summand into shells $L_h$ by differencing products
of smooth even slot cutoffs at radii $8D^2 2^h$, $h\ge0$, equal to
one inside and zero beyond twice the radius, starting from zero.
For pairs multiply the two local blocks of each masked jump from $\pi$
by independent fair signs and all other slots by their product.
This preserves each summand and makes every slot symmetric.
Let $W_r$ be a centered compound Poisson sum
(intensity $r$, ordinary mesh jumps for $z$), and $W_r'$ a copy.
For a summand in its slots put $G(a,b)=L_h(a+b)-L_h(a)-L_h(b)-DL_h(a)\psi_*(b)-DL_h(b)\psi_*(a),$ where $\psi_*$ acts on slots by sine for pairs and identity for $z$.
Both compensation terms have mean zero on independent copies.
With $k=B_0U^{-1}2^{-100h}$, telescoping $\EE L_h(W_r)/r$ gives $\EE_\pi L_h=k^{-1}\EE L_h(W_k) -\sum_{l\ge1}(2r)^{-1}\EE G(W_r,W_r'),\qquad r=k2^{-l},$ since derivatives through order two vanish at zero.

For \eqref{eq:cover13} put
$\lambda_0(t)=t^2/(1+t^2)$ and $K_h=\mathcal D^{100000}2^{10h}$.
For $L_0$ use squared envelope $CD^2\lambda_0^2$ for $z$.
For pairs use $C\mathcal D^{1400}$ times the sum, including interchanges, of
$\lambda_0(x_c)$ times $\lambda_0(u-s_{cd})\quad\text{or}\quad \lambda_0(x_d)+\lambda_0(u-s_c)+\lambda_0(s_d)$ for close or distant pairs. If both local slots at both ends
are at most four times the link length, extract that length from
the values. Otherwise the largest stays comparable along the link.
For $|x_c|$ largest, the close smooth remainder and its first
partials cost $O(D^6(1\wedge|u-s_{cd}|))$ on the cutoff by Taylor.
The distant difference costs $O(D(1\wedge(|u-s_c|+|s_d|)))$,
and its differentiated terms retain both local factors. For $h>0$ use
$K_h^2\sum_{x,y}\lambda_0(x)\eta_h(y)$ over summands, local slots
$x$ and all slots $y$ ($z$ counts as local), with smooth
$\eta_h$ zero up to $D^2 2^h$ and one above twice this in magnitude.
An active cutoff difference forces such a large slot at both ends
of a unit link, and a first derivative retains a local factor.
The single-jump mean of these squared envelopes in brackets is
$\lesssim M^{-1/2}D^{-66}2^{-800h}$ by the projection and tail
restrictions, with $\mathcal D^{-30000}$ replacing $D^{-66}$ for pairs.

For any product $p(X)q(Y)$ above, with jump $(a,b)$ of second
moments $S_x,S_y$, its expectation on $W_r$ differs from
$r\EE p(a)q(b)$ by $O(r^2S_x S_y)$. Indeed differentiating in
intensity at $t$ adds one jump with linear compensation. Single
factor increments after compensation cost $O(tS_x S_y)$ including
the other factor. In the cross increment write
$p(X+a)-p(X)=p(a)+e$, with $|e|\lesssim |aX|$ and
$|\EE_X e|\lesssim tS_x$ by centering and bounded second derivatives.
This gives the same error after averaging both factors.

Shell derivatives through order three cost $CK_h$.
For $G$ sum envelopes
$CK_h(\|a_x\|\|b\|+\|a\|\|b_x\|)$, subscripts denoting local slots,
capping each at $CK_h$ for pairs. Indeed $G,DG$ vanish with all
local slots zero and their $a$ derivatives are $O(K_h\|b\|)$
by $D^2L_h(0)=0$, and conversely. Integrate from zero local slots.
For links decrease each coordinate
first to the smaller absolute endpoint of like sign or zero on
a sign change, then move to the other endpoint.
Multiply all envelopes by $g$. Each retained local second moment
is at most $1/B_0$ for pairs, and $\EE_Qg^2 S_x\lesssim1/B_0$
for $z$. All slot second moments sum in brackets to
$O(\mathcal D^{4000}/\sqrt M)$. Thus by independence and the product estimate,
with $\EE$ including $Q$, the bounds $s_*^2$ for $\EE[E^2]$
are, respectively, for $gL_h(W_k)$ and $gG(W_r,W_r')$,
\[
 C\frac{k}{\sqrt M}\left(D^{-66}2^{-800h}+K_h^2\mathcal D^{20000}k/B_0\right),
 \qquad C\frac{r}{\sqrt M}K_h^2\mathcal D^{20000}r/B_0 ,
\]
again using $\mathcal D^{-30000}$ for pairs. Also
$\EE[E^4]\lesssim \mathcal D^{500000}2^{50h}$. Only $z$ cross terms need
checking. Writing $a=z_i^\top v$, the fourth moment of the projected sum is
$r\EE_\pi a^4+3r^2 S_x^2$. Use
$(\EE_\pi a^4)^2\le S_x\EE_\pi a^6$, the mask moment and
$[\EE_\pi a^6]\lesssim D^{12}/\sqrt M$.

Fix $g$. In \eqref{eq:cover13} round $b,s,T_1$ up from
$b_\circ=\mathcal D^{202}\sqrt{r\sqrt M},s_*,1$ by nonnegative dyadic indices
(use $l=0,r=k$ for the initial term, and $D$ instead of $\mathcal D^{202}$ for
$z$). Add three times their sum plus $3(h+l+1)$ to $x$.
One union covers all parameters. Denote the resulting right side
at $x=1$ by $A$ (smallest admissible indices). Then
$\EE A\lesssim s_*b_\circ(1+h+l+\log D)^2$.
Indeed apply Cauchy first to $s$. Under weighting by $(b/b_\circ)^2$
the mass is bounded and index tails at $j$ are
$\lesssim (1+1/r)^{1/2}\mathcal D^{250000}2^{25h-j}$
by Cauchy, the envelope moments and
$\EE(b/b_\circ)^4\lesssim1+1/r$ by Poisson fourth moments.
This proves the stated logarithmic cost even for $r<1$.

Sum the Poisson expectations of $A$ with absolute telescoping
coefficients over shells and levels, calling the result $A_\pi(g)$.
Then $\EE_Q A_\pi(g)\lesssim D^{-30}$ by geometric summation,
since each cross term gains $\sqrt{r/B_0}$.
The chain gives the pair bound at
$x=\log D$. For fixed $g$ it gives, for standard Gaussian $G_0$,
$|G_0^\top(gf)|\le C A_\pi(g)$ simultaneously with probability
at least half. The supremum over $\pi$ of the positive excess
divided by $\|gf\|_2$ (zero for zero denominator) is 1-Lipschitz,
so has bounded exponential square moment at a small constant by
Gaussian concentration. The same holds for $\xi$ with enlarged
$C$ by convex domination by a scaled Gaussian, interpolating first
at $\pm2$ then conditioning on Gaussian signs. One may use rational
mixtures and extend the final inequality by continuity.
Integrate that exponential over $Q_0$ and apply Markov. With high
probability the $Q$-mean squared normalized excess is at most
$C'({\rm KL}(Q,Q_0)+\log D)$ for all $Q$, by Jensen with the
density ratio. Since $\|gf\|_2\le\|f\|_2$, this proves the required
$z$ bound.

For the tensor rule $m'$ costs $O(\sigma U^{-4})$ by the slice
bound. For fixed $g$ apply the vector chain to $(1-g)\omega\Phi_v(L_z)$.
Trace and operator bounds in $\sigma^2$ units are
$U^2t^2[(1-g)^2]$ and $U^2t^2/M$, including the initial scale.
Thus the norm divided by $\sigma$ is at most $CU\{[(1-g)^2]^{1/2}+\mathcal R M^{-1/2}\log^{3/2}M+\sqrt{x/M}\}$ except with probability $Ce^{-x}$. The same exponential integration
under $Q_0$ replaces $x$ after averaging by
$C'({\rm KL}+\log D)$, giving $o(1)$.
For pairs at zero the masked mass is $\lesssim \mathcal D^{604}B_0/\sqrt M$
and log mask count $O(\mathcal D^{404}B_0\sqrt M\log U)$ by the binomial
bound. Multiply mass by $U^2$ for trace and use operator $U^2/M$.
For differences from zero use $d_c\vee d_d=d_c+d_d-d_c d_d$.
Absorb a mask on an undifferentiated slot into $d_c Q_cv$.
For masked differentiated slots retain their labels in direct sum,
removing the masks. Restoring them costs in squared norm at most
$(1+\|\sum Q_c\|_{\op})^2$ by Cauchy on those tensor slots.
The extended chain applies since
trace and operator are bounded by
$U^2\min(t^2,M^{-2\delta_0})$ and $U^2 M^{-1+10/P_*}t^2$ by slicing with H\"older on $(1+\rho)^8$ in each block.
This costs $o(\sigma)$ including restoration and covers convex mixtures.

Freeze the feasible set. Use the reference fit. Take four independent pairs of
batches of $N$ records with independent fair exchanges within
matched pairs. Write $X_{jk},X'_{jk}$ for the two sides,
$Z_j=N^{-1/2}\sum_k X_{jk}$ and similarly $Z'_j$. Minimize
$\langle (u^0)^2\prod_j A_{ij}\rangle$ with minimum norm tie breaking,
where over listed nondirect directions $A_{ij}=1+\sum_a\{(a^\top Z_j)^2+N^{-1}\sum_k(a^\top X_{jk})^2\}.$ Average all fitted lists over exchanges, preserving feasibility.
At a null, restricted to earlier good events, comparison with $m^0$
bounds expected minimum by $\sigma U^{40001}$ by second moments
and the median miss bound integrated against $(m_i^0)^2$, dropping the
good event indicator after comparison.
The same order bounds
$\EE\langle (u^0)^2(1+\rho(v)^8)\rangle$ after averaging.
Indeed multiply the optimizer coordinate by four copies of the
largest projection, expanding each as
$a^\top(Z_j+(Z'_j-Z_j)+(v-Z'_j))$. Before squaring the exchange
average, use Jensen over exchanges outside the middle factors
and Cauchy on those factors. Their joint exchange
second moment is bounded by the product of twice the empirical
directional mean squares summed over both sides by independent signs.
This bound is exchange invariant. The unused sides are independent
of the optimizer and cost bounded second moments also for the last factors. The remaining weight is bounded by $C\prod_j A_{ij}$.
Test the averaged list by the same criterion on fresh batches
at threshold $\sigma U^{40003}$.
The null passes by Markov. For $\rho_i(v)>D^2$ each fresh
maximizing projection misses half its magnitude with probability $O(D^{-4})$
by Chebyshev. Markov weighted by $(u_i^0)^2\rho_i(v)^8$ thus bounds
the missed fraction by one half with high probability. Hence passing
implies $\langle(u^0)^2(1+\rho(v)^8)\rangle\lesssim \sigma U^{40003}$
with high probability, using the ball on smaller rows. This uses $v=v_r$ and thus
also applies up to constants to points close in projection.

\textbf{Combining the runs.}
For each nonempty subset $S$ of $l$ new independent fits use
their average clipped residual, so $v_S=|S|^{-1}\sum_{i\in S}v_i$.
Checking and decision pilots are independent given fits. Choose
scalar lists once before these fits, conditioning on common,
validation and reference data. Test all allowed flag sets.

For $B(v)=\langle\omega(\tau L(v)-L_m(v))\rangle$ we have
$|B(w')|+\sum_{q=1}^l\|B^{(q)}(w')\|_{\rm HS}=O_{\Pr}(\sigma)$
jointly with feasibility at any fixed finite collection of $w'=v_c+\textstyle\sum_{i\in I}a_i Y_i,\qquad a_i\in\{0,1/l,\ldots,1\}.$ Indeed these points satisfy the small ball restrictions with
slack by location and comparison to the reference. The scalar
rule transfers at each point since the fixed-vector sampling
error against $L$ has variance $o(\sigma^2)$ by the envelopes
above. For derivatives use the checks against $\tau$ and
the tensor controls for $L_m$. Identifying the fixed number
of pilot variables costs only a fixed factor through order $l$. The points
are independent of the fresh calibration responses given inputs,
first readings, fits and preceding preparations. All statements
use intersections with the respective good events.

Combine the subset statistics with equal weights within each
size $s$ and total weights $b_s$ satisfying $\sum b_s=1$,
$\sum b_s s^{-q}=0$ for $1\le q<l$. Expand $B(v_S)$ at $v_c$
through order $l$. The remainder is $o(\sigma)$ by the
$M^{-2\delta_0}$ projection errors, bounded fixed-order derivatives
of the smooth factors, \eqref{eq:tail13} and the list norm bounds.
A degree-$q$ monomial involving $r$ distinct fit labels has
weight proportional to $\sum_s b_s(s)_r s^{-q}$ with falling
factorials. Thus only distinct-label terms survive.
After contracting the derivative against any $Y$ slots of
such a term, the remaining tensor has norm $O_{\Pr}(\sigma)$.
For $q'$ free slots expand $B^{(q')}$ through degree $l$ in the
grid variables. Derivatives through $2l+1$ obey the same slot
bounds, so the tensor remainder gains $M^{-2\delta_0(l+1)}$
up to fixed powers of $U$, hence is $o(\sigma)$. Interpolation
on $l+1$ nodes per variable recovers the mixed coefficient.
This tensor depends only on the $Y$ labels used and the common
preparations, independently of all remaining $X$ slots.
Truncate at the stated bound before contraction, then use their
independent bounded second moments, charging exceptions separately.
This proves $O_{\Pr}(\sigma)$ for the combined bias. The leading
error constants are independent of $A$: the derivative thresholds
are fixed and all terms involving the fixed signal envelope $C_A$
in the error bounds vanish.

\textbf{Decision.}
Use independent jitters and fresh residuals on the validation list. For each nondirect row sum over $x=z,b$ $\omega\bar R\psi(J_x)/s_0,\qquad \omega R\{\widehat h_1(x)-\EE_{G'} f_0(J_x)/s_0\}.$ In the first term buy $\lceil1/q\rceil$ revisits only on a
nonzero score. On direct rows use $\beta_0\omega R B^\top Z$
instead. Add on every row $-\omega\widehat L_m -p^{-1}\omega R\textstyle\sum_{J\in\mathcal I}\widehat F_J .$ Average and add the independent validation mean of
$\beta_0 Z^\top\Psi_h\bar R/\sqrt M$ using high records.
Condition on the list including inputs, all calibration data
and the pilots. With $\mu_h=\EE R^0\Psi_h$ the conditional mean is
\[
 \beta_0 Z^\top\{\langle\omega\tau B\rangle+\mu_h/\sqrt M\}
 +\langle\omega\{\tau\widehat H-\widehat L_m-
       p^{-1}\tau\textstyle\sum_{J\in\mathcal I}\widehat F_J\}\rangle .
\]
This uses $R^0$ throughout validation. Add also a fresh
paired mean of $\beta_0 Z^\top\Psi_t(R_{\rm val}-R^0)/\sqrt M$
using the same feature reading. By the empirical discrepancy
constraint its expected conditional variance is
$O(j\sigma^2(U^{-1500}+\mathcal R^2/M))$ using the second
moment of $Z$.
Thus the linear part equals
$\beta_0\sigma v_S^\top v_{\rm val}/\sqrt M+o_{\Pr}(\sigma)$.
With population means the pilot variance is
$O(j\mathcal R^2\sigma^2/M)$ and substituting the low list
costs mean square $O(j\sigma^2(U^{-1000}+\mathcal R^2/M))$
by independence. The nonlinear part has variance $O(\sigma^2)$
over pilots by \eqref{eq:tests12} and the fitted tensor check.
Integrate out the pilots. Given inputs, first readings, fits
and all potential flags, but neither coins nor fitted lists,
the selection error has variance at most $p^{-1}\max_J\pi_J \sum_J\pi_J|\langle\omega\tau F_J(v)\rangle_J|^2=o(\sigma^2)$ by selection independence on the coin-free event in the first
bound of \eqref{eq:tests12}. The remaining error after combination
is $O_{\Pr}(\sigma)$ by \eqref{eq:flags12} and interpolation.
Mesh errors are negligible by polynomial derivative bounds.

The expected conditional sampling variance is $O(\sigma^2)$.
For the selected correction use the mass bound and
$\EE|\widehat F_J|^2\lesssim U(1+\rho^6)$ from independent
slots, using \eqref{eq:tail13} above $2D^2$. The direct rows
cost at most $Cj\sigma^2$ times their
mass plus $O(j\sigma^2 \mathcal R^2/M)$. For the high record use
$O(j\sigma^2(D^{-10}+\mathcal R^2/M))$. The two screened second records
cost $O(\sigma^2 q^{-2}j(D^{-10}+o(D^{-100})))$ by
\eqref{eq:cheap11} and $[xx^\top]\lesssim_+ I/M$.
The integrated excess of acceptance over $q$, also with weight
$\omega^2$, is $O(\mathcal R/\sqrt M+D^{-5})+o(D^{-100})=o(q^2)$.
Thus the expected screening cost is $O(N)$. The first records
cost in variance at most $C'\sigma^2\{q^{-2}(U^{-800}+q^2)+ j(U^{-800}+\mathcal R^2/M+q)\}=O(\sigma^2)$ by the full second moment of $J_x$ for the linear tail and
$\EE[\bar R^2\mid X]\le\tau_X^2+q$.

Threshold the combined statistic at
$\beta_0\sqrt{N/M}(c_*w/(2C_0\ell))^2$ with alternative
bound $\|\nu_m\|\ge c_*w$. Since the weights sum to one,
the product bounds after \eqref{eq:chspl13} and small $\lambda$
give margin of order at least $A\sigma$. Choose $A$ large then
$M$ large. All extra runs, nodes and subsets number a fixed
constant. Fitting uses $2k\le K$ per input, other readings
cost at most $C_l(U^{30}+1/q+D^{10}+1)\le K$.
Stop without rejection before exceeding a large multiple of $N$ calls. Markov on the good preparations bounds the
added error.
\end{proof}

\section{Tools for the adaptive projection bound}\label{sec:toolsH}
Use disjoint calls unless reuse is specified.
\textbf{Local test.} Take the local parameters of Lemma~\ref{lem:sgd}, $z\lesssim b$, $j=\log(ed)$. Preassignment suffices outside
\begin{equation}\label{eq:jointreg}
 K\ge\sqrt d,\qquad b/\ell\le d^{-1/4},\qquad
 \kappa^2\ge\sqrt{dM},
\end{equation}
as another cost then covers $d^{3/2}$. Inside, $\Lambda_H\asymp j$, $M\le d$ and $\kappa\ge d^{1/4+c}$ for fixed $c>0$, by combining $(dM)^{1/4}\le\kappa$ with $\sqrt d M^{-q}\le\kappa$, $q=s+p/2$, at $M=d^{1/(4q+1)}$.
The ridge score
\begin{equation}\label{eq:w7cancel}
 \sigma=d\,\nu_{\lambda/d}/(\ell\kappa)=\nu_{\lambda/d}/w
\end{equation}
is within $C\sqrt\lambda$ of $\nu_m/w$ by \eqref{eq:lambdabias}. At suitable $m\asymp M$ the latter vanishes at a null and has norm bounded below on local alternatives. Choose $\lambda$ small and threshold the inner product of independent estimates between the squared-norm bounds. With arbitrarily small fixed failure probabilities, it suffices to estimate $\sigma$ up to arbitrarily small norm errors plus errors $e_i$ with arbitrarily small $\|V_i\|_{\rm HS}$, $V_i=\EE e_i e_i^\top$. Indeed
$\EE\langle e_1,e_2\rangle^2=\operatorname{tr}(V_1V_2)$ and
$\EE\langle e_i,v\rangle^2\le\|V_i\|_{\rm HS}\|v\|^2$ for fixed $v$. Conditioning on the other run and using Cauchy--Schwarz controls deviations on scale $1+\|\sigma\|^2$. Zeroing errors off each run's good event only decreases these second moments. Omit equations and screening for an empty upper spectral block.

\textbf{Selecting one scale.}
Use $b=1$ in the interior. In the full class let $N_*$ be the bound in \eqref{eq:jointcost} at $b=\delta$, with $d_f=d_\delta$. As $b$ increases to one, use $x_b=\sqrt{b\delta}$. Gram, search and discounted projection costs decrease, as does residual cost for $a'=1+p/(2s)\ge2$. Otherwise $\kappa_b\le\ell_b/w_b$ and monotonicity give
$(b^2\kappa_b^2/w_b^2)/d_f^{3/2}\le b^2 w_\delta^{3/2}/(\ell_b w_b^{5/2})\le\delta^{\min(a'/4,2-a')}/\ell_b$.
As $\ell_\delta\le(w_b/w_\delta)\ell_b$, $d_f\le\ell_b^2\delta^{-3a'}$ and the bound survives multiplication by $\sqrt{\log(ed_f)}$.

Put $v_0=\ell_\delta\sqrt{N_*}/d_f\ge\delta$. When $v_0\ge1$ keep $x_\delta=\delta$ with residual bound one, changing only the residual cost, still at most $N_*$. This includes $\ell_\delta<L$ since then $d_f=\ell_\delta^2$. Otherwise estimate $z^2$ by the positive part of the minimum paired empirical residual product on the radius-$CL$ ball using $\lceil N_*\rceil$ pairs. Bounded readings give scalar, vector and Hilbert--Schmidt errors $O_{\Pr}(N_*^{-1/2})$ on its coefficients. The uniform error is $O_{\Pr}(L^2/\sqrt{N_*})=o_{\Pr}(v_0^2)$ since $d_f^2/N_*^{3/2}=o(1)$, or $O_{\Pr}(n^{-1/2})$ on fixed balls from $n$ pairs. For estimates at most $2v_0^2$ retain the finest scale with residual bound $O(v_0)$. Else round the square root to $b\asymp z$ in range, using $d_0^2\ge z\delta$ on alternatives by \eqref{eq:width}. Pay for just this test on fresh data.

\textbf{Concentration without an ambient dimension.}
For independent self-adjoint $X_i$ of bounded rank with
$\|X_i\|_{\op}\le R_0$ and
$\|\sum_{i=1}^n\EE X_i^2\|_{\op}\le nv_0$, we use
\begin{equation}\label{eq:jointBern}
 \EE\Big\|\sum_i(X_i-\EE X_i)\Big\|_{\op}
 \lesssim \sqrt{nv_0\log(en)}+R_0\log(en).
\end{equation}
Dilate rectangular matrices. For realizations $A_i$ work on their joint range span of dimension $O(n)$. With independent standard normal $g_i$, $Y=\sum_i g_iA_i$, integration by parts gives
\[
 \EE\operatorname{tr}Y^{2p}
 =\sum_i\sum_{k=0}^{2p-2}
   \EE\operatorname{tr}(A_iY^kA_iY^{2p-2-k})
 \le(2p-1)\|\textstyle\sum_i A_i^2\|_{\op}
                     \EE\operatorname{tr}Y^{2p-2}.
\]
Diagonalize $Y$ and apply weighted arithmetic means to absolute eigenvalue powers. Iterating with $p=\lceil\log(en)\rceil$ gives $\EE\|Y\|_{\op}\lesssim\sqrt{p\|\sum_i A_i^2\|_{\op}}$, also for signs by Jensen conditional on Gaussian signs. Symmetrization thus bounds \eqref{eq:jointBern}'s left side by $C\sqrt{pT_0}$ for $T_0=\EE\|\sum_i X_i^2\|_{\op}$. Applying this to squares with $X_i^4\preceq R_0^2X_i^2$ yields $T_0\le nv_0+C R_0\sqrt{pT_0}$, as required.

\textbf{Direct products at several depths.}
For bounded vector readings $T,Y$ write $t,p$ for their
conditional means. At dyadic depths $h$ from one to $h_*$,
the largest power of two at most $(K\wedge\sqrt{dj})/4$,
let $I_h$ indicate the first check $\|\bar T_h\|>j/\sqrt h$,
assigning all remaining inputs to $h_*$. For
$\pi_h=\Pr(I_h=1\mid X)$ and any fixed $A>0$,
\begin{equation}\label{eq:w7mask}
 \sum_h\pi_h=1,\qquad \pi_h h\|t\|^2\lesssim j^2,\qquad
 \EE I_h\lesssim h\EE\|t\|^2/j^2+d^{-A}\quad(h<h_*).
\end{equation}
Indeed $\EE[\|\bar T_h-t\|\mid X]\lesssim h^{-1/2}$ with sensitivity $O(1/h)$. Bounded differences give error $O(e^{-cj^2})$ below half the current threshold or above twice the preceding one. The same early acceptance bound holds for a single check.

With $c_{h_*}=1$, $c_h=j$ otherwise, sum averages of $I_h\bar T_h\bar Y_h'{}^\top$ on separate batches of $\lceil n/(c_hh)\rceil$ inputs. Checks and two fresh means cost at most $4h\le K$ per input, $O(n)$ total. This unbiased estimate of $\EE tp^\top$ has squared Hilbert--Schmidt risk times $n$ bounded by
$C\sum_h c_h\EE\pi_h\{h\|t\|^2\|p\|^2+\|t\|^2+\|p\|^2+1/h\}$ by multiplying conditional second moments.
If $\|p\|^2\lesssim b^2/\ell^2+q_X$, $q_X\ge0$, $\EE(q_X+\|t\|^2)\le d^{-1/2-c}$ for fixed $c>0$, then $\sum_h c_h\EE I_h=O(1)$, $j h_*\EE\|t\|^2=o(1)$. Thus \eqref{eq:w7mask} gives $O(b^2/\ell^2+1/h_*+j^4d^{-1/2-c})$. After scaling by $d$ the squared risk is $O(1/C_1)$ for $n\gtrsim C_1d^2(b^2/\ell^2\vee1/h_*)$.

\textbf{A signed selection rule.}
Write $\Phi$ for the standard normal distribution function and
$\varphi_{\omega_0}$ for the density with variance $\omega_0>5$.
At the upper $1/k$ quantile $a$ of the latter law,
$k\varphi_{\omega_0}(a)\asymp\sqrt{\log(ek)}$ for $k\ge2$.
Take a smooth bounded $\tau_0$ equal to the identity on $[0,2]$,
valued in $[-1,3]$, with bounded derivatives. Use
\begin{equation}\label{eq:densegate}
 g(s,t)=\Phi\big((s-a)/\sqrt{\omega_0-\tau_0(t)}\big).
\end{equation}
All fixed-order derivatives are uniformly bounded in $a$. Multiply each pilot group independently by $3/2,-3$ with probabilities $8/9,1/9$, sharing the multiplier across columns. Its first three moments are $1,3,0$.

Fix a candidate and sign. For iid scalar increments $U_i$ including sign and any interpolation factor, put $s=\sum_{i=1}^N U_i$, $t=\sum_i U_i^2$, $x=\EE s$, $t_0=\EE t\le2$. If $\EE U_i^3=0$ then
\begin{equation}\label{eq:dense-replace}
 \EE g(s,t)=\Phi((x-a)/\sqrt{\omega_0})
 +O\left(\sum_i\EE U_i^4+N^{-1/2}+x^2/N\right).
\end{equation}
Replace $(U_i,U_i^2)$ successively by a matched normal and constant $\EE U_i^2$. Expand at the other summands through $v^3,z,vz$ with remainder $O(v^4+v^2|z|+z^2)$ at $(v,z)$. The two unmatched terms vanish originally and cost $O(N^{-3/2})$ per replacement, with normal remainder $O(N^{-2})$. The normal sum has variance $t_0-x^2/N$. Restoring $x^2/N$ by independent normal noise costs $O(x^2/N)$ by Taylor. As $\tau_0(t_0)=t_0$, normal integration gives \eqref{eq:dense-replace}. Fair signs cancel the unsigned linear term, giving an odd signed average of slope $\varphi_{\omega_0}(a)$ at zero. Bounded weights independent of the pilot preserve integrated error bounds.

Write $U_i=c(b')X_i^\top b'$ and $L=\EE_{\rm cand}[\xi\,g(s,t)]$, including sign in candidate randomness. Deleting row $i$ without renormalizing gives
$L-L_{-i}=X_i^\top\EE_{\rm cand}[\xi c(b')b'\partial_1g(s_{-i},t_{-i})]+O(\EE_{\rm cand}|\xi|U_i^2)$.
The leading vector is independent of $X_i$. Exposing rows successively, $L_{-i}$ has zero increment at step $i$, so $\Var L\le\sum_i\EE(L-L_{-i})^2$.

\textbf{From rows to a matrix.}
In Section~\ref{sec:free9} the validation vector $U$ has norm $O(j^8)$ and bounded second moment in trace. Rotate by decreasing empirical second moment on $n$ independent inputs. The eigenvalues $\lambda_i'$ have bounded sum and operator error is $O_{\Pr}(j^{16}/\sqrt n)$ by Hilbert--Schmidt control. Condition on preliminary data, lists including inputs and pilots. Put $D=d^\zeta$, $m_v=m\pi=\lceil nk/h_*\rceil$ as in Section~\ref{sec:product}. If unsigned frequencies weighted by $\EE[UU^\top\mid X]$ differ entrywise from $k^{-1}\EE UU^\top$ by $O(D^{-20})$, a centered scaled row $E_i$ as a column satisfies
\begin{equation}\label{eq:r8row}
 \EE[E_i E_i^\top\mid\text{lists, pilots}]
 \preceq C C_1^{-2}\{\operatorname{diag}(\lambda_i')+D^{-10}I\}.
\end{equation}
Indeed the preliminary coin and squared weight give $v/p=C_3$
and $d^4/(D_0^2m_v k h_*)\lesssim d^3/(n^2 j)\lesssim C_1^{-2}$
for the unscaled $I_{\rm none}\bar U'_{h_*}$. Use its conditional second moment and
$k h_*\langle\|t\|^2\rangle+kr D^{-20}+j^{16}/\sqrt n=o(D^{-10})$.
Apply this before capping the cost.

Under symmetry keep the upper triangle and reflect its strict part after adding estimates. Suppose conditionally independent centered summands of the scaled averages have norms $\le C d^{-1/6}$. Columns $m,\ldots,2m-1$ for dyadic $m$ involve only the first $2m$ rows. Truncating the column vector separately in each row, unit bilinear forms have conditional variance $\le C C_1^{-2}(\lambda_m'+D^{-10})$ by \eqref{eq:r8row}. Scalar Bernstein on $1/4$-nets of size $\le9^{2m}$ bounds block norm by
$C_\varepsilon\{C_1^{-1}\sqrt{m(\lambda_m'+D^{-10})}+m d^{-1/6}\}$
except with probability $\varepsilon2^{-m}$. Sum squares using $\sum_{m\ {\rm dyadic}}m\lambda_m'\le2\sum_i\lambda_i'$ and $r D^{-10}+r^2d^{-1/3}=o(1)$. Horizontal concatenation costs at most the root sum of squares, reflection a factor three. For one vector use the trace in \eqref{eq:r8row}. For error matrix $A$ on a fixed list and possibly dependent coefficients $c$, $(Ac)(Ac)^\top\preceq\|c\|^2AA^\top$, so aggregate second moments suffice at the fit.

\section{Projection under the original moment assumptions}\label{sec:free9}
For Proposition~\ref{prop:projection} we split features by empirical
second moments. Two stochastic gradient iterations leave one
product to screen. Three independent pilots locate large projections
by tensor contraction at each stage. We screen the product and combine estimates
using Section~\ref{sec:toolsH}. Preliminary fits use independent data.
\subsection{Reduction and coordinates}
Write $d_f$ for the finest scale. Fix $\zeta>0$ with $10^8\zeta<1/512$ and $\kappa^{-1}\le d^{-1/4-2000000\zeta}$ in \eqref{eq:jointreg}. Estimate the raw second moment $T_F$ on $\lceil d_f^{3/2}/\sqrt{\log(ed_f)}\rceil$ readings at this scale. Among dyadic $a\in[d_f^{-1.005\zeta}/2,d_f^{-\zeta}/2]$ minimize $(1+r(a))a$, where $r(a)$ counts empirical eigenvalues above $a$. There are order $\log(ed_f)$ choices for large $d_f$, and $\sum_a a r(a)\le2\operatorname{tr}\widehat T_F\lesssim1$. The upper block $U$ above this cutoff has dimension $r\lesssim d_f^{1.005\zeta}$. Use preassignment on bounded scales.
The empirical operator error is $O_{\Pr}(d_f^{-3/4}(\log d_f)^{1/4})$ by Hilbert--Schmidt control.
Use preassignment outside \eqref{eq:jointreg}. Also use it when $d<d_f^{1-\zeta}$ since projection then costs $o(d_f^{3/2}/\sqrt{\log(ed_f)})$. Otherwise write $B$ for the lower block, $f=\EE[B\mid X]$, $\Sigma=\EE ff^\top$, $T_B=\EE BB^\top$, $N_X=\operatorname{Cov}(B\mid X)$, $R=\Sigma+\lambda I/d$, $G=dR$, $\lambda>0$ small. The error is $o_{\Pr}(a)$ and $1.005/(1-\zeta)<1.01$, giving with high probability $r\lesssim d^{1.01\zeta}$, $\|T_B\|_{\op}\lesssim d^{-\zeta}$ and
\begin{equation}\label{eq:free9short}
 (1+r)\|T_B\|_{\op}\lesssim 1/\log(ed) .
\end{equation}
Hence $\operatorname{tr}(X^\top J^\top T_B J X)\lesssim 1/\log(ed)$ for contractions $J$ and bounded-operator-norm $X$ with at most $1+r$ columns. Put $j=\log(ed)$, $u=d^{-1/4-1000000\zeta}$, and take
$n=\lceil C_1\{d^2/K\vee d^2 b^2/\ell^2\vee d^2\sqrt M/\kappa^2\vee d^{3/2}/\sqrt j\}\rceil$.
Unless specified, use $n$ independent inputs per batch. Put $g=h(H)/\ell$, $P=\Psi_m/\kappa$, $\omega=\EE[P\mid X]$.

\textbf{Recentering.}
Minimize paired loss for $g$ on a fixed large ball to accuracy $u^2$, obtaining $c=(c_B,c_U)$. Uniform error $O_{\Pr}(n^{-1/2})=o_{\Pr}(u^2)$ by Section~\ref{sec:toolsH} and squared ridge bias $O(1/d)$ by Lemma~\ref{lem:sgd} give $\|P_Zh/\ell-\EE[F^\top c\mid X]\|_2\lesssim u$ with high probability.
For $r_X=\EE[U\mid X]$ minimize $\EE(r_X^\top v-f^\top a)^2+u^2(\|a\|^2+\|v\|^2)$ over $a$, replacing the paired Gram by its empirical positive part. Operator error $o_{\Pr}(u^2)$ gives factor-two equivalence. Write $v^\top H v$ for the empirical minimum, $A_0v$ for its minimizer. Thus $L=uH^{-1/2}$ and $A=A_0L$ are contractions, $T=LU-A^\top B$ is bounded and $t=\EE[T\mid X]$ satisfies $\EE tt^\top\preceq C'u^2I$.

For $y=(\alpha,w)$ put $v_y=Lw-\alpha c_U$, $c_y=\alpha c_B+Aw$, $Y_y=\alpha(g-F^\top c)+T^\top w$, $p_y=\EE[Y_y\mid X]$, $m_y=\EE fp_y$, $C=\EE ft^\top$, $D=\EE f\omega^\top$, $D_U=d C-\lambda A$.
Then $z_y=G^{-1}(d m_y-\lambda c_y)$ minimizes
$d\EE(p_y-f^\top z)^2+\lambda(\|z+c_y\|^2+\|v_y\|^2)$.
Write $F_0(y)=d\EE t p_y+\lambda(A^\top c_y+L v_y)-D_U^\top z_y$, $J(y)=d\EE\omega p_y-dD^\top z_y$. Let $S$ multiply $w$ in $F_0$ and $y_*=(1,w_*)$ solve $F_0(y_*)=0$. For full probe ridge coefficients $(V_*,\gamma)$ of $P$ put $\gamma_0=L^{-1}\gamma$. Elimination gives
\begin{equation}\label{eq:free9id}
 J(y)-\gamma_0^\top F_0(y)=\alpha J(y_*),\qquad
 dD-D_U\gamma_0=G(V_*+A\gamma_0).
\end{equation}
Indeed the coefficients $(z_y+c_y,-v_y)$ give residual $p_y-f^\top z_y$. For full ridge coefficients $(\beta,x)$ one has $Lw_*=c_U-x$, $z_{y_*}+c_B+Aw_*=\beta$. The normal equations give $S=d\EE tt^\top+\lambda(A^\top A+L^2)-D_U^\top G^{-1}D_U$,
$S\gamma_0=d\EE t\omega^\top-D_U^\top G^{-1}dD$ and $D_U=d(\EE fr_X^\top)L-GA$. Thus $J(y_*)$ is \eqref{eq:w7cancel}.

On the argument list $\mathcal E=(y_*,(0,S^{-1/2}e_i)_{i=1}^r)$ stack values as columns. With high probability
\begin{equation}\label{eq:free9coords}
 \begin{gathered}
 \|S^{-1/2}\|_{\op}+\|\gamma_0\|_{\op}+\|w_*\|
       +\|Z\|_{\op}\lesssim1,\qquad Z=(z_y)_{y\in\mathcal E},\\
 \|G^{1/2}Z\|_{\op}^2\lesssim 1+d u^2,\qquad
 (p_y-f^\top z_y)_{y\in\mathcal E}=(e_Z/\ell,0,\ldots,0)+q_X,\\
 \EE\|q_X\|^2\lesssim (1+r)/d,\qquad \|q_X\|\lesssim1 .
 \end{gathered}
\end{equation}
Indeed $w^\top Sw$ is the minimum at $(0,w)$, controlling $\|z_y+Aw\|^2+\|Lw\|^2$ and $d$ times prediction loss. Testing the $H$ criterion at $(Lw,z_y+Aw)$ gives $u^2\|w\|^2\lesssim u^2w^\top Sw$. Similarly compare the full fit to $c$ for $w_*$ using bounded coefficients and $O(u^2)$ squared prediction difference. For $\gamma_0$ use $(\gamma v',-V_*v')$, $\|v'\|=1$, as contraction bounds squared prediction by $O(\kappa^{-2})$. The energy identity and full ridge bias control the remainder. For bounded $y$, $\|p_y-\alpha e_Z/\ell\|_2\lesssim u$, giving the $G^{1/2}Z$ bound. Hence on ordinary coordinates $\sum_i Y_{e_i}^2\lesssim1$, $\sum_i\EE p_{e_i}^2\lesssim d^{-1/2}$ and $\|G^{-1/2}m_{e_i}\|\lesssim u/\sqrt d$ since $\EE f e_Z=0$.

\subsection{Splitting the output of a stochastic gradient}
Use $q=d^\zeta$, $H_0=G^{-1/2}$ and $\mathcal V(E)=n\EE EE^\top$ on $\mathcal E$ conditional on preliminary coordinates, projections and centering, averaging over both iterations. The algorithms use ordinary coordinates. Write $\lesssim_+$ for positive order up to constants.

\textbf{Projections.}
Estimate $\Sigma,T_B$ by symmetrized pairs and raw moments to operator error $\le d^{-2/3}$ with high probability by Hilbert--Schmidt control. Project with $P_s$ onto $\widehat\Sigma$ eigenvalues $\le a_s=d^{-1/2}q^{-100}$, $Q$ onto $P_s\widehat T_B P_s$ eigenvalues $>q^{-40}$. Put $Q_0=I-Q$, $T_0=Q_0T_B Q_0$, $T_+=T_B+QT_BQ$, both moments of bounded trace. Then $\operatorname{rank}Q\lesssim q^{40}$, $\operatorname{tr}(Q\Sigma Q)\lesssim d^{-1/2}q^{-60}$ as $P_sRP_s\preceq2a_sI$. Splitting $Q_0=(P_s-Q)+(I-P_s)$ with raw bound $2q^{-40}$ on the former and $a_s(I-P_s)\preceq\Sigma+2d^{-2/3}I$ gives $T_0\lesssim_+q^{-40}I+a_s^{-1}R$, hence $\|H_0T_0H_0\|_{\op}\lesssim q^{-40}$.

Project with $\Pi$ onto eigenvalues $\le j^{24}/d$ of a new empirical raw moment. Estimate $\Pi G\Pi$ there by independent symmetrized pairs plus ridge. Stop below $\lambda/2$. Take the inverse square root $W_1$ there, zero elsewhere, projecting its output off $\ran(W_1Q)$ and further spaces of total rank $O(d/j^{24})$ below. Denote the result by $W$, $K_0=W^\top W$. With high probability
\begin{equation}\label{eq:free9sub}
 \begin{gathered}
 WQ=0,\quad \Pi T_B\Pi\lesssim_+j^{24} I/d,\quad
 \|W\|_{\op}+\|WG^{1/2}\|_{\op}\lesssim1,\\
 H=G^{1/2}K_0G^{1/2}=I+H_1+H_2,\quad
 \|H_1\|_{\op}\lesssim d^{-1/5},\\
 \|H_2\|_{\op}\lesssim1,\qquad\operatorname{rank}H_2\lesssim d/j^{24}.
 \end{gathered}
\end{equation}
Indeed \eqref{eq:jointBern} relative to $T_B+I/d$, then on $\Pi$ for pairs scaled by $d$ of norm $O(d)$ and second moment norm $O(dj^{24})$, gives errors $O_{\Pr}(j^C d^{-1/4})$. Before exclusions population inversion projects onto $G^{1/2}\ran\Pi$, of codimension $O(d/j^{24})$ by trace. Relative inversion gives $H_1$. Exclusions change $H$ by bounded norm and at most their rank.

\textbf{Sampling.}
Take dyadic $l_k\asymp\sqrt d\,q^{-k}$ for $k=2,4,6$, $h_c\asymp\sqrt d\,q^{-12}$, $l_+=\lfloor\sqrt{d/j}/16\rfloor$. Check $\|Q\bar B_{h_c}\|>q^{-10}$ separately with conditional probability $\pi_c$. As in \eqref{eq:w7mask}, bounded differences give $\EE\pi_c\lesssim q^{20}\operatorname{tr}(Q\Sigma Q)+d^{-12}\lesssim d^{-1/2}q^{-40}$ and $(1-\pi_c)\|Qf\|^2\lesssim q^{-20}$ since missing a mean above twice the threshold has probability at most $d^{-12}$.

Use independent branches with (output projection, half length, conditional mask probability) $(J,m,\pi)$ equal to $(I,h_c,\pi_c)$, $(Q_0,l_k,1-\pi_c)$, $(Q,l_+,1-\pi_c)$. For readings $U$, let $\mathcal L_k(U)$ sum branch averages of $I_{\rm mask}J\bar B_m\bar U_m'{}^\top$ on $\lceil n/m\rceil$ groups each, sampling even under zero masks. A step $L_k(U)$ uses $\lceil l_k/m\rceil$ groups instead, including the single long group with probability $l_k/l_+$ and dividing by this probability. Both estimate $\EE[f\EE(U\mid X)^\top]$ without bias as $\sum\pi J=I$. Expected costs are $O(n),O(l_k)$ and depth $\le h_c+2l_+\le K$. Analyze before stopping at a large multiple of expected cost by Markov.

Scale centered second moments by $n,l_k$ respectively. For $U=A^\top B$ with independent $A$, centering given $A$ then averaging, both are bounded at $P=\EE AA^\top$ by
$\mathcal M_k(P)=\sum\EE\pi J(ff^\top+N_X/m)J\{m f^\top P f+\operatorname{tr}(N_XP)\}$.
Conditional independence gives this bound. For $Y-Z^\top B$ on the list define $A_k$ by replacing braces with $C\{1+m\|q_X\|^2\}$ using \eqref{eq:free9coords} and $m(b/\ell)^2\lesssim1$.

For $0\le a\le d^{-1/2}q^{.02}$, $0\preceq U\preceq q^{-.8}I$, $\operatorname{tr}(RU)\le d^{-1}q^\nu$, $\nu\le5.5$, put $T_k=T_+/l_++T_0/l_k$. With varying $E\succeq0$ of trace $O(d^{-1/2}q^{-.9})$,
\begin{equation}\label{eq:inv11M}
 \begin{aligned}
 A_k&\lesssim_+\Sigma+T_k+E,\\
 \mathcal M_k(a I)&\lesssim_+a(l_k\Sigma+T_+)+E,\\
 \mathcal M_k(U)&\lesssim_+ q^{-.8}(\Sigma+T_k)+B_k(U)+E,\\
 B_k(U)&=l_k\EE ff^\top(f^\top U f)
     \lesssim_+ l_k q^{-.8}\Sigma,\qquad
 \operatorname{tr}B_k(U)\lesssim d^{-1/2}q^{\nu-k}.
 \end{aligned}
\end{equation}
Use $Q_0ff^\top Q_0\preceq2ff^\top+2Qff^\top Q$, $T_0\preceq2T_+$. Bounded weights on $Qff^\top Q$ and early noise $\EE\pi_c N_X/h_c$ have negligible trace. The $m\|q_X\|^2$ weight costs $O((l_k+l_+q^{-20}+1)(1+r)/d)$ in trace. For $aI$ the weight is $O(am)$ with negligible $a l_+\operatorname{tr}(Q\Sigma Q)$. Also $\operatorname{tr}(N_XU)\lesssim q^{-.8}$, while $m f^\top U f$ contributes $C B_k(U)$ plus trace $O((1+l_+q^{-20})\operatorname{tr}(RU))$.

\textbf{Iterations.}
For $k=2,6$ take $\eta_k=q^{.01-k}$, $N_k=\lceil n/l_k\rceil$. Run $2N_k$ fresh steps from zero, averaging before the last $N_k$ updates. First iterate $x^+=x+\eta_2\{L_2(Y-x^\top B)-(\lambda/d)(x+c_{\mathcal E})\}$ with $c_{\mathcal E}$ listing $c_y$. At the returned $\widetilde Z$ take a fresh gradient
$b_g=\mathcal L_4(Y-\widetilde Z^\top B)-(\lambda/d)(\widetilde Z+c_{\mathcal E})=R(Z-\widetilde Z)+E_g$.
Then iterate $x^+=x+\eta_6\{b_g-L_6(x^\top B)-(\lambda/d)x\}$ and return $\widehat Z=\widetilde Z+\bar x$.

With respective targets $X_0=Z,R^{-1}b_g$ write $P_i=\EE(x_i-X_0)(x_i-X_0)^\top$, integrating earlier fits, $D'=I-\eta_k R$, $\mathcal D(P)=D'PD'$. Conditional centering and squaring give
$P_{i+1}\preceq\mathcal D(P_i)+C\eta_k^2\{F_k+\mathcal M_k(P_i)\}/l_k$
where $F_2=A_2$, $F_6=\mathcal M_6(P_0)$.
After $N_k/2$ steps $P_i\preceq aI+U$ as above \eqref{eq:inv11M}, with parameters below. For these $P_i$ the braces are bounded by $C(c\Sigma+B)$, $B\succeq0$, with the last three columns giving bounds.
\[
 \begin{array}{c|cc|ccc}
 k&a\sqrt d&\nu&c&\sqrt d\,\operatorname{tr}B&
   \sqrt d\,\|H_0BH_0\|_{\op}\\ \hline
 2&q^{.02}&2.1&1&q^2&q^{-.9}\\
 6&q^{-.4}&5.5&q^{-.7}&q^{5.2}&q^{-.9}
 \end{array}
\]
For $k=6$ take $a=C d/n,\nu=4.1$ for $P_0$ as verified below. Use \eqref{eq:inv11M}, $\|T_+\|_{\op}\lesssim q^{-1}$ and compressed norms $O(d^{-1/2}q^{-k-.8})$, $O(q^{-40})$ for $B_k(U),T_0$.

For $b'=1+\eta_k\lambda/(2d)$, spectral summation and $B\preceq\|H_0BH_0\|_{\op}G$ give
$\mathcal R(R)\lesssim_+I/\eta_k$, $\|\mathcal R B\|_{\op}\lesssim(d/\eta_k)\|H_0BH_0\|_{\op}$ and $\operatorname{tr}(R\mathcal R B)\lesssim\operatorname{tr} B/\eta_k$ for $\mathcal R=(I-b'\mathcal D)^{-1}$. Thus applying $Cb'\eta_k^2\mathcal R/l_k$ to the braces preserves the envelope with slack since $\eta_k/l_k\asymp q^{.01}/\sqrt d$. Include $d^{-A}\mathcal R(P_0)$ in the slack for large fixed $A$ by polynomial initial trace. Iterate this positive affine map from zero. Expanding in occurrences of $\mathcal M_k$ bounds all partial sums of
$\sum_{i\ge0}\{b'(\mathcal D+C\eta_k^2\mathcal M_k/l_k)\}^i(d^{-A}P_0+Cb'\eta_k^2F_k/l_k)$
by the envelope. The sum through $i$ dominates $P_i$ when $(b')^i\ge d^A$, true after $N_k/2$ steps by $N_k\eta_k/d\gtrsim q^{.01}/\sqrt j$. Earlier norms are polynomial by the same sum, hence so are traces by recursion and $\operatorname{tr}\mathcal M_k(P)\lesssim l_+\|P\|_{\op}$.

For centered increments $\epsilon_i$ before step scaling, sum
$\eta_k R(D')^t=(D')^t-(D')^{t+1}$ to obtain
\begin{equation}\label{eq:noise10unroll}
 \begin{aligned}
 R(\bar x-X_0)&=-N_k^{-1}\sum_{t=N_k}^{2N_k-1}R(D')^tX_0
        +N_k^{-1}\sum_{i<2N_k}J_i\epsilon_i,\\
 J_i&=(D')^{(N_k-1-i)_+}-(D')^{2N_k-1-i}.
 \end{aligned}
\end{equation}
Initial and early terms are exponentially negligible even in trace. By martingale orthogonality $\mathcal V\{R(\bar x-X_0)\}$ is bounded up to constants by averaging the braces conjugated by $J_i$, self-adjoint contractions commuting with $R$. For $k=2$, conjugating by $R^{-1}$ and dividing by $n$ gives $\EE(\widetilde Z-Z)(\widetilde Z-Z)^\top\preceq C(d/n)I+U$ with $\nu=2.1$, since the remainder has norm $O((d^2/n)d^{-1/2}q^{-.9})$ and weighted trace $O((d/n)d^{-1/2}q^2)$. By \eqref{eq:inv11M}, $\mathcal V(E_g)\lesssim_+A_4+\mathcal M_4(\EE(\widetilde Z-Z)(\widetilde Z-Z)^\top)$ meets the first row's last three bounds with $q^4$ replacing $q^2$. Thus $R^{-1}b_g=Z-\widetilde Z+R^{-1}E_g$ meets the stated initial bounds for $k=6$ with polynomial trace.

Put $E_a=R\bar x-b_g$ for the second iteration and
$E_z=R(\widehat Z-Z)=E_g+E_a$. The second row gives
$\operatorname{tr}\mathcal V(E_a)\lesssim q^{-.7}$. Moreover
\begin{equation}\label{eq:free9eps}
 \begin{gathered}
 \mathcal V(E_z)\lesssim_+\Sigma+
 \sqrt{j/d}\,[T_+]+d^{-1/2}q^{5.2}[T_0]+E',\\
 \operatorname{tr}E'\lesssim d^{-1/2}q^{-.4},
 \end{gathered}
\end{equation}
where $E'\succeq0$ and brackets average conjugations by these contractions, including identity. Indeed $k=4,\nu=2.1$ or $k=6,\nu\le5.5$ gives $\operatorname{tr}B_k(U)=O(d^{-1/2}q^{-.5})$. The scalar part is $O(\sqrt{j/d})$. Absence of $A_6$ leaves coefficient $O(q^{-.8})$ on $T_0/l_6$.

\textbf{Moments and coupling.}
The independent preliminary fit $Z_c=J\check Z_a$ in the last subsection satisfies $\|Z_c\|_{\op}+u^{-1}\|R^{1/2}Z_c\|_{\op}\lesssim1$ on $\mathcal E$. Add ridge to the positive part of a fresh symmetrized paired estimate of $\Sigma$, giving $\widehat R$ of error $O_{\Pr}(n^{-1/2})=o_{\Pr}(u^2)$, so $\widehat R+u^2 I$ and $R+u^2 I$ are equivalent. Define
\begin{equation}\label{eq:g11center}
 B_0[y]=\|y\|^2+\|Z_c(y)\|^2+
             u^{-2}\langle Z_c(y),\widehat R Z_c(y)\rangle .
\end{equation}
Set $Y_y^\circ=Y_y-B^\top Z_c(y)$, $m_y^\circ=m_y-\Sigma Z_c(y)$. In the basis $B_0^{-1/2}$, $Y^\circ$ gives a bounded vector $Y^o$ used in bounded list combinations. Its conditional mean is $b_o e_Z/\ell+p'$ with $\|b_o\|\lesssim1$, $\EE\|p'\|^2\lesssim(1+r)u^2$ by $B_0$.

Estimate $C,m^\circ$ via \eqref{eq:w7mask}, summing averages of $I_h\bar B_h\bar U_h'{}^\top$ for $U=T,Y^\circ$ with checks on $T,Y^o$ and final depths $h_*,l_4$, respectively. At $l_4$ reuse both halves of the $Q_0$ groups in $\mathcal L_4$ without mask or projection, replacing $\widetilde Z$ by $Z_c$. Fresh checks give depth $\le h_c+4l_4\le K$. All other batches are fresh.
For $E_C=\widehat C-C$,
$\mathcal V(E_C)\lesssim_+\sum_h c_h\EE\pi_h(ff^\top+N_X/h)(1+h\|t\|^2)\lesssim_+\Sigma+F+T_B/h_*+E_N$,
where $F\lesssim_+j^4\Sigma$, $\operatorname{tr}F\lesssim q^{-20}$, $E_N\lesssim_+j^2T_B$, $\operatorname{tr}E_N\lesssim j^2(r u^2+d^{-12})$. Indeed latent weights except the final constant sum to $O(j^4)$, integrating to $O(j^C(h_*r u^2+d^{-12}))$. Use $\EE\pi_h/h\lesssim r u^2+d^{-12}$ before final depth. For $E_m^\circ=\widehat m^\circ-m^\circ$ replace $h_*,r$ by $l_4,1+r$, allowing also $Cd^{-1/2}T_B$. The bounded mean component lies below half each threshold with bounded terminal latent weight.

Coupling gives $\operatorname{tr}\mathcal V(W(E_z-E_m^\circ))\lesssim1/j$. Indeed $E_g-(\mathcal L_4(Y^\circ)-m^\circ)$ uses identical groups. Scaled traces for $\widetilde Z-Z$ and $Z-Z_c$ cost $O(q^{-.7})$ and $O(l_+(1+r)u^2+1/j)$ by \eqref{eq:inv11M} and \eqref{eq:free9short}. Since $WQ=0$, removing the early branch and $Q_0$ mask costs $O((1+l_4)\EE\pi_c)$. Earlier batches and $Y^o$ checks including discarded final inputs cost $O(j^C(l_4(1+r)u^2+d^{-10}))$ by early weights.

\textbf{Equations.}
Screen $B_s^\circ(y)=d^2 C^\top K_0m_y^\circ$ separately. Use
\begin{equation}\label{eq:free9est}
 \begin{aligned}
 \widehat F(y)&=d\widehat{tp_y}+\lambda(A^\top c_y+L v_y)
 -(d\widehat C-\lambda A)^\top\widehat z_y\\
 &\quad+d^2\widehat C^\top K_0\widehat m_y^\circ-\widehat B_s^\circ(y),\\
 \widehat J(y)&=d\widehat{\omega p_y}-d\widehat D^\top\widehat z_y .
 \end{aligned}
\end{equation}
By \eqref{eq:w7mask}, Section~\ref{sec:toolsH} gives direct squared error $O(1/C_1)$ using $\EE\|t\|^2\lesssim r u^2$ and \eqref{eq:free9coords}. Control $S^{-1/2}(\widehat F-F_0)$ on $\mathcal E$ in norm, allowing also small aggregate second moment in Hilbert--Schmidt norm for $\widehat J-J-\gamma_0^\top(\widehat F-F_0)$.

Linear inverse errors are $\pm dV^\top E_z$ with $V=G^{-1}D_U S^{-1/2}$ or $V_*+A\gamma_0$ by \eqref{eq:free9id}. Both are bounded with $\|V^\top RV\|_{\op}\lesssim u^2+\kappa^{-2}+1/d$. Use \eqref{eq:free9coords} for the first. For the second $f^\top V$ equals fitted probe prediction minus $t^\top\gamma_0$, so contraction and rank give $\|V^\top RV\|_{\rm HS}\lesssim\sqrt M(\kappa^{-2}+1/d)+\sqrt r\,u^2$.
Under this compression $[T_0]$ has bounded trace and norm $O(q^{-40})$ by commutation with $R$ and the order bound. Thus its trace in the first case is $O(rq^{-40})$, its Hilbert--Schmidt norm in the second $O(q^{-20})$. For $[T_+]$ these are $O(1/j)$ and $O(q^{-1/2})$ by \eqref{eq:free9short}, sufficient in \eqref{eq:free9eps} after multiplication by $d^2/n$.

For $d^2 C^\top K_0E_m^\circ$, $\|WC\|_{\rm HS}^2\lesssim r u^2/d$ and $\|W\mathcal V(E_m^\circ)W^\top\|_{\op}\lesssim j^C/d$ give squared error $O(j^C d^2 r u^2/n)=o(1)$. For $d E_C^\top(Z-dK_0m^\circ)$ both arguments have summed squared $R$ norms $O((1+r)u^2)$ by duality and $\EE f e_Z=0$. Raw counterparts are $O(1/j)$, $O(j^{24}(1+r)u^2)$ by \eqref{eq:free9short}, \eqref{eq:free9sub}. Use trace of $E_N$ on $Z$, order on $dK_0m^\circ$, giving vanishing squared error as $nh_*\gtrsim d^2$.

For $X=H_0E_C,H_0E_z,W E_m^\circ$, $\mathcal V(X)$ has bounded trace and is dominated by $CI/d$ plus a positive remainder of Hilbert--Schmidt norm $O(d^{-1/2}q^{-.3})$. Use trace times norm on compressed $F,[T_+],[T_0]$ and $\|WT_BW^\top\|_{\rm HS}\lesssim j^{12}/\sqrt d$ at depth $l_4$. Multiply by $\mathcal V(X)$ and trace to bound its Hilbert--Schmidt norm by $O(1/\sqrt d)$, or $O(d^{-1/2}j^{-12})$ under rank $O(d/j^{24})$ compression.
Up to sign the centered product is
$d^2(H_0E_C)^\top\{(I-H)H_0E_z+HH_0(E_z-E_m^\circ)\}$.
Independent factors satisfy $n^2\EE\|X^\top Y\|_{\rm HS}^2=\operatorname{tr}(\mathcal V(X)\mathcal V(Y))$. The first product is negligible by \eqref{eq:free9sub} and $d^3/n^2=O(j)$. The second right factor has scaled trace $O(1/j)$ by coupling since $HH_0=G^{1/2}W^\top W$, and scaled Hilbert--Schmidt bound $O(d^{-1/2})$ by both compression bounds and $\|WG^{1/2}\|\lesssim1$. Pair with the two left terms for $O(1/(dj)+d^{-1}q^{-.3})=O(1/(dj))$, giving squared error $O(C_1^{-2})$.

Use independent pairs for both probes. Direct and linear probe errors have aggregate second moment norm $O(d^2/(n\kappa^2))$ by bounded list readings and $\|Z\|_{\op}\lesssim1$. For the remaining product $\widehat Z-Z=dG^{-1}E_z$ has second moment norm $O((d^2/n)(d^{-1}+d^{-1/2}q^{-.3}))=o(1)$ by compression. Condition on $\widehat D$, then apply $\EE\|(\widehat D-D)v\|^2\lesssim1/(n\kappa^2)$ for unit $v$. The Hilbert--Schmidt cost is $o(1)\sqrt M d^2/(n\kappa^2)=o(1)/C_1$.

\subsection{Locating large projections}
For the rest of the proof $D=d^\zeta$ replaces the probe cross moment notation. For at most $d^2$ bounded vectors $z_i$, average with unchanged denominator on subsets. Suppose
$\|\langle zz^\top\rangle\|_{\op}\lesssim1/d$ and $\langle\langle(z^\top z')^4\rangle\rangle\lesssim D^{-10000}/d$ over all pairs.
For $\|w\|\le R_*=d^{1/4}D^4$ use $2\lceil D^{200}\rceil$ independent observations with mean $w$ projected onto the span and covariance $\preceq V_0I$, $V_0=CD^{600}$. Given independent preliminary projections accurate to $D^2/4$, we can mark indices $\mathcal I$ with failure probability $O(D^{-11})$ so that
\begin{equation}\label{eq:g11mark}
 \langle\ind_{\mathcal I}\rangle\le D^{-60},\qquad
 \langle\ind_{\mathcal I^c} L^2\ind_{\{|L|>D^{-30}\}}\rangle
 \le d^{-1/2}D^{-15},\qquad L=w^\top z.
\end{equation}
Mark preliminary magnitudes above $D^2/2$, affecting fraction $O(A/D^4)$ and leaving $|L|\le D^3$, where $A=R_*^2/d$. Run $m_0=\lfloor D^{200}/2\rfloor$ stages. At each stage condition on the past, set previously marked vectors to zero and form the tensors
$T_i=d\langle(z_i^\top z)z^{\otimes3}\rangle$.
Use three fresh observations $Y_1,Y_2,Y_3$ shared across indices. Mark $i$ if $\|T_i[Y_1,\ldots,Y_k]\|>a_k=D^{-2000+600k}$ for any $0\le k\le3$, contracting one slot per argument and using Hilbert--Schmidt norms, including absolute value for scalars.

Write $T_{i,k}$ for the contraction against $k$ copies of $w$. Independence and centering give
\begin{equation}\label{eq:g11third}
 \EE\|T_i[Y_1,\ldots,Y_k]-T_{i,k}\|^2
 \le\sum_{l<k}\binom{k}{l}V_0^{k-l}\|T_{i,l}\|^2 .
\end{equation}
Indeed distinct subsets of centered factors are orthogonal in expectation, and each costs at most $V_0$ in squared norm. By the frame bound,
$\langle\|T_{i,k}\|^2\rangle\lesssim d\|\langle L^k z^{\otimes(4-k)}\rangle\|^2$.
At $k=0$ this is $O(D^{-10000})$ by fourth overlap. For $k=1,2$ the kernel $(z^\top z')^{4-k}$ has normalized absolute row sums $O(1/d)$ by boundedness and the frame bound. At $k=3$ the Gram operator has this norm directly. Thus for $1\le k\le3$ the bound is $O(\langle L^{2k}\rangle)=O(D^{6(k-1)}A)$.
Since $a_k^{-2}V_0^{k-l}\lesssim a_l^{-2}D^{-600(k-l)}$ for $l\le k$, the expected newly marked fraction is $O(D^{-6000}+D^{2800}A)$. The total is $O(D^{-5800})$ by the choice of $\zeta$.

Put $u=d\langle L^3z\rangle$, so $T_{i,3}=z_i^\top u$. If $|z_i^\top u|>2a_3$, take the first $k$ with $\|T_{i,k}\|>2a_k$. At $k=0$ marking is certain. Otherwise Chebyshev and \eqref{eq:g11third} give miss probability at most $q=CD^{-600}$ since earlier contractions are $\le2a_l$.
Write $H=\langle L^4\rangle$, $F=\|u\|^2/d$, and let $J=\langle L^2\ind_{\rm newly\ marked}\rangle$ with original denominator. Then
\begin{equation}\label{eq:g11stein}
 H=w^\top u/d,\qquad H^2\le AF,\qquad
 F=\langle L^3 z^\top u\rangle,\qquad
 \langle(z^\top u)^2\rangle\lesssim F.
\end{equation}
In $F$ the newly marked contribution in expectation is at most $CD^6\sqrt{F\EE J}$ by Cauchy--Schwarz and $|L|\le D^3$. Unmarked rows cost $O(a_3D^3 A)$ below $2a_3$ in absolute projection on $u$, and $O(qD^6\sqrt{FA})$ above by the miss bound. Absorbing gives $F\lesssim D^{12}\EE J+D^{-197}A$. The sets are disjoint, so $\sum J\lesssim A$ pathwise. As $H$ decreases, \eqref{eq:g11stein} gives $\EE H_{\rm final}^2\lesssim A^2(D^{12}/m_0+D^{-197})\lesssim A^2D^{-188}$. The second loss in \eqref{eq:g11mark} has expectation $\le D^{60}\EE H_{\rm final}\lesssim d^{-1/2}D^{-26}$. Apply Markov to both losses.

Below $w=\sqrt{dN_p}\EE X$ for pilot groups with $\|X\|\le j^C$, $\|\EE XX^\top\|_{\op}\lesssim1/d$, $N_p\asymp n/j^{256}$. One shared pilot mean scaled by $\sqrt{dN_p}$ gives preliminary accuracy by scalar Bernstein uniformly over the lists. For each of three independent observations per stage use the same scaling on the mean of $N'=\lfloor N_pD^{-205}\rfloor$ fresh groups, projected to the list span. Its covariance norm is $O(N_p/N')=O(D^{205})$. Over $O(D^2)$ rows the stages cost $O(N_pD^{-3})$ groups, hence $O(n)$ calls.

\subsection{Screening a product}\label{sec:product}
Use right readings $Y_i'$ and validation vector $U$ of norms $O(j^8)$, bounded second moments in trace and conditional means $p_i,t$ satisfying $\EE\|t\|^2+d\sum_i\|W\EE fp_i\|^2\lesssim j^{16}(1+r)u^2$. For $k_p=\lceil j^{256}\rceil$, $N_p=\lceil n/k_p\rceil$, form pilot vectors $X_{mi}=\zeta_m W\bar B_{k_p}\sqrt{k_p}\bar Y'_{i,k_p}$ on disjoint calls with the previous multiplier. Take four independent batches per experiment of $N_p$ groups shared across columns and candidates for preliminary projections, $\widehat V_i=N_p^{-1}\sum_a X_{ai}X_{ai}^\top$, gate and correction copy. Use separate groups for each row and observation in the location step. Assume $\sum_i V_i\preceq CI/d$, $V_i=\EE X_{mi}X_{mi}^\top$, $\|w_i\|\le R_*$ for $w_i=\sqrt{dN_p}\EE X_{mi}$. Estimate row $d^2(dN_pk_p)^{-1/2}\EE[(w_i^\top Wf)t^\top]$.

Check $U$ by \eqref{eq:w7mask} to the last dyadic $h_*\le\sqrt d/16$, threshold $j^{10}/\sqrt h$, without terminal assignment. Then $\pi_h h\|t\|^2\lesssim j^{20}$, $\EE\pi_h\lesssim h\EE\|t\|^2/j^{20}+d^{-12}$. Sum averages of $I_h W\bar B_h\bar U'_h{}^\top$ on $\lceil n/(jh)\rceil$ groups per depth. Covariance times $n$ is bounded by $C j\sum_h W\EE[(ff^\top+N_X/h)\pi_h(j^{16}+h\|t\|^2)]W^\top$, of trace $O(j^C h_*(1+r)u^2+d^{-10})$ and norm $O(j^C/d)$ by \eqref{eq:free9sub}. With independent right pairs scaled squared product error is $o(1)$ by the product identity and duality for the left mean.
Put $T_0=d^{1/4}I_{\rm none}\bar U'_{h_*}$ where the indicator requires no positive check, $\tau_X=\EE[T_0\mid X]$. Bounded differences give $\|T_0\|\le Cj^{11}$ except for superpolynomial tails uniformly in $X$. Its conditional second moment is bounded by $\sqrt d\,\{tt^\top+h_*^{-1}\EE[UU^\top\mid X]\}$.

\textbf{Groups of candidates.}
Per row record $b_i=W\bar B_{l_b}$ on a separate list of $m=\lceil dD^{400000}\rceil$ fresh inputs, $l_b=\lfloor\sqrt d D^{-500000}\rfloor$. Since $WT_BW^\top/l_b\lesssim_+ j^{24}I/(d l_b)$, \eqref{eq:jointBern} and Markov give $\|\langle bb^\top\rangle\|_{\op}\lesssim1/d$, $\langle\|\tau_X\|^2\rangle+\sqrt d\langle\|t\|^2\rangle\le D^{-1900000}$ with high probability on all lists. Condition on inputs and records for analysis only, using fresh independent calls given each input.

Start at $z_i=b_i$. When a normalized current vector has absolute inner product above $D^{-5000}$ with fraction $p_c\ge d^{-1}D^{-10000}$ of current vectors, group those indices as $c$. Project by $P_c$ above $D^{-10000}/2$ in their current empirical second moment. Record $a_{ic}=P_c z_i$ there, zero elsewhere, then subtract $a_{ic}$ from $z_i$. Exclude indices after $\lceil D^{30000}\rceil$ memberships, saving residuals. Repeat until impossible, breaking ties by index. Each step decreases active second moment by at least $\langle a_c a_c^\top\rangle\succeq p_cD^{-10000}P_c/2$ with $P_c\ne0$. Hence
\begin{equation}\label{eq:g11groups}
 \begin{gathered}
 d^{-1}D^{-10000}\le p_c\lesssim d^{-1}D^{10000},\qquad
 \sum p_c\lesssim D^{10000},\\
 \sum_c\langle a_ca_c^\top\rangle+\langle zz^\top\rangle
 \preceq CI/d,\qquad
 \sum_c p_c\|P_c w\|^2\lesssim D^{10000}R_*^2/d .
 \end{gathered}
\end{equation}
Thus the procedure terminates with saved fraction $O(D^{-20000})$. Zero saved residuals. Splitting anchor projections at $D^{-5000}$ and using the stopping and covariance bounds gives the required fourth overlap. Apply \eqref{eq:g11mark}, add saved indices to $\mathcal I$, then restore their residuals, giving $b=z+\sum_c a_c$.

\textbf{The signed gate and its correction.}
Take $k=\lfloor D\rfloor$, $\phi=\varphi_{\omega_0}(a)$ as in \eqref{eq:densegate}, $D_0=\phi\sqrt{dN_pk_p}$. On candidate $b$ set $v=db^\top\widehat V b+D^{-2}$, $p=v/C_3$ and use gate batch scores $s=\sqrt{d/N_p}\sum_m X_m^\top b/\sqrt v$, $t'=(d/N_p)\sum_m(X_m^\top b)^2/v$. Expected errors of $d\widehat V$ are $O(j^C d^{-1/4})$ by \eqref{eq:jointBern}. Thus $db^\top V b\le2v$ and $\sum_{\rm rows}p(b)\le1$ uniformly with high probability for large fixed $C_3$, since $rD^{-2}=o(1)$. Cap probabilities at one. With probability $\pi p$, $\pi=\lceil nk/h_*\rceil/m$, try the gate at $(Js,t')$ with fair sign $J$. Record $J T_0\sqrt v/(\pi p)$ on success and zero otherwise.

Put $L=w^\top b$, $x=L/\sqrt v$,
$H(x)=\{\Phi((x-a)/\sqrt{\omega_0})-\Phi((-x-a)/\sqrt{\omega_0})\}/2-\phi x$ and $G_0(x)=H(x)/x=\int_0^1 H'(yx)\,dy$. Thus $G_0$ is bounded by $C\min(1,x^2,|x|)$. The expected signed multiplier is $\phi L+LG_0(x)$ and
$g_0(s,t')=\int_0^1[\partial_1g(ys,y^2t')+\partial_1g(-ys,y^2t')]/2\,dy-\phi$
estimates $G_0(x)$, both up to $O(j^C d^{-1/2}D^4+L^2D^2/N_p)$. Apply \eqref{eq:dense-replace} also to the derivative using bounded derivatives, zero third moments, increment second moments $O(1/N_p)$ and squared magnitudes $\le Cj^C dD^2/N_p$.

Independently select groups with probability $p_*=D^{-450000}$. Per selected index get two independent $T_0$ shared over overlaps. Flag selected groups if their average inner product after clipping at norm $Cj^{11}$ exceeds $2D^{-100000}$. Condition on potential checks so flags $I_c$ are independent of selection coins $J_c$. Conditional independence gives mean $\|\tau_X\|^2$ before clipping. Bounded clipping with negligible bias, $mp_c\ge D^{390000}$ and independent inputs give simultaneous errors $\le D^{-100000}$ by union bound. Thus $\sum p_c I_c\lesssim D^{-1770000}$ by membership and list validation, and $\sum_{c:I_c=0}\langle\|\tau_X\|^2(w^\top a_c)^2\rangle\lesssim D^{-90000} R_*^2/d$ by $|w^\top a_c|\lesssim\|P_c w\|$ and \eqref{eq:g11groups}.

For independent Bernoulli $J_i'$ of mean $p_r=D^{-399970}$ put
$A_i=\sum I_c a_{ic}+\ind_{\mathcal I}(i)z_i$,
$\widetilde A_i=\sum (J_c/p_*)I_c a_{ic}+(J_i'/p_r)\ind_{\mathcal I}(i)z_i$.
Even from a zero record subtract $T_0^c\,g_0(s,t')\widehat w^\top\widetilde A_i$, taking fresh $T_0^c$ as needed with independent $\widehat w=\sqrt{d/N_p}\sum X_m'$ of mean $w$ and bounded covariance norm. Average and scale by $d^{7/4}/D_0\lesssim j^C\sqrt d D$.

\textbf{Checking the errors.}
In the averaged nonlinear error $\langle\tau_X (L-w^\top A)G_0(x)\rangle$, unflagged components cost $\lesssim(D^{30000}D^{-90000}R_*^2/d)^{1/2}D R_*/\sqrt d$ by Cauchy--Schwarz and membership. Unmarked residuals cost
$\lesssim j^{11}\{D^{-28}R_*^2/d+(d^{-1/2}D^{-15})^{1/2}D R_*/\sqrt d\}$
using $|G_0(x)|\lesssim x^2$ where $|w^\top z|\le D^{-30}$ and \eqref{eq:g11mark} elsewhere. Scaled error is $O(j^C D^{-1.5})$, enough for $r\lesssim D^{1.01}$.
By \eqref{eq:g11groups}, $\|A_i\|\lesssim D^{30000}$, $\|\langle AA^\top\rangle\|_{\op}\lesssim D^{30000}/d$. Normal replacement is negligible by $\max L^2\lesssim R_*^2$ and
$\langle\|\tau_X\|(1+|w^\top A|)\rangle\lesssim D^{-950000}+j^{11}D^{15000}R_*/\sqrt d$. The linear target $\langle\tau_X L\rangle$ has original list squared risk $O(j^{22}R_*^2/(dm))$ and gives the required no-positive-check product in expectation.

For the sign-averaged gate and $g_0$, denoted generically by $h$,
row deletion as in Section~\ref{sec:toolsH} gives
\[
 \EE\|\langle\xi h\rangle-\EE\langle\xi h\rangle\|^2
 \lesssim j^C D^4\{d^{-1}\langle\|\xi\|^2\rangle+
       N_p^{-1}\max_i\|\xi_i\|\langle\|\xi\|\rangle\}.
\]
Use list covariance and $V\preceq CI/d$ for the leading term. With $A'=\langle\|\xi\|bb^\top\rangle$, the remainder per deletion is bounded by $CD^2(d/N_p)X_m^\top A'X_m$ and $\EE(X_m^\top A'X_m)^2\lesssim j^C\|A'\|_{\op}\operatorname{tr}A'/d$.

Use $\xi=\sqrt v\,\tau_X$ for signed scores and $\xi=\tau_X w^\top A$ for corrections. By the bounds on $A$, the latter has mean square $O(j^{22}D^{30000}R_*^2/d)$ and maximum $O(j^{11}D^{30000}R_*)$. The copy $\widehat w$ adds variance $O(D^{30000}\langle\|\tau_X\|^2\rangle/d)$. Selection and correction readings add at most
\[
 C j^C\left[
 \frac{\max_c p_c+D^{30000}/m}{p_*}
       \{D^{-1770000}+R_*^2/d\}
 +\frac{D^{-60}+R_*^2/d}{m p_r}\right].
\]
Squaring each group coin contribution costs $p_c$ by Cauchy--Schwarz. Independent reading errors involve $\le D^{30000}$ components per index. Per squared scalar use $C\|a_{ic}\|^2+(w^\top a_{ic})^2$ after averaging the pilot copy, then \eqref{eq:g11groups} and the flagged fraction. Residual coins are independent per index. All variances vanish after squared scaling and summing rows.

Given pools and pilots centered records satisfy \eqref{eq:r8row}. Indeed unsigned probabilities weighted by $\EE[UU^\top\mid X]$ lie within $O(D^{-20})$ entrywise of $k^{-1}\EE UU^\top$ with high probability by \eqref{eq:dense-replace}, $\langle x^2\rangle\lesssim D^2R_*^2/d$, deletion with logarithmically bounded weights and original list concentration. Use $m\pi=\lceil nk/h_*\rceil$, $k h_*\langle\|t\|^2\rangle\lesssim D^{-1899999}$. Scaled summand norms are $\le Cj^C D h_*d^{-3/4}\le d^{-1/6}$. Apply the dyadic argument, summing before reflection under symmetry. For rectangular targets with $f_0$ pilot rows and $\lambda_1'=O(1/f_0)$ use the first $f_0$ columns, then truncated dyadic blocks starting at $f_0,2f_0,\ldots$ in zero-based indexing. Use $f_0\lambda_1'=O(1)$, $\sum_m m\lambda_{m+1}'\lesssim\sum_i\lambda_i'$. For one vector take trace.

First readings cost $O(n)$ across rows. Expected signed validations total $O(n/h_*)$ by unsigned comparison integrated with $p(b)$ on original lists and $\sum_{\rm rows}p(b)\le1$. Checks and corrections add $\le Cm(p_*D^{10000}+p_r D^{-60})$ expected validations per row on good events. At most four copies per index use depth $l_b+12h_*\le K$. Stop before exceeding a large multiple of $n$ by Markov.

\subsection{Preparing and combining the two arguments}
Work before equation batches. On the raw moment defining $\Pi$ project by $Q_b$ above $d^{-1/2}D^{-1}$ and set $P_b=I-Q_b$. Then $\operatorname{rank}Q_b\lesssim\sqrt dD$, $\Pi\preceq P_b$, $P_bT_BP_b\lesssim_+d^{-1/2}D^{-1}I$ by relative concentration. Project $W$'s output off $\ran(dW\widehat\Sigma_b(P_b-\Pi))$ using $n$ fresh pairs. Rank cost is $O(d/j^{24})$. By \eqref{eq:jointBern} expected operator error is $\lesssim d\{\sqrt{j(d^{-1/2}D^{-1}+j^{24}/d)/n}+j/n\}=o(1)$, so $\|WGP_b\|_{\op}\lesssim j^{24}$ including the $\Pi$ part.

Choose projection $J$ with kernel $\ran P_b$ orthogonal for $\widehat R+u^2I$, equivalent to $R+u^2I$ by error $o_{\Pr}(u^2)$. For $a=d^{-1}D^6$, $R_a=\Sigma+aI$,
$\|(R+u^2I)^{1/2}JR_a^{-1/2}\|_{\op}\lesssim u/\sqrt a$ and
$\|WGJR_a^{-1/2}\|_{\op}\lesssim\sqrt d+j^{24}/\sqrt a\lesssim\sqrt d$,
the latter by $J=I-(I-J)$ and $\ran(I-J)=\ran P_b$.
Put $Z_a=R_a^{-1}R Z$. Condition only on preliminary samples defining $J,W$ before fitting $Z_c$. Later exclusions only reduce the $WGJ$ bound. On fresh groups with independent halves of length $l=\lfloor a^{-1/2}\rfloor$, $N=\lceil n/l\rceil$, run $2N$ steps from zero with small fixed $\eta$,
$x^+=x+\eta\{\bar B(\bar Y'-x^\top\bar B')^\top-a x-\lambda c_{\mathcal E}/d\}$.
Average before the last $N$ steps for $\check Z_a$.
For $\epsilon=\check Z_a-Z_a$, $\mathcal V(R_a\epsilon)\lesssim_+(1+r)\Sigma+E$ with $E\succeq0$, $\operatorname{tr}E\lesssim(1+r)/l$.
At $Z_a$ the residual beyond $e_Z/\ell$ has total second moment $O((1+r)a)$ by \eqref{eq:free9coords} and $\|R^{1/2}(Z-Z_a)\|_{\op}\lesssim\sqrt a$. Thus $l$ times innovation covariance meets this bound by multiplying $ff^\top+N_X/l$ by a constant plus $l$ times squared remainder. For error moment $P\preceq(1+r)I/l+U$, $U\succeq0$, $\operatorname{tr}R_aU\le(1+r)/l^2$, the extra weight $l f^\top P f+\operatorname{tr}(N_XP)$ preserves it since $\operatorname{tr}U\lesssim1+r$ and $l\EE f^\top Uf\le(1+r)/l$. The resolvent before \eqref{eq:noise10unroll} with $R_a$ and weight $1+\eta a/2$, scaled by $\eta^2/l$, preserves both envelope terms with factor $O(\eta)$. Initial terms vanish after $N/2$ steps by $N\eta a\gtrsim D^9/\sqrt j$. Unroll by \eqref{eq:noise10unroll}.

For fixed rank-$q$ maps $L'$ independent of the fit,
$\EE\|L'\epsilon\|_{\rm HS}^2\lesssim (1+r)n^{-1}\|L'R_a^{-1/2}\|_{\op}^2\{q+1/(la)\}$.
For $(R+u^2 I)^{1/2}J,WGJ$ this gives $O(u^2\sqrt j D^{-3.99})$, $O(\sqrt j D^{2.01})$ respectively. Hence $Z_c=J\check Z_a$ meets both bounds on $\mathcal E$ by metric contraction and Markov. Also $D^\circ=dW(m-\Sigma Z_c)$ has norm $O(D^3)$ since
$D^\circ=WG(Z-Z_a)+WG(I-J)Z_a-WGJ\epsilon+\lambda W(c_{\mathcal E}+Z_c)$.
The first term costs $O(\sqrt{da})$, the second $O(j^{24})$ as $\|(I-J)Z_a\|_{\op}\lesssim1$.

\textbf{Coordinates.}
With $B_0$ from \eqref{eq:g11center}, let $B_1$ be the positive part of the symmetrized Gram estimate for $D^\circ$ on $B_0^{-1/2}$ from two independent $n$-pair means. Before scaling by $d$ the mean has squared Hilbert--Schmidt norm $O((1+r)u^2/d)$ by duality and $\EE f e_Z=0$. The covariance times $n$ has bounded trace and norm $O(j^{24}/d)$. Expected squared Gram error is $\lesssim j^{24}\{d^3/n^2+d^2(1+r)u^2/n\}=O(j^{25})$. Thus $B_2=B_0^{1/2}(I+D^{-7}B_1)B_0^{1/2}$ is equivalent with high probability to $B_0[y]+D^{-7}\|D^\circ(y)\|^2$ and bounded on $\mathcal E$. Let $y_c=(1,w_c)$ minimize $B_2[1,w]$, $P$ be its $w,w$ block inverse square root and $J_c=(y_c,(0,P))$. Completing the square gives
\begin{equation}\label{eq:g11coords}
 \begin{gathered}
 \|P^{-1}S^{-1/2}\|_{\op}+\|P^{-1}(w_*-w_c)\|\lesssim1,\\
 \|J_c\|_{\op}+\|Z_c J_c\|_{\op}
 +u^{-1}\|R^{1/2}Z_c J_c\|_{\op}
 +D^{-3.5}\|D^\circ J_c\|_{\op}\lesssim1 .
 \end{gathered}
\end{equation}
Project by $H_s$ below $j^{-8}$ in $P$, $L_s=I-H_s$. Then $\|S^{-1/2}H_s\|_{\op}\lesssim j^{-8}$. Allow factor $j^8$ in line two on ordinary $L_s$ columns.

Rotate $L_sT$ by decreasing empirical second moment on $n$ fresh inputs. Split $L_s$ into $F_s$ on its first $\min(\operatorname{rank}L_s,\lfloor D^{1/4}\rfloor)$ directions and $G_s$ on the rest. Use ambient projections omitting zero rows, with $T_A=AT$, $Z_A=Z_c(0,A)$, $T_A^\circ=T_A-Z_A^\top B$, $D_A=dWC A$, $R_A=dW\Sigma Z_A$, $D_A^\circ=D_A-R_A$. Raw second moments of $T_{G_s},T_{G_s}^\circ$ have norms $O(D^{-1/4})$ by trace, empirical error and $j^{16}\|T_B\|_{\op}=o(D^{-1/4})$. Rank gives $\|T_B^{1/2}Z_{F_s}\|_{\rm HS}^2\lesssim j^{16}D^{-3/4}$. Also $\|T_B^{1/2} Z_A P\|_{\rm HS}^2\lesssim1/j$ for $A=H_s,G_s$ by commutation of $H_s,L_s$ with $P$, \eqref{eq:free9short} and subtraction of the $F_s$ part.

For right readings on $J_c$, $T_{F_s}^\circ$ and $T$, pilot second moments sum to at most $CI/d$ plus positive error of trace $o(j^{-24})$. For each vector $U$ use
$C W\EE[(ff^\top+N_X/k_p)\{\EE(\|U\|^2\mid X)+k_p\|\EE(U\mid X)\|^2\}]W^\top$.
Bounded readings give $CI/d$ in the first term, with added trace $O(j^{16}D^{-3/4})$ for $Z_{F_s}^\top B$. The second costs $O(k_p j^{16}\{d^{-1/2}+(1+r)u^2\})$ in trace. Estimate on independent groups, excluding output eigenvectors above a large multiple of $1/d$. By \eqref{eq:jointBern} bounded rank, norm $O(j^C)$ and mean norm $O(j^C/d)$ give error $o_{\Pr}(1/d)$ and rank cost $o(d/j^{24})$. Use final $W$ throughout, preserving $WQ=0$ and \eqref{eq:g11coords}. For screened right columns the pilot radius follows by $\sqrt{d N_p k_p}/d\lesssim d^{1/4}$ and $j^8D^{3.5}=o(D^4)$.

\textbf{Products without screening.}
Estimate factors independently. Before scaling by $d$, pairs estimating $W\EE[f\EE(U\mid X)^\top]$ have covariance times $n$ of trace $\le C\EE\|U\|^2$ and norm $O(j^{40}/d)$ for $\|U\|\lesssim j^8$. For $T,T_{F_s}^\circ$ longer unrandomized pilot groups give norm $O(1/d)$ and bounded trace. Means have squared Hilbert--Schmidt norms $O(j^C(1+r)u^2/d)$ by duality, giving scaled linear squared errors $O(j^C d^2(1+r)u^2/n)=o(1)$. With one improved operator bound and other trace $O(1/j)$, centered product costs $O(d^3/(jn^2))=O(C_1^{-2})$, or $O(j/C_1^2)$ for bounded trace.

For $D_{G_s}^\top D_{G_s}^\circ$ pairs give $o_{\Pr}(1)$ operator error. Let $E$ denote centered second-factor error before scaling and $x=WB$ on fresh input. With high probability $\|E\|_{\op}\le j^{11}D^{-1/8}/\sqrt n$ and $\Pr_x(\|E^\top x\|>j^{24}/\sqrt{dn}\mid E)\le d^{-10}$. Apply \eqref{eq:jointBern} with variances $O(j^{40}/d),O(D^{-1/4})$. For fixed bounded $x$ use matrix Bernstein on vector dilation of dimension $\le r+1$, summand norm $O(j^8)$ and expected squared norm $O(j^{40}/d)$, integrating the superpolynomial tail then applying Markov. Given $E$, raw covariance thus bounds the two operator variances of $E^\top x T_{G_s}'{}^\top$ by $Cj^{24}\|E\|_{\op}^2/d$ and $C\{j^{48}D^{-1/4}/(dn)+d^{-10}\|E\|_{\op}^2\}$. With summand norm $O(\|E\|_{\op})$, \eqref{eq:jointBern} gives scaled expected error $O(j^C D^{-1/8}d^{3/2}/n+j^Cd^2/n^{3/2})=o(1)$.

\textbf{Assembly.}
Estimate $B_s^\circ$ on $J_c$. Screen the affine column with right reading $Y^\circ_{y_c}$, validation $T$. For remaining $H_s$ output rows use ordinary products with longer $T$ groups, giving $O_{\Pr}(\sqrt j)$ error on $\mathcal E$. On $L_s$ outputs and arguments $(0,H_sP)$ the same error is arbitrarily small since $\|H_sP\|_{\op}\le j^{-8}$ and the $Z_{H_s}P$ bound give right trace $O(1/j)$.

On $L_s,L_s$ use ordinary coordinates before composing on the right by $P$. Keep the $G_s,G_s$ estimate. Screen $D_{F_s}^{\circ\top}D_{F_s}^\circ,D_{G_s}^\top D_{F_s}^\circ$ with right reading $T_{F_s}^\circ$ and validation $T_{F_s}^\circ,T_{G_s}$ respectively. Order by decreasing empirical validation second moment on fresh data, rotating both sides together under symmetry. Use
\[
 \begin{aligned}
 D_{F_s}^\top D_{F_s}^\circ
 &=D_{F_s}^{\circ\top}D_{F_s}^\circ+R_{F_s}^\top D_{F_s}^\circ,\\
 D_{F_s}^\top D_{G_s}^\circ
 &=(D_{G_s}^\top D_{F_s}^\circ)^\top+
       R_{F_s}^\top D_{G_s}-D_{F_s}^\top R_{G_s}.
 \end{aligned}
\]
Use longer groups on extra $D$ factors, pairs on $R$ factors. Trace bounds for $Z_{F_s},Z_{G_s}P$ give arbitrarily small errors after right composition. Omit empty blocks. Thus by \eqref{eq:g11coords} on $\mathcal E$, $E_B=\widehat B_s^\circ-B_s^\circ$ satisfies $\|L_s E_B\|_{\op}\le\delta_1$, $\|H_s E_B\|_{\op}\le C_\varepsilon\sqrt j$ with arbitrarily high fixed probability for any $\delta_1>0$.

Fix $y=(1,w)$. Solve $\widehat F(\widehat y)=0$. As $\|S^{-1/2}H_s\|\lesssim j^{-8}$, the bounds give $\|S^{1/2}(\widehat w-w_*)\|\le1$. Screen at $\widehat y$ independently for $B_f$ within $\delta_1$. Put $e=H_s(B_f-\widehat B_s^\circ(\widehat y))$ and solve $\widehat F(y')=e$ with the same map, invertible by the same perturbation bound. Accept on failure. Since $\|e\|=O_{\Pr}(\sqrt j)$, $S^{1/2}w$ changes by $O_{\Pr}(j^{-15/2})$, giving $\|E_B(y')+e\|\lesssim\delta_1+O_{\Pr}(j^{-7})$. Subtract $\gamma_0^\top(\widehat F(y')-e)=0$ from $\widehat J(y')$ and apply \eqref{eq:free9id}. Coefficients on $\mathcal E$ stay bounded. Two independent runs and scale selection in Section~\ref{sec:toolsH} give \eqref{eq:jointcost}.
\end{document}